\documentclass[10pt]{amsart}
\usepackage[T1]{fontenc}
\usepackage{lmodern,amssymb,microtype}
\usepackage{mathtools,booktabs,graphicx}
\usepackage[letterpaper,textwidth=6.03in,textheight=8.87in,
            top=1.07in,headheight=14pt,headsep=18pt,footskip=28pt]{geometry}
\usepackage{xcolor}
\definecolor{linkblue}{RGB}{22,64,99}
\usepackage[colorlinks=true,linkcolor=linkblue,citecolor=linkblue,
            urlcolor=linkblue,bookmarksnumbered=true,
            pdftitle={A heteroclinic connection in Taylor--Green flow from a planar saddle to a stable nonplanar cycle},
            pdfauthor={Bowen Zhao},
            pdfkeywords={Navier--Stokes, Taylor--Green flow, heteroclinic connection, Floquet theory},
            pdfsubject={Partial differential equations and dynamical systems}]{hyperref}
\numberwithin{equation}{section}
\newtheorem{theorem}{Theorem}[section]
\newtheorem{proposition}[theorem]{Proposition}
\newtheorem{corollary}[theorem]{Corollary}
\theoremstyle{remark}

\newcommand{\arxiv}[1]{\href{https://arxiv.org/abs/#1}{arXiv:#1}}

\title[A heteroclinic connection in Taylor--Green flow]
  {A heteroclinic connection in Taylor--Green flow\\
   from a planar saddle to a stable nonplanar cycle}

\author[B. Zhao]{Bowen Zhao}
\address{Department of Analysis and Geometry,
  Beijing Institute of Mathematical Sciences and Applications,
  Beijing, China}
\email{bowenzhao@bimsa.cn}

\date{December 17, 2026}

\begin{document}
\begin{abstract}
One proposed description of turbulence is that a trajectory visits a
succession of unstable periodic orbits. How much of the subsequent
flow can one predict from a single visit? We study one passage in the Navier--Stokes
equations on the three-torus with steady planar Taylor--Green forcing
at viscosity $1/4$. We give a computer-assisted proof of a
heteroclinic orbit from a planar periodic saddle to a nonplanar periodic
solution that attracts nearby fields modulo time and vertical translation.
The connection leaves along a balanced combination of two modes in
the first vertical harmonic. Its root mean square deviation from its
vertical average exceeds the entire range of the attracting cycle at
time $105$ and falls below that range at time $120$, with the time
origin fixed by the backward asymptotics. A moving quadratic form
built from $32$ approximate adjoint fields controls the error over
a comparison path of length $312$. For a different, pure polarization,
at least $9/16$ of a period is excluded as a first-exit phase in the
small-threshold limit. At this relatively low Reynolds number the
passage ends in capture. Whether such predictions extend to sustained
turbulence at high Reynolds numbers remains open.

\end{abstract}
\maketitle

\section{Introduction}
Can we understand turbulence as a trajectory in the space of
velocity fields that passes successively near unstable periodic orbits?\footnote{The initial motivation for this work came
from Hong Liu's discussion of the Gutzwiller trace formula in connection
with the wormhole factorization puzzle \cite[eqs.~(5)--(9)]{Liu}.}
Each point of this space represents the entire instantaneous flow.
In this picture the flow follows one periodic solution for a time,
departs along an unstable direction and approaches another periodic
solution.

How can we test this picture? Suppose that we observe the velocity
field during a visit. From this observation, can we identify the
nearby orbit and its phase, predict when and in which direction the
trajectory will leave a prescribed neighborhood, and say which orbit
it will approach next? One can fix a distance, an observable and
error tolerances in advance, then compare the predictions with the
subsequent flow. Two trajectories could spend the same fraction of
time near each orbit and visit them in different orders. A prediction
of the next visit distinguishes these possibilities.

We isolate one step of this proposed dynamics.
\emph{Can the unstable modes of a planar periodic flow predict how a
three-dimensional disturbance will grow and where it will go?}
We study the autonomous Navier--Stokes equation on
$\mathbb T^3=(\mathbb R/2\pi\mathbb Z)^3$ in the mean-zero class,
\begin{equation}\label{eq:NS}
 \partial_t u+\mathbb P[(u\cdot\nabla)u]=\nu\Delta u+f,
 \quad \nabla\cdot u=0,\quad
 \nu=\tfrac14,\quad f=(2\sin x\cos y,-2\cos x\sin y,0).
\end{equation}
Here $\mathbb P$ is the Leray projector. We use normalized Lebesgue measure.
With the geometric convention of \cite[Fig.~3]{Berg}, the Reynolds
number is $\mathrm{Re}=\sqrt{8\pi}/\nu\simeq20.05$.

At this relatively low Reynolds number we follow a particular solution
from a planar periodic saddle into the basin of an attracting
three-dimensional cycle. Before capture, a measure of three-dimensional
motion rises above the entire range of the attracting cycle and then
falls below it. The stability of the destination precludes repeated
switching between the two cycles. How much predictive power this
description retains in sustained turbulence at high Reynolds numbers
remains unclear.

For this forcing, van den Berg et al.\ validated planar cycles at
$\nu=0.286,0.265$ and computed a three-dimensional branch
\cite[Fig.~3, Theorems 5.1--5.2]{Berg}. We track a growing
$k_z=\pm1$ perturbation at $\nu=1/4$.
For other forcings, Cadiot \cite[Corollary~1.8, Theorem~1.10]{Cadiot}
establishes recurrent dynamics and connections in both directions
between periodic trajectories in an invariant family. We return to
the relation between these results in Section~\ref{sec:recurrent}.

\begin{center}
\small\renewcommand{\arraystretch}{1.03}
\begin{tabular*}{\linewidth}{@{}l@{\extracolsep{\fill}}lr@{}}
\toprule
\textbf{Result} & \textbf{Scope} & \textbf{Page}\\
\midrule
Theorem~\ref{thm:connection} & One complete solution joining the cycles & \pageref{thm:connection}\\
Theorem~\ref{thm:pde} & Planar cycle and transverse instability & \pageref{thm:pde}\\
Theorem~\ref{thm:destination} & Orbital stability in the full phase space & \pageref{thm:destination}\\
Theorem~\ref{thm:phase} & Excluded phases at first exit & \pageref{thm:phase}\\
Section~\ref{sec:connection} & Proof of the connection and its error bounds & \pageref{sec:connection}\\
Proposition~\ref{prop:pulse} & Excursion above and below the destination range & \pageref{prop:pulse}\\
Proposition~\ref{prop:sink} & Entry into the attracting region within $\mathcal H$ & \pageref{prop:sink}\\
\bottomrule
\end{tabular*}
\end{center}

\subsection{The connection}
Write $U(t)$ for the planar cycle of Theorem~\ref{thm:pde},
$T$ for its least period and $\lambda>0$ for the selected Floquet
exponent. Write $Y(\Omega_{\rm true} t)$ for the nonplanar cycle
of Theorem~\ref{thm:destination}, of least period $P=2\pi/\Omega_{\rm true}$.
The trigonometric polynomial $Y_0$ approximates $Y$ with the
error bounds given there. Let
$\mathcal H$ be the space of velocity fields fixed by the pushforwards of
\[
 (x,y,z)\longmapsto(-x,-y,z+\pi),\qquad
 (x,y,z)\longmapsto(x,y,-z).
\]
Both involutions preserve \eqref{eq:NS}.

\begin{theorem}[Heteroclinic orbit, computer-assisted]\label{thm:connection}
There is a smooth, complete solution $u_*$ of \eqref{eq:NS} in
$\mathcal H$, a nonzero real Floquet profile $Q_e$ supported on
$k_z=\pm1$, and a constant $\tau_+$ such that
\begin{align}
 u_*(t)&=U(t)+10^{-3}e^{\lambda t}Q_e(\Omega t)
                   +O_{H^1}(e^{2\lambda t})\quad(t\to-\infty),
                   \label{eq:past}\\
 \|u_*(t)-Y(\Omega_{\rm true}t+\tau_+)\|_{H^1}
       &\longrightarrow0\qquad(t\to+\infty).\label{eq:future}
\end{align}
Here $\Omega=2\pi/T$ and the balanced polarization $Q_e$ is
specified in Appendix~\ref{app:highlaunch}. At some physical time
$|t_*-312|<9.4\cdot10^{-5}$ one has
\[
 \|u_*(t_*)-Y_0(\tau_D)\|_2<2.82\cdot10^{-6},\qquad
 \|\nabla(u_*(t_*)-Y_0(\tau_D))\|_2<7.3\cdot10^{-5},
\]
where $\tau_D=1.38438799\ldots$ is fixed in Appendix~\ref{app:road}.
\end{theorem}

\subsubsection*{How the two limits are joined.}
The proof in Section~\ref{sec:connection} follows the same solution
through three estimates. A sixth-order expansion bounds its departure
from the planar cycle. A time-dependent quadratic form then controls
errors along a finite trajectory, allowing a slight adjustment of the
clock. A second quadratic form and a phase equation prove convergence
for all future time. Both forms add finite-rank corrections to the
kinetic energy of the full error field. The first correction vanishes
at the terminal time, allowing a direct comparison with the entry
condition for the attracting cycle.

\subsubsection*{Two roles of stability.}
Proposition~\ref{prop:sink} tests entry relative to $Y_0$ in
$\mathcal H$. It accounts for the error in $Y_0$ and adjusts the time
phase. Theorem~\ref{thm:destination} controls arbitrary nearby states
and allows a second phase for vertical translation. Its much smaller
sufficient radius is used to extend capture to perturbations that
leave $\mathcal H$. The finite flight only needs the first test.

\subsubsection*{Observable consequence.}
Let $J$ measure the root mean square deviation from the vertical
average. On the destination cycle $.298<J<.308$ at every phase.
Along the connection, $J$ exceeds $.3284$ at physical time $105$
and falls below $.2891$ at time $120$ (Proposition~\ref{prop:pulse}).
Thus convergence includes an excursion to both sides of the entire
range on the attracting cycle.

Corollary~\ref{cor:windows} gives a geometric sequence of intervals of
initial amplitudes on a cone of Floquet directions for which capture
is certain, even when the higher-order terms in the initial field are
omitted. The result allows changes in the polarization that break
vertical reflection. We have no estimate of the aperture of this cone.

\subsection{The orbit and its unstable directions}
\begin{theorem}[Transverse instability, computer-assisted]\label{thm:pde}
Equation~\eqref{eq:NS} has a smooth planar periodic solution $U$ with
least period
\[
 4.31016030<T<4.31016061.
\]
The linearized evolution about $U$ has a real Floquet exponent
$\lambda$ with
\[
 |\lambda-0.05976285550528512|\le0.000113,\qquad
 1.29317<e^{\lambda T}<1.29444 .
\]
At least four independent real expanding directions are supported on
$k_z=\pm1$. In the spatial $L^2$ norm every vertical block with
$|k_z|\ge3$ has one-period operator norm less than $0.650$, uniformly
in the starting phase.
\end{theorem}
\begin{proof}
Appendix~\ref{app:planar} encloses the planar vorticity and frequency
by controlling the inverse on the complete space-time Fourier
complement and its feedback into the finite section.
Appendix~\ref{app:transverse} applies a second bordered inverse to the
Floquet pencil. It gives a real root isolated in one symmetry sector.
A quarter-period spatiotemporal symmetry supplies the second complex
polarization. Appendix~\ref{app:k3} gives the high-mode estimate using
the horizontal strain and the vertical kinetic energy required by
incompressibility. The arithmetic assumptions and finite inequalities
are given with each calculation.
\end{proof}

This theorem leaves open the rest of the spectrum at $|k_z|=1,2$
and the ordering of the unstable exponents. The constructions below
allow faster instabilities. The quantitative conclusion for selected
solutions is stronger than a fixed-time linearization. It remains
valid as the visit duration grows logarithmically in the inverse
incident amplitude. Theorem~\ref{thm:phase} excludes whole intervals
of exit phase, and Theorem~\ref{thm:delay} gives two different
signs for the bias of the usual halving rule.
Corollary~\ref{cor:robust} gives a sufficient initial tolerance for
these conclusions to survive perturbations in arbitrary directions.

\subsubsection*{Local predictions.}
A Floquet multiplier gives the gain after one revolution. An observer
can register departure as soon as a velocity distance exceeds a
threshold. Variation of the unstable field within a revolution
therefore matters, even when its exponential growth rate is known.
Sections~2--4 quantify this effect. Sections~5--6 compare the
predictions with numerical trajectories initialized near the laminar
equilibrium $2f$. Section~\ref{sec:direct} examines shooting data and a
short independently enclosed segment. For the connection,
Section~\ref{sec:connection} uses a different comparison path.

\subsubsection*{Where to check the departure.}
Appendix~\ref{app:launch} constructs a solution on the unstable set
by controlling the error from the infinite past. For the specified
wave, Appendix~\ref{app:highlaunch} sharpens the approximation at
time zero using a polynomial of degree six. This step links the
backward asymptotics in \eqref{eq:past} to the initial error bounds
for the finite passage. Launching a simulation from a Floquet
eigenvector alone would leave a quadratic error in the initial field.
\subsection{The three-dimensional attractor}
In the next theorem $Y$ is expressed in angular time. Write $g_\ell$
for vertical translation and put $\dot H^1$ in the norm
$\|\nabla\cdot\|_{L^2_x}$ on the mean-zero solenoidal space.
Use the Fourier projection $\Pi_{\ne0}$ onto $k_z\ne0$.

\begin{theorem}[Nonplanar cycle and orbital stability, computer-assisted]
\label{thm:destination}
For the same equation \eqref{eq:NS} there is a smooth solution
$Y(\Omega_{\rm true} t)$ with least period $P$ satisfying
\[
 |P-4.096432796173721|<4.1\cdot10^{-10},\qquad
 \|\Pi_{\ne0}Y\|_{L^2_{\tau,x}}>.302 .
\]
For the trigonometric polynomial $Y_0$ of Appendix~\ref{app:center3},
\[
 \sup_\tau\|Y-Y_0\|_{L^2_x}<1.6\cdot10^{-9},\qquad
 \sup_\tau\|Y-Y_0\|_{\dot H^1_x}<8.2\cdot10^{-9}.
\]
The period map on the full mean-zero solenoidal $H^1$ space has
exactly two unit multipliers, both $+1$, forming a semisimple
eigenspace generated by time and vertical translation. Every other
multiplier satisfies
\[
 |\mu|<\exp(-.0003\cdot 2\pi/\Omega_3)<.99878,
 \qquad \Omega_3\simeq1.53382 .
\]
Let $\mathcal K=\{g_\ell Y(\tau):\ell,\tau\in\mathbb R\}$.
If $d=\mathrm{dist}_{\dot H^1}(u_0,\mathcal K)\le5.3\cdot10^{-21}$,
the solution exists globally forward. For some fixed $\ell,\tau_0$
and every $t\ge1.01P$ it satisfies
\[
 \|u(t)-g_\ell Y(\Omega_{\rm true} t+\tau_0)\|_{\dot H^1}
 \le 1.224\cdot10^{10} d\,
        e^{-.0003(\Omega_{\rm true}/\Omega_3)(t-P/100)} .
\]
The same estimate holds for the distance to $\mathcal K$ at all
$t\ge0$.
\end{theorem}
\begin{proof}
Appendices~\ref{app:center3} and~\ref{app:inverse3} enclose a zero
of the time-periodic equation with a phase condition. The
nonzero first harmonic proves minimality of the period.
Appendix~\ref{app:spectral3} counts exponents in a fundamental
strip using a Schur complement and transfers the count from $Y_0$
to $Y$. Appendix~\ref{sec:basin} gives the nonlinear estimate by
solving for a decaying perturbation and two phase corrections.
\end{proof}

The small radius is a sufficient bound obtained by composing
several operator norm estimates. It gives no estimate of the
outer boundary of the basin. In particular, even the rigorous
enclosure of $Y$ about $Y_0$ is wider. A trajectory close to the
center cannot be placed inside this radius by the triangle
inequality with these constants alone. The spectral estimate
likewise separates the neutral subspace without identifying the
largest contracting multiplier. The numerical value near $.951$
reported below has a different status.

\subsection{Individual trajectories and recurrent dynamics}\label{sec:recurrent}
The state-space description of turbulence motivates the choice of observables.
Suri et al.\ used the unstable manifold of an equilibrium to forecast
the evolution of weak turbulence \cite{Suri2017}. Experiments in
Taylor--Couette flow have resolved intervals of tracking of recurrent
solutions, including the evolution of phase along an orbit
\cite{Crowley}. Page et al.\ reconstructed distributions of turbulent
observables from recurrent flows \cite{Page}. A distribution tolerates
many different orderings of the same visits. Predicting a first passage
fixes both an order and a time, and predicting its direction constrains
the velocity field itself. Here we can also predict a feature
of the ensuing three-dimensional motion. Its departure from the vertical
average first exceeds the full range of the destination cycle and
then falls below it at two specified physical times
(Proposition~\ref{prop:pulse}).

The step from a local passage to recurrent switching is substantial.
Suri et al.\ computed a network of connections and evidence of a
homoclinic tangle in an inversion-symmetric subspace of a
quasi-two-dimensional Kolmogorov-like flow \cite{Suri2019}.
Wilczak and Zgliczy\'nski obtained computer-assisted existence results
for infinitely many connections between two periodic orbits of the
Kuramoto--Sivashinsky equation, using rigorous variational integration
\cite{WZ}.

For Kolmogorov forcing $f=\sin(4y)e_x$ at viscosity $0.038$,
Cadiot \cite[Theorem~1.3, Corollary~1.8 and Remark~1.9]{Cadiot}
validates a transverse homoclinic orbit in a symmetry class. An
iterate of a return map on a Cantor set is conjugate to the full
two-sided shift on two symbols. In the resulting compact invariant
family, every periodic trajectory has infinitely many homoclinic
connections, and each pair of distinct periodic trajectories admits
heteroclinic connections in both directions. The evolution has positive
topological entropy. Theorem~1.10 of \cite{Cadiot} gives related
examples in dimensions $d\ge 3$ with forcing that depends on the
additional coordinates.

Both arguments use approximate adjoint fields. Cadiot uses them in
coercivity estimates for a space--time inverse and imposes the
asymptotic condition through the function space
\cite[Remark~1.11]{Cadiot}. Here the fields define an energy that
controls the error along a finite trajectory. At the endpoint we
compare the error directly with a neighborhood of attraction.
Consequently, for the orbit of Theorem~\ref{thm:connection}, capture
rules out arbitrarily late returns to the planar saddle. How often
an ensemble of initial conditions follows any particular itinerary
is a separate question.

\section{Nonlinear evolution near the periodic orbit}
\subsection{Departures in a prescribed Floquet subspace}
\label{sec:prepared}
Let $X$ be the real, divergence-free, zero-mean subspace of
$H^s(\mathbb T^3;\mathbb R^3)$, where $s>5/2$. Write $\|\cdot\|_2$ for the
normalized spatial $L^2$ norm. Assume smooth, steady, planar forcing and a
smooth nonconstant planar orbit $U(\theta)$ of least period $T$. Phase
$\theta\in\mathbb R/T\mathbb Z$ is in units of time. Put
$\Gamma=U(\mathbb R)$ and let $P_e,P_o$ be the even and odd vertical
Fourier projections, equivalently the two spectral projections of translation
by $\pi$ in $z$. The planar orbit is even. Write $S_t$ for the local
Navier--Stokes solution map and $M_\theta=DS_T(U(\theta))$.

Let $\lambda>0$, $m=e^{\lambda T}$ and let $V(\theta):\mathbb R^d\to X$
have smooth $T$-periodic columns supported on $k_z=\pm1$ satisfying
\begin{equation}\label{eq:frame}
 DS_t(U(\theta))V(\theta)=e^{\lambda t}V(\theta+t).
\end{equation}
Assume the columns are independent at one phase. They are then independent
at every phase by evolution to the next copy of the first phase.
Two independent complex polarizations at $k_z=1$, completed by reality,
give $d=4$. All statements also apply to a single polarization.
Use the real $L^2$ inner product for
$V^\dagger=(V^*V)^{-1}V^*$, the instantaneous least-squares inverse.
The inverse is uniformly bounded and smooth by compactness of the phase
circle. These coordinates can be evaluated from the velocity at a single time.

\begin{theorem}[Selected nonlinear departures]\label{thm:prepared}
Fix $0<\gamma<1$ and set $p=2-\gamma/2$, $r=3-\gamma$.
There are constants $\delta,C>0$ with the following property.
For any $\theta$, unit vector $c\in\mathbb R^d$ and $0<\varepsilon<\delta$,
write
\[
 \theta_t=\theta+t,\qquad a(t)=\varepsilon e^{\lambda t},\qquad
 h=\lambda^{-1}\log(\delta/\varepsilon).
\]
There is a strong solution $u$ on $(-\infty,h]$ satisfying, with $a=a(t)$,
\begin{equation}\label{eq:parities}
 \|P_eu(t)-U(\theta_t)\|_X\le Ca^p,\qquad
 \|P_ou(t)-aV(\theta_t)c\|_X\le Ca^r.
\end{equation}
Let $\widehat\theta(t)$ be the nearest phase in $L^2$, let
$d(t)=\|u(t)-U(\widehat\theta(t))\|_2$ and put
$b(t)=V(\widehat\theta(t))^\dagger [u(t)-U(\widehat\theta(t))]$.
Then, uniformly in the data above,
\begin{align}
 \widehat\theta(t)-\theta_t&=O(a^p)\pmod{T},&
 b(t)&=ac+O(a^r),\label{eq:fit}\\
 d(t)&=F(t)+O(a^r),&
 F(t)&=a\|V(\theta_t)c\|_2.\label{eq:physicalradius}
\end{align}
For $0\le t\le h$ the same distance estimate holds using only entry data,
\begin{equation}\label{eq:entryonly}
 W(t)=e^{\lambda t}V(\widehat\theta(0)+t)b(0),\qquad
 \widehat F(t)=\|W(t)\|_2,\qquad d(t)=\widehat F(t)+O(a^r).
\end{equation}
The angle between $W(t)$ and the full departure $u(t)-U(\widehat\theta(t))$
is $O(a^{p-1})$. For the odd component alone it is $O(a^{r-1})$.
\end{theorem}

\begin{proof}
In a fixed neighborhood of the orbit the maps
$S_\tau$, $0\le\tau\le T$, are analytic in the initial datum with uniform
bounds on their first three derivatives on a smaller neighborhood.
Indeed the bilinear advection maps $X\times X$ continuously to $H^{s-1}$,
and the heat kernel recovers one derivative at cost $O(t^{-1/2})$.
The mild equation is an analytic contraction on short intervals and
finitely many such intervals cover the smooth reference solution.
The derivative at positive time is compact on $X$. For instance, the
linearized mild equation gains any additional $\alpha\in(0,1)$ derivatives
at time $T$ since $(T-t)^{-(1+\alpha)/2}$ is integrable.

At the terminal phase $\phi=\theta+h$ write
\[
 S_T(U(\phi)+v)-U(\phi)=M_\phi v+N_\phi(v).
\]
Translation equivariance makes $M_\phi$ block diagonal in parity.
For $x=\|P_ev\|_X$, $y=\|P_ov\|_X$, Taylor expansion and parity give
\begin{equation}\label{eq:paritybounds}
 \|P_eN_\phi(v)\|_X\le C(x^2+y^2),\qquad
 \|P_oN_\phi(v)\|_X\le C(xy+y^3).
\end{equation}
The two rows of derivative bounds in the even and odd variables are
$C(x+y^2,y)$ and $C(y,x+y^2)$, componentwise.
The bounds apply also to the nonlinear remainder at intermediate times.

We detail the linear inverse on negative iterates. By reducing $\gamma$
slightly if necessary, assume that the circles of radii $m^p,m^r$ miss
the spectra of the even and odd blocks, respectively. The smaller
$\gamma$ gives stronger conclusions. This choice is uniform in phase.
The return maps at two phases are $AB$ and $BA$ for the two pieces of the
linear evolution, in each parity, so their nonzero spectra coincide.
Compactness leaves only finitely many eigenvalues outside the unit disk.
For either block $M$ and corresponding weight exponent $j=p$ or $r$,
put $B=m^{-j}M$. Let $\Pi_-,\Pi_+$ be the Riesz projections inside and
outside the unit circle for $B$. For $a_n=\delta m^n$, $n\le0$, the equation
$w_{n+1}-Mw_n=f_n$ for $n<0$ has a bounded right inverse in the norm
$\sup_{n\le0}\|w_n\|_X/a_n^j$. Indeed, for $g_n=f_n/a_{n+1}^j$ take
\begin{equation}\label{eq:backinverse}
 \frac{w_n}{a_n^j}
 =\sum_{k=-\infty}^{n-1} B^{n-1-k}\Pi_-g_k
  -\sum_{k=n}^{-1} B^{n-1-k}\Pi_+g_k .
\end{equation}
Negative powers act only on the finite-dimensional exterior space.
The two power sequences decay geometrically by spectral separation.
Uniform bounds follow from norm continuity of $M_\phi$ on the compact phase
circle and resolvent integration on circles just inside and outside
the unit circle. The second sum sets the exterior component of $w_0$
to zero. This choice specifies otherwise free, faster-growing components.

At times $h+nT$ prescribe $v_n=a_n V(\phi)c+w_n$.
The linear term solves the homogeneous recurrence by \eqref{eq:frame}.
Apply \eqref{eq:backinverse} in each parity to $f_n=N_\phi(v_n)$
on the unit ball in the maximum of the two weighted norms.
Equation \eqref{eq:paritybounds} gives forcing of orders $a_n^2$ and
$a_n^{p+1}$, respectively. After division by the weights the image
has norm at most $C\delta^{\gamma/2}$.
The derivative bounds give the same upper bound for its Lipschitz
constant, since $2-p=p+1-r=\gamma/2$.
A sufficiently small $\delta$ gives a contraction.
Evolving between successive iterates, using \eqref{eq:frame} and the
intermediate-time bounds, proves \eqref{eq:parities}.

The orbit is a smooth embedded circle in $L^2$ by uniqueness, least
period and nonstationarity. Its tangent never vanishes. In a small
tubular neighborhood the nearest phase is unique and smooth.
The odd projection is orthogonal to every point of $\Gamma$, so the phase
depends only on the even component and differs from $\theta_t$ by
$O(a^p)$. Applying the smooth least-squares inverse to the odd part gives
$b=ac+O(a^r+a^{p+1})$. Orthogonality also gives
\[
 d^2=a^2\|V(\theta_t)c\|_2^2+O(a^{1+r}+a^{2p}).
\]
Here $2p=1+r$, and $\inf_{\theta,\,|c|=1}\|V(\theta)c\|_2>0$.
Division by $d+F$ proves \eqref{eq:physicalradius}.
Replacing the true initial phase and vector by their measured versions
changes the predicted odd field by $O(a\varepsilon^p+a\varepsilon^{r-1})
=O(a^r)$ for $t\ge0$. This proves \eqref{eq:entryonly}.
The full departure has an additional even error $O(a^p)$.
Normalizing the vectors, whose sizes are comparable to $a$, yields the
two angle estimates.
\end{proof}

\subsection{First crossings and the halving experiment}
For a continuous observable $G$ define
$\tau_G(\rho)=\inf\{t\in[0,h]:G(t)\ge\rho\}$, with infimum of the
empty set equal to infinity. Let $\rho$ be sufficiently small and take
$\varepsilon\le c_0\rho$ for a sufficiently small fixed $c_0>0$.

\begin{corollary}\label{cor:cross}
For the solutions of Theorem~\ref{thm:prepared} there is a constant $K$
independent of $\rho,\varepsilon,\theta,c$ such that
\begin{equation}\label{eq:exitbracket}
 \tau_{\widehat F}(\rho-K\rho^r)
 \ \le\ \tau_d(\rho)\ \le\
 \tau_{\widehat F}(\rho+K\rho^r).
\end{equation}
If $\widehat F'(t)\ge\kappa\rho$ throughout this bracket for a fixed
$\kappa>0$, the difference of the predicted and observed first exit
times is at most $(2K/\kappa)\rho^{2-\gamma}$.
For the fitted amplitude $G(t)=|b(t)|$,
\begin{equation}\label{eq:halving}
 \tau_G(\rho)=\lambda^{-1}\log\!\left(\frac{\rho}{|b(0)|}\right)
 +O(\rho^{2-\gamma}).
\end{equation}
In particular two members of the family with initial asymptotic
amplitudes $\varepsilon,\varepsilon/2$ have fitted-amplitude exit times
differing by $(\log 2)/\lambda+O(\rho^{2-\gamma})$.
\end{corollary}
\begin{proof}
The forecast $\widehat F$ lies between two fixed positive multiples of
$a(t)$. Thus both bounding levels are reached before $h$, and
$a(t)\le C\rho$ up to the first crossing of the higher level, with $C$
independent of $K$ once $K\rho^{r-1}\le1/2$. The uniform error in
\eqref{eq:entryonly} gives \eqref{eq:exitbracket}. Integrating the derivative
bound proves the timing estimate. For $G$ use the identical argument with
$e^{\lambda t}|b(0)|$ in place of $\widehat F$, by \eqref{eq:fit}.
The two bounding times are explicit logarithms.
\end{proof}

For the physical radius the factor $\|V(\theta_t)c\|_2$ may oscillate.
Near a grazing maximum the two ends of \eqref{eq:exitbracket} may
belong to different peaks. Even a very accurate amplitude forecast can
then give a much larger first-passage error. The theorem is an existence
statement for selected trajectories. Its constants depend on the
resolvents in \eqref{eq:backinverse}. Neither spectral dominance of
$\lambda$ nor smallness at a specified experimental radius follows from
the construction.

\subsection{The first correction to the measured phase}
\label{sec:quadratic}
A separate nonresonance condition identifies the first even term.
Suppose $m^2\notin\sigma(M_\theta|_{P_eX})$. Denote by $L_\theta$ the
linearized Navier--Stokes generator at $U(\theta)$ and by $\mathbb P$
the Leray projection. With $q=V(\theta)c$ let $H_2(\theta;c)$ be the
even periodic solution of
\begin{equation}\label{eq:second}
 (\partial_\theta+2\lambda-L_\theta)H_2
  =-\mathbb P[(q\cdot\nabla)q],\qquad
 \chi(\theta;c)=
 \frac{\langle H_2(\theta;c),U'(\theta)\rangle_2}
      {\|U'(\theta)\|_2^2}.
\end{equation}
The period map for the homogeneous equation is $m^{-2}M_\theta$ on
the even space, so variation of constants gives a unique solution,
quadratic in $c$. For a choice of trajectories as in
Theorem~\ref{thm:prepared},
\begin{equation}\label{eq:quadratic}
 \begin{aligned}
 \widehat\theta(t)&=\widehat\theta(0)+t+
 \chi\big(\widehat\theta(0)+t;e^{\lambda t}b(0)\big)\\
 &\quad-\chi\big(\widehat\theta(0);b(0)\big)+O(a^{4-\gamma})
 \pmod{T},\qquad 0\le t\le h.
 \end{aligned}
\end{equation}

To see this, center the iteration at $U+a q+a^2H_2$.
Its equation defect starts at order $a^3$ in odd parity and $a^4$ in
even parity, by \eqref{eq:second}. The same orders hold for its
one-period defect, by Taylor expansion of the smooth flow in the
initial amplitude and equivariance under $a\mapsto-a$ combined with
translation by $\pi$ in $z$. In \eqref{eq:backinverse} take weights
$4-\gamma$ in even parity and $3-\gamma/2$ in odd parity, again
decreasing $\gamma$ slightly to avoid spectral circles.
The even remainder from an odd correction has order
$a\,a^{3-\gamma/2}$, and the odd remainder from an even correction
has order $a\,a^{4-\gamma}$. Thus the same contraction yields
$P_eu=U+a^2H_2+O(a^{4-\gamma})$ and $P_ou=a q+O(a^{3-\gamma/2})$.
The scalar normal equation
$\langle P_eu-U(\widehat\theta),U'(\widehat\theta)\rangle_2=0$
now gives $\widehat\theta(t)=\theta_t+a^2\chi(\theta_t;c)+O(a^{4-\gamma})$.
Subtract the relation at entry and use
$b(0)=\varepsilon c+O(\varepsilon^{3-\gamma/2})$
to obtain \eqref{eq:quadratic}. A single-polarization calculation
of $H_2$ leaves the mixed terms for general $c$ undetermined.

\section{An approach followed by a predicted departure}
\label{sec:approach}
An orbit in Theorem~\ref{thm:prepared} has a past asymptotic to $\Gamma$.
To model a visit from outside a smaller tube, one needs an incoming component
that initially dominates the outgoing wave. The following construction allows
an arbitrarily large ratio of those two components.

\begin{theorem}[Passages with a decaying incident field]\label{thm:incoming}
With the notation of Theorem~\ref{thm:prepared}, one can choose $\beta>\lambda$
and a smooth real unit vector $v$ in $X$ supported at an even pair of
nonzero vertical wave numbers. Put $B(t)=\eta e^{-\beta t}$. For all small
$\varepsilon,\eta>0$, there is a strong solution $u$ on $[0,h]$
such that, for a solution $u_*$ of that theorem,
\begin{align}
  P_e(u-u_*)(0)&=\eta v+O_X(\eta^2+\eta\varepsilon^\xi),\label{eq:inc0}\\
  \|P_e(u-u_*)(t)\|_X&\le C B(t),&
  \|P_o(u-u_*)(t)\|_X&\le C a(t)B(t).\label{eq:inc}
\end{align}
Here $\xi>0$ is independent of the incident amplitudes.
In particular the entry measurement obeys
\[
 b(0)=\varepsilon\{c+O(\varepsilon^{r-1}+\eta)\},
 \qquad \widehat\theta(0)=\theta+O(\varepsilon^p+\eta).
\]
For $a=a(t)$ and $B=B(t)$,
\begin{equation}\label{eq:incpred}
 |d(t)-\widehat F(t)|\le C\{a^r+a\eta+B\}.
\end{equation}
The solution family is selected by boundary conditions on spectral
subspaces. No assertion of attraction of an open set of data is needed.
\end{theorem}

\begin{proof}
Choose $\beta\in(\lambda,2\lambda)$ so the circles of radii
$\sigma_e=e^{-\beta T}$ and $\sigma_o=e^{(\lambda-\beta)T}$ miss the
respective spectra of $M_\theta$. Compactness and phase independence
permit this choice. Take $v$ supported on a sufficiently high even vertical
pair. On this pair the $L^2$ energy estimate bounds the period map by
$\exp(T(\sup\|\operatorname{sym}\nabla U\|_\infty-\nu k_z^2))<\sigma_e$.
Any nonzero spectral value on $X$ is an eigenvalue and obeys that bound.
For \eqref{eq:NS} one may take $k_z=\pm4$ directly by
Appendix~\ref{app:k3}, since $0.545<e^{-2\lambda T}$.
Thus $v$ belongs to the inner Riesz subspace for $\sigma_e$.

Use the section at $nT$, $0\le n\le J=\lfloor h/T\rfloor$.
Write $y_n=u_*(nT)-U(\theta)$ and seek $u(nT)=u_*(nT)+w_n$.
The recurrence for $w$ has linear part $M_\theta$ and forcing
$N_\theta(y_n+w_n)-N_\theta(y_n)$. Divide its two components by
$B_n=B(nT)$ and $D a_n B_n$, respectively, where $a_n=a(nT)$ and $D$ is a
large fixed constant. The scaled operators are $A_i=M_{\theta,i}/\sigma_i$.
For each scaled forcing $g_n$ (divide by the weight at $n+1$), the
solution in scaled variables is
\[
 z_n=A_i^n z_{\rm in}
 +\sum_{j=0}^{n-1} A_i^{n-1-j}\Pi_-g_j
 -\sum_{j=n}^{J-1} A_i^{n-1-j}\Pi_+g_j ,
\]
where $z_{\rm in}=v$ in the even equation and zero in the odd one.
These sums impose initial inner and terminal outer data. Their operator
bounds are independent of $J$, as in \eqref{eq:backinverse}.

On a fixed ball of radius twice a uniform bound for the homogeneous
term plus one, first impose $D\eta\le1$. Parity gives bounds for the
two scaled derivative row sums, respectively,
\[
 C(\delta^p+\eta+D\delta^2),\qquad
 C(D^{-1}+\delta^p+\eta+\delta^2).
\]
Indeed an odd variation enters the even equation with a coefficient
$O(a_n)$ and an even variation enters the odd equation with the same
order. Now choose $D$ large, then $\delta,\eta$ small. The maps are
contractions into the ball since the nonlinear forcing vanishes at
$w=0$. The intermediate-time bounds follow from the same estimates on
intervals of length at most $T$, including the final fractional period.

At $n=0$ the extra scaled even term is bounded by
$C\sum_{j=0}^{J-1}q^j(a_j^p+B_j+D a_j^2)$ for some $0<q<1$.
The $B_j$ sum is $O(\eta)$ and the other two sums are $O(\varepsilon^\xi)$
for $0<\xi<p$ with $qm^\xi<1$, since
$a_j^p\le\delta^{p-\xi}\varepsilon^\xi m^{j\xi}$. This proves
\eqref{eq:inc0}. The phase and coefficient formulas follow from the
even dependence of the fitted phase, smoothness of $V^\dagger$, and
\eqref{eq:inc}. The distance function is $1$-Lipschitz. Comparing first
with $u_*$ and then with the prediction using the perturbed entrance
proves \eqref{eq:incpred}.
\end{proof}

\begin{corollary}[A visit with arbitrarily large scale separation]
\label{cor:incident}
Take $\eta=\kappa\rho$ for fixed sufficiently small $\kappa>0$ and
$\varepsilon=o(\rho)$ as $\rho\downarrow0$. The solutions start inside
the tube of radius $\rho$ at distance comparable with $\rho$, come within
$o(\rho)$ of $\Gamma$, then exit. They therefore enter and leave the smaller tube of radius
$\kappa\|v\|_2\rho/2$. At exit
$a\asymp\rho$, the relative error in the forecast distance and the
angle error in the departing velocity tend to zero. With
\[
 E_\rho=\rho^{2-\gamma}+\eta+(\eta/\rho)
             (\varepsilon/\rho)^{\beta/\lambda},
\]
the first-exit bracket \eqref{eq:exitbracket} holds with $K\rho^r$
replaced by $K\rho E_\rho$. At regular crossings the timing error is
$O(E_\rho)$. The fitted-amplitude delay on halving $\varepsilon$ is
$(\log 2)/\lambda+O(\rho^{2-\gamma}+\eta)$.
\end{corollary}
\begin{proof}
The nonzero vertical mode in \eqref{eq:inc0} is normal to the entire
planar orbit. It gives $d(0)\sim\eta\|v\|_2$. At the time when
$a=\sqrt{\rho\varepsilon}$, both $a$ and $B$ are $o(\rho)$.
The bound $d\le C(a+B)$ excludes early exit while $a<c_1\rho$ for
small fixed $c_1,\kappa$. On $c_1\rho\le a\le c_2\rho$, with $c_2$
large and fixed, $B/\rho\le C(\eta/\rho)(\varepsilon/\rho)^{\beta/\lambda}$.
Apply \eqref{eq:incpred} on this interval. The angular error is
$O(\rho^{p-1}+\eta+B/\rho)$ by \eqref{eq:inc} and the phase fit.
Finally $b(t)=a(t)\{c+O(a^{r-1}+B)\}$ throughout the passage.
Comparison with the two exponential levels proves the delay estimate.
\end{proof}

\subsection{A sufficient check for an arbitrary entrance}
\label{sec:arbitrary}
There is a separate, directly evaluable sufficient condition for an
observed strong solution on a fixed interval. It can be conservative
over a long passage. Define $\bar u(t)=U(\widehat\theta(0)+t)+W(t)$
from \eqref{eq:entryonly}, using the entrance phase and coefficients
of that solution. For the exact frame \eqref{eq:frame} the equation
defect of $\bar u$ is $R=\mathbb P[(W\cdot\nabla)W]$.
For an approximate odd frame one uses the full equation defect.
Put
\[
 \begin{aligned}
 k(t)&=\sup_x\lambda_{\max}(-\operatorname{sym}\nabla\bar u(t,x))-\nu,\\
 E(t)&=e^{\int_0^t k}\|u(0)-\bar u(0)\|_2
 +\int_0^t e^{\int_s^t k}\|R(s)\|_2\,ds.
 \end{aligned}
\]
On the $2\pi$ torus the mean-zero Poincar\'e constant is one. Taking
the energy of $w=u-\bar u$ removes the transport terms by
incompressibility and gives
$\tfrac12\partial_t\|w\|_2^2\le k\|w\|_2^2+\|w\|_2\|R\|_2$.
Scalar comparison yields $\|w(t)\|_2\le E(t)$.
For any nearest phase $\widehat\theta(t)$, parity and minimization give
\[
 \|u(t)-U(\widehat\theta(t))-W(t)\|_2^2
 =\|P_ow\|_2^2+\|P_eu-U(\widehat\theta(t))\|_2^2
 \le \|w\|_2^2 .
\]
Consequently $\tau_{\widehat F+E}(\rho)\le\tau_d(\rho)
\le\tau_{\widehat F-E}(\rho)$, and when $E<\widehat F$ the angular
error is at most $\arcsin(E/\widehat F)$. If the forecast also uses an approximate planar base $\widetilde U$,
compute its full defect and add
$\|\widetilde U(t)-U(\widehat\theta(0)+t)\|_2$ to $E(t)$ when comparing
with $\Gamma$. This follows by the triangle inequality before applying
the projection argument. This estimate makes the role of
the unmodelled entrance component explicit. An entrance test based on
the instantaneous fraction of energy in the selected modes alone
does not bound its later amplification.

\section{Which phases permit an exit?}\label{sec:phases}
Throughout this section use the Taylor--Green orbit and the frame of
Theorem~\ref{thm:pde}. Measure phase in turns $s=\theta/T$, with the origin fixed by the planar
phase condition of Appendix~\ref{app:planar}. Write $q_1=q_*$ for the
enclosed complex profile at $k_z=1$ and $q_2=Gq_*$ for its quarter-shift
partner, suppressing $e^{iz}$. Our normalization is
\[
 V(Ts)c=\sqrt{2}\,\Re\{ e^{iz}(c_1q_1(2\pi s)+c_2q_2(2\pi s))\},
 \qquad c\in\mathbb C^2\simeq\mathbb R^4 .
\]
For $|c|=1$, let $w=|c_1|^2$, $Q(s)=\|q_1(2\pi s)\|_{L^2_{x,y}}$
and $\alpha=\lambda T$. Opposite reflection signs make the profiles
orthogonal at each phase. The parity restriction $k_x+k_y+n$ even gives
$Q(s+1/2)=Q(s)$, so
\begin{equation}\label{eq:envelope}
 A_w(s)^2=\|V(Ts)c\|_2^2=wQ(s)^2+(1-w)Q(s+1/4)^2,\qquad
 H_w(s)=e^{\alpha s}A_w(s).
\end{equation}
The balanced case has period $1/4$ in $A_w$. Relative complex phase is
invisible to this scalar observable. For example, $c=(1,1)/\sqrt2$ and
$(1,i)/\sqrt2$ have the same envelope. At a phase with
$Q(s)=Q(s+1/4)$, which exists by continuity, their fields make an angle
$\pi/4$ after the best common vertical translation. Indeed the normalized
complex correlation has modulus $|1+i|/2$. A time prediction alone
cannot discriminate between these fields.

\begin{theorem}[Exclusion of first-exit phases]\label{thm:phase}
Consider the solutions of Theorem~\ref{thm:prepared} with
$\varepsilon=o(\rho)$, or the incoming solutions of
Corollary~\ref{cor:incident}, as $\rho\downarrow0$.
If $w\ge1/2$, the phase of the first outward exit at distance $\rho$,
in turns modulo $1/2$, avoids
\[
 [1/32,3/32].
\]
For $w=1$ it avoids the larger interval $[1/32,10/32]$.
For $w\le1/2$ the same statements apply to $s+1/4$ with weight $1-w$.
These assertions hold both for the reference phase and for the nearest
phase for sufficiently small $\rho$.
\end{theorem}

\begin{proof}
The enclosures below give, for $w=1$ and $1/2$,
$H_w(s)<H_w(0)$ throughout the first interval, with strict uniform
margins. Since $H_w(s)^2-H_w(0)^2$ is affine in $w$, the inequality
extends to every $w\in[1/2,1]$. The longer interval is checked directly
for $w=1$. Multiplication by the same positive number
$e^{j\alpha/2}$ translates the comparison by any $j/2$. For $w<1/2$
use $A_w(s)=A_{1-w}(s+1/4)$.

At first exit $a\asymp\rho$ and the elapsed time tends to infinity.
Over the preceding period $d(t)=a(t)A_w(\theta_t/T)+o(\rho)$ uniformly,
by \eqref{eq:physicalradius} or \eqref{eq:inc}. If the exit were in
an excluded interval, the distance at the preceding comparison phase
would already have exceeded $\rho$ by a fixed fraction of $\rho$.
This contradicts first passage. The strict gaps persist in slightly
larger intervals, and the measured phase differs by $o(1)$.
\end{proof}

\subsubsection*{The polarization of the connection.}
For the balanced direction of Theorem~\ref{thm:connection}, $w=1/2$.
Both alternatives of Theorem~\ref{thm:phase} apply. In one turn
the excluded intervals are $[1/32,3/32]+j/4$, $j=0,1,2,3$,
of total length $1/4$. The longer exclusion of $9/16$ of a turn
comes from $w=1$ and its quarter-period partner $w=0$.
For a first exit measured from the infinite past along $u_*$,
the same balanced exclusion follows directly from \eqref{eq:past}.
Indeed, the first hit of a distance $\rho$ moves to $-\infty$
as $\rho\downarrow0$, since the distance is asymptotic to a
positive periodic factor times $e^{\lambda t}$. The relative error
on the preceding turn then tends uniformly to zero.

\begin{figure}[t]
\centering\includegraphics[width=\linewidth]{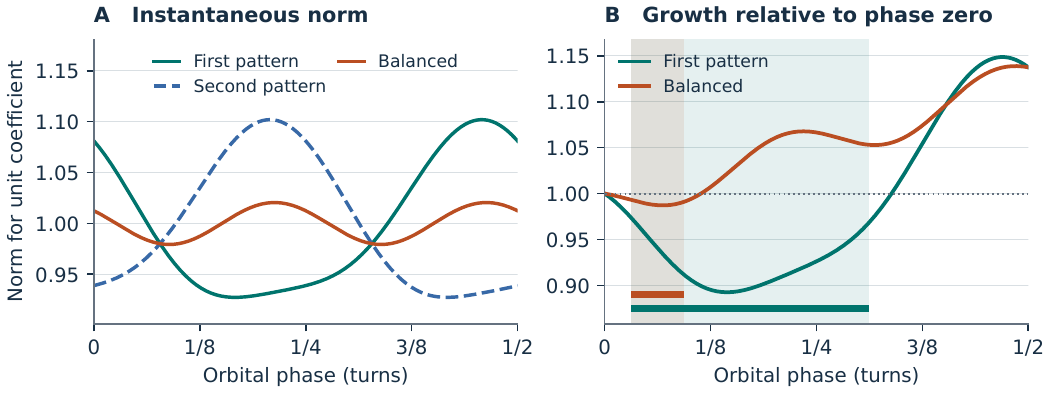}
\caption{Growth within a turn. Left, the two Floquet amplitudes and the
equal-weight amplitude of the Fourier center. Right, amplification from
the beginning of a half-turn, including the exponential growth.
Shading indicates the proved first-exit exclusions for each curve.
The exact bounds are obtained separately from the plotted samples.}
\label{fig:profiles}
\end{figure}

\subsection{A persistent effect on the halving experiment}
For the linearized law introduce the running maximum
$\mathcal R_w(s)=\sup_{r\le s}H_w(r)$.
The first-passage function $J_w(L)=\inf\{s\in\mathbb R:
\mathcal R_w(s)\ge L\}$ satisfies
\[
 J_w(e^{\alpha/2}L)=J_w(L)+1/2.
\]
It follows that $J_w(L)-\log(L)/\alpha$ is periodic in $\log L$.
An interval strictly below a previous value of $H_w$ produces a plateau
of $\mathcal R_w$ and a jump of the generalized inverse. The next result
gives a nonlinear consequence even when a crossing is close to grazing.

\begin{theorem}[Two different halving delays]\label{thm:delay}
Take $w=1$, $\theta=0$, $\rho\downarrow0$ and any integers $j\to\infty$.
For each $L$ in the table, take two solutions with initial asymptotic
amplitudes $\varepsilon=\rho e^{-j\alpha}/L$ and $\varepsilon/2$,
using either Theorem~\ref{thm:prepared} or Corollary~\ref{cor:incident}.
Let $\Delta_\rho$ be the second physical exit time minus the first.
For all sufficiently small $\rho$ and large $j$,
\[
\begin{array}{ccl}
L& &\text{physical delay}\\ \hline
1.210 && \Delta_\rho>(\log 2)/\lambda+0.64,\\
1.105 && \Delta_\rho<(\log 2)/\lambda-0.40.
\end{array}
\]
For the fitted-amplitude observable the delay tends to $(\log 2)/\lambda$
in both cases.
\end{theorem}

\begin{proof}
At $t=(j+s)T$ the two distances divided by $\rho$ tend uniformly on
bounded $s$ intervals to $H_1(s)/L$ and $H_1(s)/(2L)$.
No earlier crossing can occur far to the left since $a/\rho$ there is
arbitrarily small and $B\le\kappa\rho$ with $\kappa$ sufficiently small.
For $L=1.210$ the first solution has crossed by $s=7/16$, while the
second remains inside through $s=53/16$. For $L=1.105$ the first stays
inside through $s=11/32$, while the second has crossed by $s=93/32$.
These comparisons follow from Table~\ref{tab:strict}, using
$H_1(s-1/2)=e^{-\alpha/2}H_1(s)$ to cover all earlier phases.
Now $(46/16)T>12.39$, $(82/32)T<11.05$ and
$11.45<(\log 2)/\lambda<11.75$, with strict inequalities.
The amplitude comparison follows from \eqref{eq:halving} and
Corollary~\ref{cor:incident}.
\end{proof}

\begin{table}[t]
\centering\small
\begin{tabular}{@{}llrl@{}}
\toprule
Weight $w$& Value & & Enclosure\\ \midrule
1 & $H_1(0)$ && $>1.078$\\
1 & $\sup_{[1/32,10/32]}H_1$ && $<1.060$\\
$1/2$ & $H_{1/2}(0)$ && $>1.010$\\
$1/2$ & $\sup_{[1/32,3/32]}H_{1/2}$ && $<1.009$\\
1 & $H_1(7/16)$ && $>1.220$\\
1 & $\sup_{[-1/2,53/16]}H_1$ && $<2.400$\\
1 & $\sup_{[-1/2,11/32]}H_1$ && $<1.100$\\
1 & $H_1(93/32)$ && $>2.230$\\
\bottomrule
\end{tabular}
\caption{Outward bounds on the exact Floquet envelopes. The strict gaps
allow passage from a linear profile to the nonlinear distance without a
derivative assumption at the crossing.}\label{tab:strict}
\end{table}

\subsection{Reproducing the phase inequalities}
The integer calculation in \texttt{laws/verify\_profile.py} uses the
same horizontal coefficient representatives as the bordered solve and
reconstructs the vertical component from incompressibility. It allows
the wider bounds $|\lambda-\lambda_0|\le 0.00077$ and
$4.31015306<T<4.31016785$, giving $0.254<\alpha<0.261$.
The time-trace inequality in Appendix~\ref{app:planar} also applies
with $s=1+|k_h|^2$. Consequently the error in each instantaneous norm
is below $0.0021$, even allowing $0.00077$ in the space-time solution
norm and flooring the real and imaginary horizontal components at
precision $2^{-100}$. The latter error is bounded by
$49\cdot33\cdot2\cdot33\cdot 2^{-100}$ in the instantaneous vector norm.
The same error applies to the balanced norm by the triangle inequality
in the weighted direct sum.

For the rounded profile, its squared norm is a polynomial
$C_0+2\Re\sum_{j=1}^{48} C_j e^{2\pi ijs}$ with exact dyadic
autocorrelations. Its second derivative has absolute value bounded by
$2(44/7)^2\sum_j j^2(|\Re C_j|+|\Im C_j|)<77$.
We use interval Horner evaluation on a 2048 point grid in turns,
enclosing roots of unity by half-angle formulas and integer square roots.
The linear interpolation error in the squared norm is less than
$77/(8\cdot2048^2)$. On each mesh cell the bounds on the two endpoints
are enlarged by this amount, then square roots and the profile error
are applied. The exponential is bounded at cell endpoints using a
degree-18 Taylor sum on $[0,1]$, a remainder below $2/19!$ and reciprocals
for negative arguments. This proves Table~\ref{tab:strict}.

\subsection{Perturbing a passage in the full phase space}\label{sec:robust}
The two preceding theorems use solutions constructed with spectral
boundary conditions. A different estimate gives a sufficient tolerance
for errors in the initial field, without prescribing their direction.

\begin{corollary}[A neighborhood of a passage]\label{cor:robust}
Let $v$ be one of the reference solutions of Theorem~\ref{thm:phase},
and fix $M_0<\infty$. For $\rho\downarrow0$ and $\varepsilon=o(\rho)$
allow arbitrary $u_0\in X$ satisfying
\begin{equation}\label{eq:tol}
 \|u_0\|_X\le M_0,\qquad
 \|u_0-v(0)\|_2\le \rho(\varepsilon/\rho)^{31}.
\end{equation}
For each fixed large $C_0$, a strong solution with this initial value
exists up to $t_0=\lambda^{-1}\log(C_0\rho/\varepsilon)$ and
\[
 \sup_{0\le t\le t_0}\frac{\|u(t)-v(t)\|_2}{a(t)}
 \ \le\ C(\varepsilon/\rho)^{31-1.841/\lambda}=o(1).
\]
For $C_0$ sufficiently large the excluded first-exit phases still
hold, using the polarization of the reference solution. The two strict
delay inequalities of Theorem~\ref{thm:delay} persist under independent
perturbations satisfying \eqref{eq:tol} for the respective amplitudes.
\end{corollary}
\begin{proof}
Write $z=u-v$ and $d_0(t)=\|U(\theta_t)-U_0(\Omega\theta_t)\|_\infty$,
where the center is evaluated in angular phase. The reference solution
differs from $U(\theta_t)$ in $X$ by at most $C(a+B)$, with $B=0$
for a pure departure. The energy identity for $z$ contains only the
strain of $v$ besides dissipation. Use \eqref{eq:allcomp} and integrate
by parts in the term with the base error as in \eqref{eq:energy-k3}.
While a strong solution exists,
\[
 \tfrac12\partial_t\|z\|_2^2
 \le \big[1.84+d_0^2/.004+C(a+B)\big]\|z\|_2^2.
\]
The integral of $a+B$ through $t_0$ is uniformly bounded, and the
period mean of $d_0^2$ is at most $10(5\cdot10^{-8})^2$.
Allowing for a fractional period yields
$\|z(t)\|_2\le C e^{1.841t}\|z(0)\|_2$. Since
$1.841>\lambda$, the ratio of this upper bound to $a(t)$ is largest
at $t_0$. Substitution of \eqref{eq:tol} proves the claimed estimate
since $1.841/\lambda<31$ by Theorem~\ref{thm:pde}.

For completeness, this estimate closes continuation in $X$.
Let $K$ exceed both $M_0$ and the uniform $X$ bound on $v$ by one.
Data bounded by $K$ have a common short existence time $l>0$ and a
common $X$ bound on that interval by the mild equation. There
$\|z(l)\|_X\le C_l\sup_{[0,l]}\|z\|_2$.
Indeed the flux difference is a sum of products of $z$ with $u,v$,
bounded in $H^b$ by $C\|z\|_{H^b}$ for $0\le b\le s$ by Sobolev
multiplication. In the Duhamel integral a gain of $\alpha<1$
derivatives beyond $b$ costs $(t-r)^{-(1+\alpha)/2}$. Starting from
$b=0$, use a finite sequence of gains to $s$ on nested intervals
with increasing left endpoints strictly below $l$. The heat term is
bounded at each step by the positive time separation. This proves
the smoothing estimate. Thus each new endpoint lies in the same
$K$ ball for small $\rho$. Induction and a last partial step suffice.

The distance to $\Gamma$ changes by at most $\|z\|_2$ and the fitted
phase by $O(\|z\|_2)$ in the tube. The first-exit and delay proofs use
strict margins of order $\rho$, so they apply unchanged.
\end{proof}
The power $31$ compares a uniform energy bound with the selected
growth rate. It gives a conservative sufficient radius, with no claim
of sharpness. In particular a fixed relative fitting tolerance at
entry does not imply \eqref{eq:tol} on long visits.

\section{Predicting exits from one velocity field}\label{sec:data}
We now test whether solutions from a specified family of initial data
exhibit the predictions of the local theory. Hereafter all trajectory,
shooting and stability measurements refer to floating-point
discretizations. In particular the asymptotic estimates above do not
supply a certified error at the test radius $0.05$.

\subsection{Evolution and measurements}
The discretization retains $|k_i|<N/3$ on each axis, excluding the
zero vector. Products are computed on an $N^3$ grid, with the
rotational nonlinearity $\mathbb P(u\times\operatorname{curl}u)$
and the prescribed steady force. We use integrating-factor fourth-order
Runge--Kutta. In detail, write $D=\nu\Delta$, $E=e^{hD}$,
$E_{1/2}=e^{hD/2}$ and $B$ for the projected nondiffusive right-hand
side. The stages and update are
\begin{align*}
 k_1&=B(u), &k_2&=B(E_{1/2}(u+hk_1/2)),\\
 k_3&=B(E_{1/2}u+hk_2/2), &k_4&=B(Eu+hE_{1/2}k_3),\\
 u^+&=Eu+\tfrac h6\{Ek_1+2E_{1/2}(k_2+k_3)+k_4\}.
\end{align*}
Here $h$ denotes the numerical time step. Distances in the forecasts
use the spatial projection of the planar Fourier center $U_0$ on the
same grid. We minimize the difference from its planar component over
time phase, tracking the local minimum with periodic rescans of the
full circle. The observed distance includes every retained component.
For the unstable frame we use the projected numerical profile and its
quarter-shift partner. In the notation of \eqref{eq:entryonly} the
numerical forecast is
\begin{equation}\label{eq:gridforecast}
 W_N(s)=e^{\lambda_Ns}V_N(\widehat\theta_0+T_0s/T_N)b_0,
 \qquad \widehat\tau=\inf\{s\ge0:\|W_N(s)\|_2\ge0.05\},
\end{equation}
where $s$ is elapsed time and $T_0=2\pi/\Omega_0$.
The continuum-center version sets $\lambda_N=\lambda_0=
0.05976285550528512$ and $T_N=T_0$. The grid version takes its rate
and period from an independent finite-dimensional return and
variational calculation. Both use the same numerical shape.

For a predicted departure $W$ and the observed residual $r$ at the
\emph{forecast time}, the angle $\psi$ is given by
\[
 \cos\psi=\max_{\ell\in[0,2\pi)}
  \frac{\langle W, g_\ell r\rangle}{\|W\|_2\|r\|_2},\qquad
 g_\ell r(x,y,z)=r(x,y,z+\ell).
\]
The maximization reduces to the modulus of a single complex inner
product. One common translation leaves the relative phase of the
patterns intact. In the primary score $r$ is measured from the closest
planar phase at that time. We also fix the phase to the entrance clock
and suppress the translation fit to obtain a fully locked score.
This distinction matters since a tangential shift of only $0.005$ in
time can contribute appreciably to a residual of norm $0.05$.

\subsection{Three paired interventions}
As a control we initialize near the projected cycle with one
polarization, using starting phases $0.37,1.49,2.71$ in time units,
amplitudes $0.003,0.0035,0.0028$ and a solenoidal noise field of norm
$0.0003$. Each partner uses half the signal with exactly the same noise.
Here $N=32$, $h=0.02$, and the archived crossing estimates interpolate
samples spaced by $0.1$. The fitted coefficient is estimated afresh in
each member of a pair. The measured delays between first crossings are
\begin{center}
\begin{tabular}{@{}rrrr@{}}
\toprule
Phase & Coefficient level $0.025$ & Distance $0.05$ & Predicted distance delay\\
\midrule
0.37&11.533&10.909&10.930\\
1.49&11.821&12.714&12.702\\
2.71&11.647&12.564&12.626\\
\bottomrule
\end{tabular}
\end{center}
The exponential doubling time is $11.598$ for the center rate.
Including the varying norm of the unstable field accounts for the
larger spread in the physical delays. The largest absolute error in
an individual exit time was $0.081$ or less. A separate quadratic
calculation using \eqref{eq:second} reduced the maximum estimated
fixed-clock angular error from $16.68^\circ$ to $10.79^\circ$. These scores interpolate
the planar field, first vertical harmonic and nonplanar norm separately
at the archived cadence. The correction moves the reference point on
the planar orbit. The observed improvement does
not verify the nonresonance premise in Section~\ref{sec:quadratic}.

\subsection{Visits from the laminar equilibrium}
For the remaining runs the initial field is $2f$ plus filtered
solenoidal Gaussian noise of norm $0.06$. The prescribed filter is
$e^{-|k|^2/9}$. At times $10,12,14,\ldots$, fit the nearest planar phase
and the two complex coefficients to the $k_z=1$ field. We take the
first sample with all of the following properties.
\begin{itemize}
\setlength{\itemsep}{1pt}
\item the discrepancy in $k_z=0$ is at most $0.025$,
\item the norm of the nonplanar velocity and the Euclidean norm of
the coefficient pair both lie in $[10^{-5},0.005]$,
\item the unexplained fraction in $k_z=1$, in norm, is at most $0.25$,
and the fitted pair accounts for at least $90\%$ of the entire
nonplanar norm.
\end{itemize}
This rule selects a stage of a visit at which the unstable patterns
are already visible. It does not forecast when that stage will start.
Only the phase and coefficients at that sample enter
\eqref{eq:gridforecast}. A time series is used to detect the first
eligible sample.

\subsubsection*{Resolution experiment.}
A preliminary realization (seed 557021) used the same initial Fourier
field at two resolutions. The $24^3$ discrepancy motivated the
grid correction. That correction was then fixed for the new tests
below. Seed 657233 did not meet the entry rule by its stopping time
$205$. The corrected grid parameters were obtained by periodic shooting
and a tangent solve with 192 steps per period.
\begin{center}
\small
\begin{tabular}{@{}lrrrrr@{}}
\toprule
Forecast & Entry & Exit forecast & Observed exit & Signed error & $\psi$\\
\midrule
$24^3$, center &160&300.5351&301.6105&$-1.0754$&$6.81^\circ$\\
$24^3$, grid &160&301.6020&301.6105&$-0.0085$&$4.29^\circ$\\
$32^3$, center &156&297.3890&297.3968&$-0.0079$&$3.51^\circ$\\
$32^3$, grid &156&297.3852&297.3968&$-0.0116$&$3.51^\circ$\\
\bottomrule
\end{tabular}
\end{center}
The time steps were $0.025$ and $0.02$. We evaluated full fields at
the indicated times by a final short Runge--Kutta step. Interpolating
the $k_z=1$ field and the total norm separately from $0.2$-spaced
outputs gives $5.60^\circ$ in the third row. The direct angle at that
time is $3.51^\circ$, increasing to $13.80^\circ$ when measured from
the entrance clock. The absolute exit times on the two grids differ
by $4.21$ time units, much larger than either within-grid error.

At $24^3$, replacing the growth rate alone gives $301.6385$ and
replacing the period alone gives $300.4967$. The factor
$\exp[(0.05976286-0.05932890)140]\simeq1.063$ explains the sensitivity.
A separate 384-step calculation gave rates $0.05932904$,
$0.05976797$ and $0.05976282$ on grids of size $24,32,40$.
Accurate prediction conditional on the measured entry on a given grid
does not imply comparable accuracy for the full evolution from $t=0$.

\subsection{A fixed test on eight new initial fields}
The design specified seeds 121201--121208, $N=24$, $h=0.025$,
one entry per field, a forecast horizon of 160 and a run end of 400
before the eight integrations. The primary predictor used
$\lambda_N=0.05932890366$ and $T_0/T_N=1.000417005$.
The comparison held the unstable field at its entry shape while
applying the same exponential. Its crossing time is its own prediction.
Its direction is scored also at the moving pattern's forecast time to
isolate the effect of the waveform.
We searched the predicted squared norm on a time mesh of $0.001$ and
refined its first bracket. Observed crossings use integrator steps and
a final fractional step. A second FFT implementation checked the
intermediate steps from the stored checkpoints. The result describes
the sampled and refined crossings of the numerical solution.

\begin{figure}[t]
\centering\includegraphics[width=\linewidth]{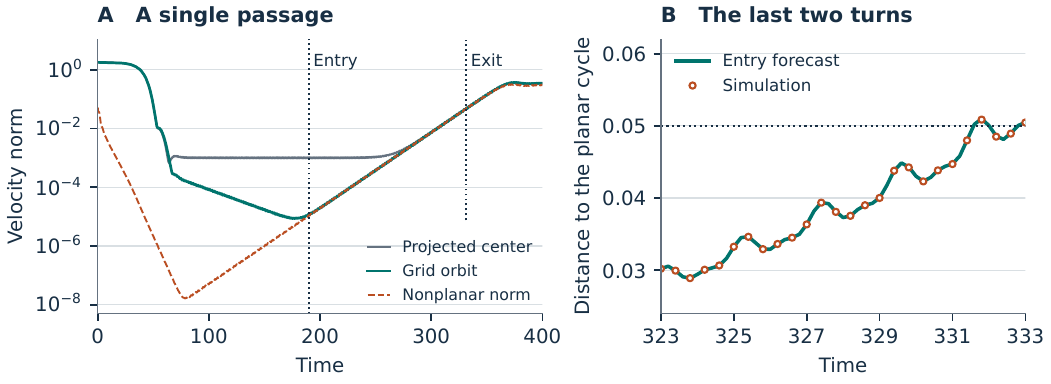}
\caption{Seed 121201, full approach and departure. The first eligible
sample is at $190$, after closest approach. The nonplanar norm is
computed directly from positive vertical wave numbers. The predicted
curve on the right uses that single entry field. The distance
threshold is $0.05$.}\label{fig:passage}
\end{figure}

All eight fields reached the entry rule. Seven crossed the threshold
by $t=400$ (Table~\ref{tab:independent}). Their leads ranged from
$140.66$ to $143.63$ time units, about 33 periods. The projected
pair accounted for $0.999993$--$0.999997$ of the nonplanar norm at the
eight entries. The gate selected exceptionally well aligned states.
The observed phase at exit, adjusted by adding $1/4$ when $w<1/2$ and
reducing modulo $1/2$, ranged from $0.330$ to $0.436$ turns. These
measurements are consistent with the common exclusion of
Theorem~\ref{thm:phase}. The phase comparison was exploratory.
Seven exits cannot establish an exclusion interval empirically.

\begin{table}[t]
\centering\small
\begin{tabular}{@{}rrrrrrrr@{}}
\toprule
Seed & Entry & $w$ & Forecast & Exit & Error & $\psi$ & Frozen $\psi$\\
\midrule
121201 &190&.744&331.5761&331.5832&$-.0072$&$4.05^\circ$&$43.07^\circ$\\
121202 &206&.806&349.5561&349.5571&$-.0010$&$4.60^\circ$&$85.33^\circ$\\
121203 &200&.144&340.6525&340.6588&$-.0063$&$4.05^\circ$&$87.64^\circ$\\
121204 &206&.927&346.6732&346.6769&$-.0037$&$4.26^\circ$&$88.80^\circ$\\
121205 &200&.301&340.7317&340.7411&$-.0094$&$4.14^\circ$&$89.58^\circ$\\
121206 &262&.951&402.9695&$>400$&---&---&---\\
121207 &190&.087&332.4806&332.4841&$-.0034$&$4.34^\circ$&$28.83^\circ$\\
121208 &160&.262&303.6312&303.6325&$-.0013$&$4.55^\circ$&$85.78^\circ$\\
\bottomrule
\end{tabular}
\caption{First eligible entry in each new run. The primary forecast
uses the fixed $24^3$ rate and period. The weight is the fraction of
squared coefficient norm in the first polarization.
Errors are forecast minus observation, computed before rounding. Both
angles use the moving predictor's timestamp.}
\label{tab:independent}
\end{table}

The grid predictor was early in all seven cases. Its median absolute
error was $0.00369$, compared with $1.104$ for the same rate with the
shape held fixed. The median angular errors at identical times were
$4.26^\circ$ and $85.78^\circ$. Fixing the reference phase and vertical
translation at entry gave $14.52^\circ$ for the moving pattern.
The continuum-center forecast on this coarse grid gave a median
absolute timing error of $1.833$ and beat its own frozen-shape timing
in only three cases. A second integration kernel rechecked 45,258
post-entry steps, restarting at the $0.2$-spaced checkpoints. The
crossing times agreed within $4\times10^{-12}$, a reproducibility
check at the same discretization. A separate continuation of seed
121206 gave an exit at $402.9741$ and an angle of $4.03^\circ$. This
post-horizon observation is excluded from the seven-case summaries.

\subsubsection*{How much information is supplied by the orbit?}
A comparison added after the test design used the 121 observations
from the preceding 24 time units including entry. We first fitted a
period in $[3,6]$ by least squares on the planar velocity with eight
temporal harmonics of each sign. We then fitted an exponential rate
in $[0,0.15]$ multiplying a periodic series of the same order for the
$k_z=1$ field. The fit used the common trigger and no future samples.
Its median absolute timing error was $0.00304$ and its median
direction error $4.257^\circ$. It recovered periods between
$4.30836375$ and $4.30836378$. The long approach itself thus contains
enough data to learn a comparably accurate predictor. The precomputed
orbit achieves this accuracy from a single phase and two complex
coefficients once the entry has been detected.

Figure~\ref{fig:passage} shows why a consistent spatial reference is
important when measuring the approach. For seed 121201 the minimum
sampled distance to a separately computed $24^3$ orbit was
$8.42\times10^{-6}$ at $177.2$, whereas the distance to the projected
continuum center at that time was $1.01\times10^{-3}$. For this
diagnostic we used 172 steps per period and temporal Fourier
interpolation of the grid orbit. The subsequent comparisons use
the common projected center prescribed by the protocol.

\begin{figure}[t]
\centering\includegraphics[width=\linewidth]{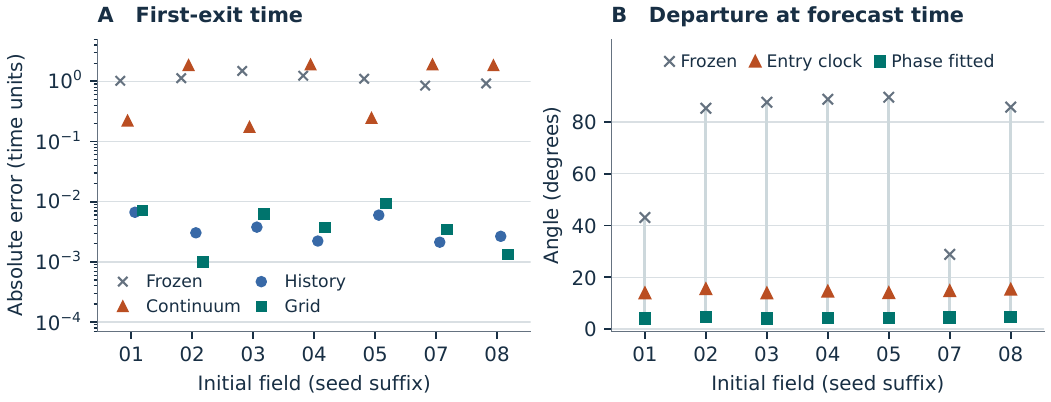}
\caption{New starts with an exit before the fixed end time.
Left, timing errors for a frozen pattern, the continuum center,
a periodic fit to the preceding 121 observations, and the precomputed
grid model. Right, directional errors evaluated at the same grid
forecast time. The frozen and moving shapes use the fitted planar
phase. The entry clock fixes that phase in advance.}
\label{fig:test}
\end{figure}

\subsection{Residence versus recurrence}
Three further starts, preceding the eight tests, were sampled
at spacing $0.5$ through $450$. Here the tube radius was $2\%$ of
the planar velocity norm, approximately $0.0528$. The lower count
accepts a measured close phase after allowing for the spatial tail
and the certified orbit error. For the upper count, nonplanar norm
alone excludes samples outside any symmetry copy. A conservative
normalization interval $[2.637,2.63803]$ for the exact planar norm
is obtained by enclosing the Fourier autocorrelation of $U_0$ and
adding the trace error. This also avoids treating a typical orbit norm
as a uniform lower bound.
\begin{center}
\begin{tabular}{@{}rrrrl@{}}
\toprule
Seed & $N$ & Of 901 & Last 201 & Main confirmed sample span\\ \midrule
222901 &24&566--676&0&54.5--337.0\\
391973 &24&611--724&23--24&56.0--360.5\\
91982 &32&570--679&0&54.5--339.0\\ \bottomrule
\end{tabular}
\end{center}
Each trajectory had one long confirmed passage. Seed 391973 showed
a single additional close sample at $362$ after two outside samples,
with the unstable coefficient still growing. Every sample from $365$
through $450$ in all three runs was outside. The brackets concern the
stored numerical fields and do not count visits between samples.
A large residence fraction here can be generated by one transient.

\section{After the departure}\label{sec:destination}
\subsection{A second periodic solution of the discretization}
To identify a possible destination we selected seed 222901 because its
late nonplanar norm appeared nearly periodic. A scalar norm can fold
two different states onto one value. We therefore stored the complete
Fourier velocity on the $24^3$ grid. Fitting a time shift on
$390$--$420$ gave $4.11045$. With this shift held fixed, the normalized mismatch
$[\sum_t\|u(t+P)-u(t)\|_2^2/\sum_t\|u(t)\|_2^2]^{1/2}$ was $0.00330$ over $425$--$445$. The planar period gave $0.1798$.
On $825$--$845$ a new local fit gave $4.096279$ and a relative mismatch
of $1.39\times10^{-5}$. This drift motivated a shooting calculation.

Let $\Phi_\tau$ denote the numerical evolution through time $\tau$ with
a fixed number of steps and $S$ the pushforward under
$(x,y,z)\mapsto(\pi-x,\pi-y,z+\pi)$, acting on components by
$(-,-,+)$. Motivated by the observed half-return, we solved
\[
 g_\ell S\Phi_{P/2}(u)=u
\]
for the state, duration and shift using Newton--Krylov iteration.
Two phase conditions keep the state correction orthogonal to the
time and vertical-translation generators at the reference state.
The time column used the continuous vector field at the endpoint.
As $S$ is an involution commuting with vertical translations and
the flow, $g_{2\ell}\Phi_P(u)=u$. We checked the ordinary
unshifted full return independently. Starting from $t=850$, the
coarsest solve changed the velocity by $4.65\times10^{-4}$ in
absolute norm. The nonplanar norm at the resulting section was
$0.30171$. All fitted half-shifts had magnitude less than $3\times10^{-14}$.

\begin{table}[t]
\centering\small
\begin{tabular}{@{}rrrrrr@{}}
\toprule
$N$ & Steps per period & $P$ & Relative closure & $\mu_1$ & $\mu_2$\\
\midrule
24&164&4.09627847&$1.01\times10^{-13}$&0.949885&0.936564\\
24&328&4.09627801&$2.71\times10^{-13}$&0.949885&0.936564\\
32&208&4.09643219&$1.43\times10^{-14}$&0.950528&0.937164\\
40&208&4.09643299&$2.13\times10^{-14}$&0.950520&0.937150\\
\bottomrule
\end{tabular}
\caption{Three-dimensional periodic shooting at $\nu=1/4$.
Closure is $\|\Phi_P(u)-u\|_2/\|u\|_2$.
The final columns are the two largest computed nontrivial full-period
multipliers. Small residuals measure consistency in the discrete map.}
\label{tab:shoot}
\end{table}

We differentiated all four stages of the time step, using
$\mathbb P(v\times\operatorname{curl}u+u\times\operatorname{curl}v)$
for the linearized quadratic term. Real Arnoldi iteration on the
symmetry-adjusted half-return used 40--48 vectors with two
orthogonalization passes. We removed the two neutral generators and
squared the resulting Ritz values for the period. Perturbations were
allowed outside the spatial symmetries of the computed solution.
A second iteration including the neutral directions on $24^3$ and
$32^3$ recovered two unit values and the same leading nontrivial pair.
On $40^3$ the next pair was approximately $0.82909\pm0.05058i$.
This finite Krylov calculation estimates the leading rates.
The independent contour count in Appendix~\ref{app:spectral3}
excludes unseen unstable directions in the infinite-dimensional
problem. It gives a weaker numerical rate but controls all of
the spectrum.

\subsection{Approach to the computed orbit}
Starting at the discovery field at $t=850$, propagate its displacement
from the shooting solution by the tangent map for 32 returns.
Compare this with direct nonlinear evolution, projecting both
displacements off the two fixed neutral generators only at scoring.
The tangent prediction for the retained norm after 32 periods was
$0.136712$ times its initial value. The measured fraction was
$0.136703$. Across the returns, the largest relative vector error was
$0.00140$ or less and the largest angle was below $0.080^\circ$.
This comparison reuses the field that initialized shooting.

For a separate test we continued seed 121201 from $t=400$ to $850$.
The choice of realization and thresholds preceded the continuation,
after its first exit and its nonplanar norm at $400$ were known.
At $810$ we fitted one discrete symmetry of the forcing, one vertical
translation and one time phase. We then advanced the reference orbit
at its own period with no further fitting. The prescribed criterion
required relative errors below $1\%$ in the full velocity and $5\%$
in the nonplanar part, each normalized by the corresponding reference
norm at all 41 integer times from $810$ through $850$. The maxima were
$0.0258\%$ and $0.227\%$ or less, respectively.

After this result we applied the same protocol to the seven remaining
fields, including the trajectory whose planar exit lay beyond the
primary observation window. All seven passed. Over the eight runs the
largest sampled discrepancies were below $0.178\%$ of total velocity
and $1.533\%$ of nonplanar velocity. Separate discrete symmetry copies
were allowed at the first alignment. Each comparison used 164 samples
of the shooting orbit over a period, Fourier interpolation in time and
the same fitted transformation at all subsequent times.

A retrospective test compares contraction over exactly nine periods.
Let $D_j$ be the full velocity mismatch at $810+jP$, using the
alignment fixed at $810$. At $810+9P=846.8665\ldots$ the eight ratios
$D_9/D_0$ ranged from $0.62173$ to $0.63021$, with median $0.62859$.
The two leading computed multipliers give $\mu_1^9=0.62956$ and
$\mu_2^9=0.55442$ on this grid. Evolving the reference with the
trajectory step and a final fractional step instead of returning to
the initial reference point changed each ratio by less than
$1.7\times10^{-6}$. Agreement with the first rate is evidence for
dominance of that decaying component in these late records. A general
linear combination need not have that decay ratio.

\begin{center}
\small
\begin{tabular}{@{}rrrrr@{}}
\toprule
Seed & Max. full (\%) & Max. nonplanar (\%) & $10^3 D_0$ & $D_9/D_0$\\
\midrule
121201&0.0258&0.2261&0.6804&0.62173\\
121202&0.0210&0.1858&0.5543&0.62921\\
121203&0.0725&0.6318&1.9127&0.62648\\
121204&0.1776&1.5325&4.6854&0.62999\\
121205&0.0110&0.0971&0.2899&0.62691\\
121206&0.1667&1.4703&4.3969&0.63021\\
121207&0.0685&0.5906&1.8064&0.62878\\
121208&0.0084&0.0744&0.2218&0.62840\\
\bottomrule
\end{tabular}
\end{center}
The same destination for all eight trajectories leaves no variation
from which to infer a rule selecting between successors. A constant
prediction of this destination fits all eight records.

\begin{figure}[t]
\centering\includegraphics[width=\linewidth]{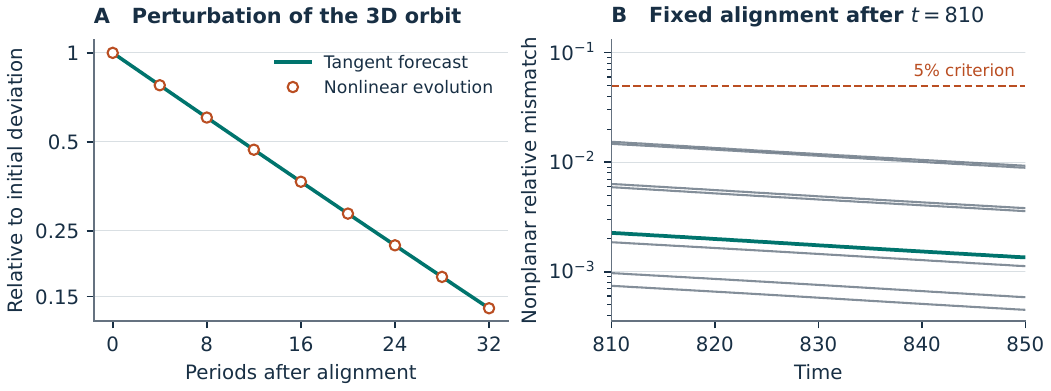}
\caption{Approach to the computed three-dimensional orbit. Left,
linearized and nonlinear evolution near the shooting state, measured
after projection off the two neutral directions. Right, nonplanar
discrepancy after a single alignment on the additional runs. The
first test is in teal. The remaining runs use the same procedure.}
\label{fig:arrival}
\end{figure}

\subsection{Relation to the planar branch}\label{sec:branch}
At the coarsest spatial resolution, using 164 steps per period, we
continued the three-dimensional solution by constraining a signed
projection of its first vertical harmonic and solving for viscosity.
The measured norm $A$ of the $|k_z|=1$ component, viscosity and period
on the resulting branch are
\begin{center}
\begin{tabular}{@{}rrr@{}}
\toprule
$A$ & $\nu$ & $P$\\
\midrule
0.220066&0.25357966&4.150422\\
0.140049&0.25595030&4.188136\\
0.070008&0.25712341&4.207472\\
0.025000&0.25745903&4.213098\\
0.008000&0.25750287&4.213836\\
\bottomrule
\end{tabular}
\end{center}
The relative full-return residuals were below $8.5\times10^{-12}$.
Quadratic extrapolation in $A^2$ from the last three points gives
$\nu_*\simeq0.25750787$, $P_*\simeq4.2139205$.
At these parameters the extrapolated planar state had relative return
discrepancy $1.54\times10^{-10}$. Its normalized extrapolated transverse
direction $q$ satisfied
$\|D\Phi_{P_*}q-q\|_2<7.7\times10^{-10}$.
The corresponding geometric Reynolds number
$\sqrt{8\pi}/\nu_*\simeq19.47$ and the observed branch behavior are
consistent with the numerical bifurcation diagram in \cite[Fig.~3]{Berg}.
Neither branch uniqueness nor a bifurcation in the infinite-dimensional
equations follows from this extrapolation.

\section{From an expanding direction toward the nonplanar cycle}
\label{sec:direct}
The noisy starts establish neither membership in the unstable manifold
nor convergence as $t\to+\infty$. We therefore conducted a separate
shooting experiment starting on an expanding tangent line. We also
enclose a finite segment of the full equation in the middle of this
transition.

\subsection{A quantitative unstable trajectory in the connecting symmetry class}
\label{sec:launch}
The negative end of a connection can be constructed with a computable
error in the initial state. Restrict to the common fixed space $\mathcal H$
of the pushforwards by $(x,y,z)\mapsto(-x,-y,z+\pi)$ and
$(x,y,z)\mapsto(x,y,-z)$. These two spatial symmetries preserve the
equation. At positive vertical index one, let
$Jv=\operatorname{diag}(1,1,-1)\overline v$ in horizontal physical
variables, and put $q_s=(q_*+Jq_*)/2$ in the notation of
Appendix~\ref{app:transverse}. Since the exponent is real, $q_s$ is
a Floquet profile. For any $c_1,c_2\in\mathbb R$ with $c_1^2+c_2^2=1$,
write
\[
 q(t)=\sqrt2\,\Re\!\left[e^{iz}(c_1q_s+c_2Gq_s)
             (\Omega(\theta+t))\right],\qquad a(t)=\varepsilon e^{\lambda t}.
\]
The profiles are nonzero and orthogonal by the coefficient bounds
below and their opposite reflection characters. In particular,
$c_1=-c_2=1/\sqrt2$ gives the profile invariant under the quarter
shift $G$ combined with vertical translation by $\pi$, since $G^2q_s=q_s$.

\begin{theorem}[A certified starting set]\label{thm:launch}
At every phase $\theta$ and for $0<\varepsilon\le 10^{-5}$ there is
a smooth solution $u$ of \eqref{eq:NS} on $(-\infty,0]$ in $\mathcal H$
such that, at all $t\le0$,
\begin{align}
 \|u(t)-U(\theta+t)-a(t)q(t)\|_2&\le 10400\,a(t)^2,\label{eq:launch}\\
 \|\nabla(u(t)-U(\theta+t))\|_2&\le 300\,a(t).
\end{align}
The corresponding ball about the polynomial approximation
$U_0+\varepsilon q_0$ at $t=0$ has radius at most
$1.36\cdot10^{-7}+0.00024\,\varepsilon+10400\,\varepsilon^2$.
Here $q_0$ uses the symmetry-projected polynomial seed in place of $q_*$.
\end{theorem}
\begin{proof}
See Appendix~\ref{app:launch} for the finite estimates and the
negative-time limiting argument. The key improvement over the
unweighted energy estimate is the rate $0.10<2\lambda$, which
permits integrating the quadratic error all the way from the past.
\end{proof}
The ball contains a point on a genuine unstable trajectory. Its other
points need not have this property. To prove a connection by forward
evolution one must propagate the uncertainty through to a trapping
neighborhood or otherwise control the image of the unstable set.

\subsection{Nonresonance in the invariant space of the departing waves}
\label{sec:graph}
Let $\mathcal Y\subset X$ be the fixed space of horizontal inversion
combined with translation by $\pi$ in $z$, without imposing vertical
reflection. Both $U$ and all four real columns of the frame $V$ in
Section~\ref{sec:phases} belong to $\mathcal Y$. Indeed horizontal
inversion acts by $-1$ on each of the two complex profiles.
The quadratic forcing in \eqref{eq:second} therefore lies in
$P_e\mathcal Y$, even for mixed polarizations.

\begin{corollary}[An analytic family of departing solutions]\label{cor:graph}
For the orbit of Theorem~\ref{thm:pde}, at every phase,
\[
 r_{\mathrm{sp}}(M_\theta|_{\mathcal Y})
 \le \exp(.10004T)<m^2 ,
\]
where $r_{\mathrm{sp}}$ denotes spectral radius.
There is a unique germ of a family $\Psi_\theta(b)\in\mathcal Y$,
periodic in $\theta$ and real analytic in $b\in\mathbb R^4$, with
\begin{align*}
 \Psi_\theta(0)&=U(\theta),&
 D_b\Psi_\theta(0)&=V(\theta),\\
 S_t\Psi_\theta(b)&=\Psi_{\theta+t}(e^{\lambda t}b)
 \quad (t\ge0,\ e^{\lambda t}|b|\text{ small}).
\end{align*}
On this family, \eqref{eq:second} has a unique periodic solution in
$P_e\mathcal Y$ and the conclusions of
Theorem~\ref{thm:prepared}, Corollary~\ref{cor:cross}
and \eqref{eq:quadratic} hold with $\gamma=0$.
\end{corollary}

\begin{proof}
On the reflection-even part of $\mathcal Y$ the linear version of the
energy estimate in Appendix~\ref{app:launch} gives
\[
 pp'\le(.10002+b_0(t))p^2,
 \qquad b_0=67d+271d^2,\qquad
 \langle b_0\rangle_t<.000012 .
\]
Here $p$ is the periodic metric and $d$ the base error there.
Indeed the nonlinear and forcing terms are absent, and $.001$ of
the gradient coefficient absorbs $1.04dpX$.
For each $|k_z|=j>0$, translation by $\pi/(2j)$ interchanges the
two reflection sectors and commutes with the linearized evolution.
Transport the same metric to the reflection-odd sector. At $j=0$ the
reflection-odd equation is scalar advection--diffusion of the vertical
velocity, contractive in $L^2$. Summing the squared norms gives a
periodic norm equivalent to $L^2$ on the whole symmetry space.
Integration over a period gives the claimed bound on every eigenvalue
of $M_\theta$ there. Compactness on $X$ gives the spectral conclusion.
This argument needs no bound on the orthogonal complement of
$\mathcal Y$.

At phase zero write $S_T(U(0)+v)-U(0)=M_0v+N(v)$.
Seek $v(b)=V(0)b+w(b)$, with $w$ of order two. The equation
$v(mb)=M_0v(b)+N(v(b))$ is equivalent, coefficient by coefficient, to
\[
 w_\alpha=(m^{|\alpha|}I-M_0)^{-1}[N(V(0)b+w(b))]_\alpha,
 \qquad |\alpha|\ge2 .
\]
All inverses on $\mathcal Y$ are uniformly bounded, by the spectral
bound for the finitely many small orders and a Neumann series for
large orders. In the norm
$\sum_{|\alpha|\ge2}\|w_\alpha\|_X r^{|\alpha|}$ use the ball of
radius $r$. The right side is $O(r^2)$ there, with Lipschitz constant
$O(r)$, by the convergent multilinear expansion of $N$ and the
convolution inequality for the weighted coefficient sum.
This proves convergence and uniqueness for small $r$.
Set $\Psi_0=U(0)+v$ and
$\Psi_\theta(b)=S_\theta\Psi_0(e^{-\lambda\theta}b)$
for $0\le\theta\le T$. The return equation identifies the endpoints,
giving the evolution identity and, by smoothing from a preceding
period, smooth phase dependence.

Vertical translation by $\pi$ sends $\Psi_\theta(b)$ to
$\Psi_\theta(-b)$ by uniqueness. In particular, uniformly in phase
and unit $c$,
\[
 P_e\Psi_\theta(ac)=U(\theta)+a^2H_2(\theta;c)+O_X(a^4),\qquad
 P_o\Psi_\theta(ac)=aV(\theta)c+O_X(a^3).
\]
Differentiating the evolution identity gives \eqref{eq:second} at
order two, and $m^2$ is outside the spectrum on $P_e\mathcal Y$.
The nearest-phase equation and the orthogonal distance calculation
of Sections~\ref{sec:prepared}--\ref{sec:quadratic} now give the
asserted estimates. In particular the error in fitted-amplitude
halving time is $O(\rho^2)$, and the measured phase correction has
remainder $O(a^4)$.
\end{proof}

The identifications here are local. They specify a family tangent
to the chosen four directions, without requiring that these span
the full unstable space. In the notation of Section~\ref{sec:launch},
$Jq_*$ is a multiple of $q_*$ by the one-dimensional kernel in
Appendix~\ref{app:transverse}. Thus the two reflected profiles
$q_s,Gq_s$ belong to the same frame. Restricting to these real
amplitudes gives a family in $\mathcal H$ by uniqueness.

\subsection{Approximation by a tangent line in the distant past}
\label{sec:line}
The family of Corollary~\ref{cor:graph} can be reached by launching on
a straight line. This gives a quantitative test of which limit is
being approximated when a computation is started earlier and earlier.

\begin{corollary}[An exact finite-time comparison]\label{cor:line}
Use the notation and amplitude range of Theorem~\ref{thm:launch}.
For every $L>0$ the strong solution $u_L$ with
$u_L(-L)=U(\theta-L)+a(-L)q(-L)$ exists up to time zero and
\begin{equation}\label{eq:line}
 \|u_L(0)-u(0)\|_2
 \le 11000\,\varepsilon^2 e^{-.01924 L}.
\end{equation}
In $\mathcal H$, $u$ is the unique smooth solution with the same
asymptotic expansion through first order and $O_{L^2}(a^2)$
remainder as $t\to-\infty$. Hence it continues the analytic family.
\end{corollary}

For the balanced choice $c_1=1/\sqrt2$, $c_2=-1/\sqrt2$
in Section~\ref{sec:launch}, set $h=T/4$. Let $Q$ be the velocity
pushforward by $(x,y,z)\mapsto(\pi-y,-x,z)$. Then
$Q^{-1}v(t+h)=(IGv)(t)$ for time-periodic fields, with $I$ horizontal
inversion. On the first harmonics $I=-1$ in $\mathcal H$, so adding
the first profile to its $Q^{-1}$-transformed value at the next
quarter period gives precisely the difference of the two profiles.
Consequently $q(t+h)=Qq(t)$ and $U(\theta+h)=QU(\theta)$.
For $L=Jh$ the left-hand side in \eqref{eq:line} equals
\[
 \big\|Q^{-J}S_{Jh}\big(U(\theta)+
       \varepsilon e^{-\lambda Jh}q(0)\big)-u(0)\big\|_2 .
\]
With a unit vector on the tangent line the scalar amplitude is
multiplied by $\|q(0)\|_2$. This is a fixed-time statement for the
PDE at small amplitude. Varying the return times to impose a section
condition, changing the discretization, and following the subsequent
large excursion require separate error control.

\subsection{A common section and two fixed points}
Let $Q$ be the velocity pushforward by
$(x,y,z)\mapsto(\pi-y,-x,z)$. It preserves the forcing, $Q^2$ is
horizontal translation by $(\pi,\pi)$ and $Q^4=1$.
Use the common invariant space fixed by $z$ reflection and by
$(x,y,z)\mapsto(-x,-y,z+\pi)$. Including the pushforward on vector
components is essential. This choice fixes the continuous vertical
translation, up to a discrete ambiguity. Among the four identified expanding directions at the planar orbit it permits
two real transverse polarizations. The balanced combination with the
positive quarter-return multiplier is selected by adding the first
polarization at phase zero to its $Q^{-1}$-transformed value a quarter
period later. Indeed, on this polarization the square of the
quarter-shift action is the identity, and the two terms are orthogonal.

Write $P$ for the planar section state in this subsection. In the finite model write $\Phi_t$ for the integrating-factor scheme
with $m$ equal steps during $t$. Solve
$Q^{-1}\Phi_{\tau_P}(P)=P$ on the planar subspace, fixing the phase
by the input Fourier center. Let $n_P$ be the unit Galerkin velocity
derivative at $P$. Set
\[
 F(v)=Q^{-1}\Phi_{\tau(v)}(v),\qquad
 \langle F(v)-P,n_P\rangle=0 ,
\]
using the root near the preceding duration. Solve a second fixed point
$D$ on this section with the three-dimensional shooting solution as
input. The sign of its first vertical harmonic is chosen by translation
by $\pi$ if necessary. The phase correction in $DF(P)$ vanishes on
$k_z=\pm1$ because the time column is planar. The resulting eigenvector
$q$ of unit norm and positive multiplier $m_u$ were obtained by a
bordered iteration on the differentiated discrete map. The script
uses $m=41$ on $24^3$ and $m=52$ on $32^3$. The two multipliers were
$1.06598837$ and $1.06652152$. The fixed-point and eigenvector residuals
were below $2\cdot10^{-14}$ on both grids.

\begin{table}[t]
\centering\small
\begin{tabular}{@{}r r rr rr@{}}
\toprule
 & &\multicolumn{2}{c}{$24^3$}&\multicolumn{2}{c}{$32^3$}\\
$j$& $t$ on $32^3$ & $\|v_j-P\|_2$&$\|v_j-D\|_2$&
 $\|v_j-P\|_2$&$\|v_j-D\|_2$\\
\midrule
$-96$&0&.000650&.358518&.000619&.359628\\
$-30$&71.11&.044037&.321737&.043384&.323424\\
0&103.27&.272119&.115348&.272424&.116466\\
10&113.69&.379908&.026420&.381599&.026925\\
30&134.14&.350408&.013196&.351584&.013426\\
60&164.87&.358793&.002083&.360044&.002115\\
120&226.32&.359156&$9.90\cdot10^{-5}$&.360250&$1.11\cdot10^{-4}$\\
180&287.76&.359064&$4.00\cdot10^{-6}$&.360147&$4.11\cdot10^{-6}$\\
\bottomrule
\end{tabular}
\caption{Numerical quarter returns from the expanding tangent line,
$J=96$. Distances use the two fixed fields on the common section.
Time is the sum of the return durations. No closest-phase fit or
alignment is performed in these distances.}
\label{tab:direct}
\end{table}

\begin{figure}[t]
\centering
\includegraphics[width=\linewidth]{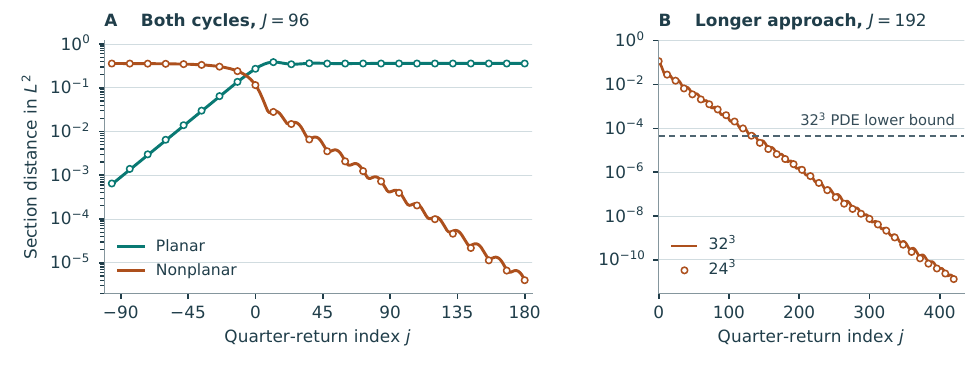}
\caption{Numerical departure and approach on the common section.
The fine grid is shown by lines and the coarse grid by selected
markers. Panel A shows distances to the two discrete fixed points.
Panel B follows the distance to the nonplanar fixed point for longer.
The dashed line bounds from below the distance from any field
on the finer grid to the \emph{exact} nonplanar family
(Proposition~\ref{prop:floor}). Crossing this line is possible
because the plotted distances use the discrete targets.}
\label{fig:direct}
\end{figure}

Take $v_{-J}=P+0.3m_u^{-J}q$ and $v_{j+1}=F(v_j)$.
Table~\ref{tab:direct} shows approach to the second fixed point.
Figure~\ref{fig:direct} shows the full sequence and its dependence on resolution.
The section residuals were below $5\cdot10^{-13}$.
Increasing $J$ tests sensitivity to placing a state on a tangent
line instead of the nonlinear unstable set. On $24^3$ the changes
in $v_0$ between $J=32,64,96,128$ were successively
$7.00\cdot10^{-4}$, $1.15\cdot10^{-5}$ and $1.93\cdot10^{-7}$.
Their ratios $0.01644,0.01674$ are close to $m_u^{-64}=0.01674$
as expected for a quadratic dependence on launch amplitude.
This calculation neither establishes the existence of the limit nor
controls other expanding directions in the PDE.

A second pair of shots starts much earlier, at $J=192$.
The changes in the state $v_0$ relative to the $J=96$ experiment
are $1.96\cdot10^{-7}$ on $24^3$ and $1.77\cdot10^{-7}$ on $32^3$.
After 612 numerical quarter returns ($j=420$) the respective distances
to the nonplanar discrete fixed points are
$1.34\cdot10^{-11}$ and $1.55\cdot10^{-11}$.
The elapsed times are $636.89$ and $636.99$.
These small values concern the discrete dynamics alone. The next
two results compare different aspects of the shots with the PDE.

\subsection{How close is the launch to an exact departing solution?}
\label{sec:anchor}
A comparison of the two \emph{displacements} avoids a large error
from the underlying planar discretization. Use phase zero in the
Fourier convention of Appendix~\ref{app:planar} and
$c_1=-c_2=1/\sqrt2$ in Theorem~\ref{thm:launch}. Let $q_N$ be
the stored numerical direction on the $N^3$ grid, extended by zero,
and let $\alpha_N$ be the stored initial amplitude for $J=192$.
For $N=24,32$ these amplitudes are approximately
$1.40815\cdot10^{-6},1.27925\cdot10^{-6}$, respectively.
Put $c_*=1.0123836$.

\begin{corollary}[Comparison of the initial displacements]\label{cor:anchored}
For each grid there is an exact solution $u_N$ on $(-\infty,0]$
asymptotic to $U$ such that
\[
 \|u_N(0)-U(0)-\alpha_N q_N\|_2
 <\begin{cases}
 .020\,\alpha_N &N=24,\\
 .014\,\alpha_N &N=32 .
 \end{cases}
\]
\end{corollary}
\begin{proof}
For the polynomial profile $q_0$ of Theorem~\ref{thm:launch} we find
$1.01238<\|q_0(0)\|_2<1.01239$ and
\[
 \|q_0(0)-c_* q_N\|_2
 <\begin{cases}
 .004776 &N=24,\\
 .000259 &N=32.
 \end{cases}
\]
These comparisons need only exact sums of squares. For clarity, let
$h_{a,b}(s)$ denote the real part of the three-component seed
coefficient at $(a,b,1)$ evaluated at angular phase $s\pi/2$ for
$s=0,1$. The real part implements the projection $(1+J)/2$ by the
horizontal inversion character. The positive vertical coefficient
of $q_0(0)$ is
$[h_{a,b}(0)-(-1)^b S_h h_{b,a}(1)]/2$,
where $S_h$ swaps the horizontal components. This follows from
the action of $G$ in Appendix~\ref{app:transverse}. In
\texttt{bridge/polarization.py} all binary inputs are multiplied by
$2^{1076}$ before summation, leaving the division by two exact.
The nonnegative vertical coefficients of the discrete array have
weight two except at zero, and the decimal factor is taken as a
rational. This also gives $|\|q_N\|_2^2-1|<10^{-12}$.
Apply Theorem~\ref{thm:launch} with
$\varepsilon=\alpha_N/c_*$. Adding $.00024\varepsilon$ for the
profile enclosure and $10400\varepsilon^2$ for the nonlinear
correction to the scaled discrepancies above gives the result.
\end{proof}

The base field in this comparison is the exact $U(0)$. Substituting
the discrete planar fixed point changes the initial field by more
than the size of the perturbation, as the next result shows.

\subsection{A lower bound on what a raw grid can resolve}
\label{sec:support}
The terminal errors in Table~\ref{tab:direct} can become much smaller
than the distance from the numerical state to the true cycle. There
is a phase-independent way of detecting this effect without estimating
any error accumulated along the trajectory.

\begin{proposition}[Distance forced by missing modes]\label{prop:floor}
Let $\mathcal B_K$ be the closed subspace of fields supported in
$\max(|k_1|,|k_2|)\le K$, with no vertical cutoff. The spatial
$L^2$ distances of the two exact families from $\mathcal B_K$ are
strictly greater than the following numbers.
\begin{center}
\begin{tabular}{@{}rcc@{}}
\toprule
$K$ & $\mathrm{dist}(\Gamma,\mathcal B_K)$
 & $\mathrm{dist}(\mathcal K,\mathcal B_K)$ \\
\midrule
7  & $4.65\cdot10^{-4}$ & $9.41\cdot10^{-4}$ \\
10 & $1.63\cdot10^{-5}$ & $4.64\cdot10^{-5}$ \\
13 & $3.83\cdot10^{-7}$ & $1.59\cdot10^{-6}$ \\
16 & --- & $4.17\cdot10^{-8}$ \\
\bottomrule
\end{tabular}
\end{center}
Multiplying each entry by $K+1$ gives a lower bound in $\dot H^1$.
Moreover every solution in Theorem~\ref{thm:launch}, at time zero,
is farther than $1.52\cdot10^{-5}$ in $L^2$ from $\mathcal B_{10}$.
\end{proposition}
\begin{proof}
Put $a=K+1$. For each polynomial center consider the slice of
indices $(a,b,c)$, $|b|\le7$, $|c|\le2$, and its three disjoint
images obtained by horizontal inversion and coordinate interchange.
Let $f(\tau)$ be the squared velocity norm in the first slice.
The sum over the four slices is
$F(\tau)=2[f(\tau)+f(\tau+\pi/2)]$ by the spatial and temporal
symmetries. This is unchanged by vertical translation, and has period
$\pi/2$. Only temporal harmonics divisible by four survive. To compute
the energy in these slices, each planar mode contributes
$|\widehat\omega(\tau)|^2/|k|^2$ in vorticity coordinates.
For the three-dimensional center use
$|k\times v_k(\tau)|^2/|k|^2$, doubling the terms at $c=1,2$
to account for their reflections. These expressions include the
exact Leray projection.

The script \texttt{bridge/omitted.py} uses integer arithmetic after
clearing the binary denominators and the common multiple of the
$|k|^2$. With $N=1024$, evaluate the resulting real trigonometric
polynomial at $e^{i\tau}=(N+ij)/(N-ij)$ for $0\le j\le N$ by
rational arithmetic. If $l,h$ are the least and greatest samples,
and $m=60$ or $62$ is the degree bound, then
\[
  \min F\ge l-\frac{\delta}{1-\delta}h,\qquad
  \delta=\frac{m^2}{2N^2}.
\]
Indeed every point is within $1/N$ of a node, the derivative vanishes
at an extremum and Bernstein's inequality twice gives
$\|F''\|_\infty\le m^2\|F\|_\infty$. First bound the maximum,
then the minimum using that maximum. Take the square root rounded
down to a multiple of $10^{-16}$ and subtract $1.36\cdot10^{-7}/a$
or $8.2\cdot10^{-9}/a$, respectively, by the uniform $\dot H^1$
enclosures. This gives the table by orthogonality.
For the last claim restrict to the planar component of the launch.
The first-order term has zero contribution there. At most
$10400(10^{-5})^2$ is lost by \eqref{eq:launch}.
\end{proof}

The $24^3$ and $32^3$ computations use $K=7,10$ respectively.
In particular, no zero extension of a $32^3$ section value can
meet the sufficient entry radius of Theorem~\ref{thm:destination}.
This also applies to the discrete fixed point itself. A reconstruction
of the omitted modes can overcome this obstruction. The result
does not exclude convergence of an exact PDE solution with the same
resolved components, or attraction from farther away.

\subsection{A transition segment in the full equation}
Let $Y_0$ be the Leray-projected center of Appendix~\ref{app:center3}.
Write $\mathcal K_0=\{g_\ell Y_0(\tau):\ell,\tau\in\mathbb R\}$ and use
the spatial $L^2$ distance to sets. The following result is independent
of the accuracy of the numerical shooting experiment.

\begin{theorem}[Finite transition, computer-assisted]\label{thm:leg}
Let $h=1.0529$ and $A$ be the explicit solenoidal polynomial in
Appendix~\ref{app:leg}. Every zero-mean solenoidal datum satisfying
$\|\nabla(u(0)-A(0))\|_2\le10^{-7}$ generates a strong solution of
\eqref{eq:NS} through $h$, with $\sup_{0\le t\le h}\|u(t)-A(t)\|_2
<5\cdot10^{-5}$. The endpoint distances lie in the following intervals.
\[
\begin{array}{c|cc}
 &0&h\\ \hline
\mathrm{dist}(u,\Gamma)&(.2858,.2863)&(.2994,.2999)\\
\mathrm{dist}(u,\mathcal K_0)&(.10315,.10360)&(.0902,.0907)
\end{array}
\]
In particular the first distance increases by more than $.013$ and
the second decreases by more than $.012$. For the exact destination
family in Theorem~\ref{thm:destination} each bound on the second
distance changes by at most the uniform $L^2$ enclosure radius of its
parameterization relative to $Y_0$.
\end{theorem}
\begin{proof}
Appendix~\ref{app:leg} verifies the residual, controls the strong
solution by energy and enstrophy inequalities, and evaluates the
endpoint distances. The comparison between families follows by testing
at matching angular phase and vertical translation.
\end{proof}

The theorem allows perturbations outside the invariant space used in
shooting. It proves a net motion over one finite interval. There is no
monotonicity assertion between the endpoints. 
The connection proof below uses a different comparison path. It
retains the departure polarization and follows a single exact
solution through the entire excursion, without requiring it to
enter the initial ball of Theorem~\ref{thm:leg}.

\subsubsection*{Why an instantaneous growth bound can be costly.}
Even a growth estimate $e'\le0.1e+r$ for a nonnegative error $e$,
if available throughout a passage of length $L$, would give the
upper bound
\[
 e^{0.1L}e(0)+\sqrt{(e^{0.2L}-1)/0.2}\,\|r\|_{L^2(0,L)}.
\]
To certify $10^{-7}$ by this estimate for $L=103.27$, the two inputs
taken separately would need to be below about $3.3\cdot10^{-12}$ and
$1.5\cdot10^{-12}$. These illustrative numbers assume the same norm
and no prefactors. In
Section~\ref{sec:connection} a change of clock separates displacement
along the path from transverse error.

\subsection{A finite criterion for a connection}\label{sec:match}
The full-space stability estimate gives an alternative
criterion for matching a prescribed departing solution to the
attracting family. It uses a finite interval of integration followed
by smoothing on its last unit of time. This step converts control
of the launch error in $L^2$ to control in $\dot H^1$.

Fix a phase, polarization and $0<\varepsilon\le10^{-5}$ as in
Theorem~\ref{thm:launch}. Use its exact solution $u$ up to time
zero and the straight-line launch $u_L$ of Corollary~\ref{cor:line}.
Let $A$ now denote any smooth mean-zero solenoidal comparison field
on $[0,H]$, $H\ge1$. Define
\begin{align*}
 r(t)&=\|\partial_t A+\mathbb P(A\cdot\nabla A)
                    -\Delta A/4-f\|_2,\\
 b(t)&=\|\operatorname{sym}\nabla A\|_{\infty,\mathrm{op}},
 &k(t)&=\|\nabla A\|_{\infty,\mathrm{op}}+\|A\|_\infty^2/.40,\\
 E'&=bE+r,
 &E(0)&=\|A(0)-u_L(0)\|_2+
               11000\varepsilon^2 e^{-.01924L},\\
 x_0&=300\varepsilon+\|A(0)-U(\theta)\|_{\dot H^1},
 &g(t)&=6.25(k E+r)^2 .
\end{align*}
Here and below unlabeled integrals are in ordinary physical time.
Use the nonnegative square root $F$ given by
\[
 F^2=2E(H-1)^2+
       \int_{H-1}^{H}\!\left(4b E^2+4r E+g\right)\,dt .
\]

\begin{proposition}[Finite matching]\label{prop:match}
The particular backward trajectory $u$ extends to a global strong
solution converging in $\dot H^1$ to a time and vertical translate
of $Y$ if and only if there exist $L>0$, $H\ge1$ and a field $A$
as above such that
\begin{align}
 x_0^2+\int_0^H g\,dt &<10^{-4},\label{eq:matchone}\\
 \mathrm{dist}_{\dot H^1}(A(H),\mathcal K)+F
 &<5.3\cdot10^{-21}.\label{eq:matchtwo}
\end{align}
The comparison field may be taken polynomial in time and
trigonometric polynomial in space.
\end{proposition}
\begin{proof}
By the finite launch comparison, the initial errors in $L^2$ and
$\dot H^1$ are at most $E(0)$ and $x_0$. Write
$e=\|u-A\|_2$, $X=\|\nabla(u-A)\|_2$, $Z=\|\Delta(u-A)\|_2$.
The energy estimate gives
$\tfrac12(e^2)'+X^2/4\le b e^2+r e$, hence $e\le E$.
While $X\le.01$, the enstrophy estimate used in
Appendix~\ref{app:leg} gives
\[
 \tfrac12(X^2)'\le-(.25-7X)Z^2+
 (\|A\|_\infty\sqrt{eZ}+\|\nabla A\|_{\infty,\mathrm{op}} e+r)Z
 \le-.08 Z^2+(kE+r)Z .
\]
Thus $(X^2)'\le g$. The first test closes the bootstrap and gives
strong continuation up to $H$. On the last unit interval integration
of the energy estimate bounds the mean of $X^2$ by
$F^2-\int_{H-1}^H g$. Integrating the derivative bound from a
point of at most that mean gives $X(H)\le F$. The second test and
Theorem~\ref{thm:destination} prove sufficiency.

Conversely, choose $H$ so that the true distance is below half the
right side of \eqref{eq:matchtwo}. First use $A=u$ on this fixed
interval. Then $x_0\le600\varepsilon\le.006$, $r=0$, and
$E(0)\le22000\varepsilon^2e^{-.01924L}$. The integral of $b$
is finite for this fixed $H$. Taking $L$ large makes $E$ uniformly
small, and both tests become strict. Smoothness on the compact time
interval allows approximation by spatial Fourier sums followed by
polynomial approximation of the coefficients and their first time
derivatives. Projection onto the solenoidal, mean-zero modes
preserves convergence in the norms used above. Strictness persists.
\end{proof}

For certification only the sufficient direction is needed, so upper
bounds may replace the inputs. The converse gives completeness of
the finite criterion for this selected trajectory with arbitrarily
accurate input data. It supplies no feasible complexity bound. In
fact, $F\ge\sqrt2 E(0)$ in this test. At $\varepsilon=10^{-5}$,
even discarding every source of error except the known comparison
term, \eqref{eq:matchtwo} requires
\[
 L>\frac{1}{.01924}
       \log\frac{\sqrt2\,11000\cdot10^{-10}}{5.3\cdot10^{-21}}
   >1731 .
\]
This limitation belongs to the estimate. The actual trajectory
need not spend this long in the linear regime. Even an arbitrarily
accurate endpoint near $Y_0$ would require a sharper enclosure of
$Y$ or a joint estimate of the difference to $Y$.

\subsubsection*{Choice of entry test for the connecting orbit.}
The proof of Theorem~\ref{thm:connection} takes a different route.
The sixth-order launch of Theorem~\ref{thm:highlaunch} fixes the
amplitude at $10^{-3}$ in the normalization of $Q_e$.
The flow preserves $\mathcal H$ along this solution.
Proposition~\ref{prop:sink} therefore allows a direct comparison
with $Y_0$ at the terminal phase, using two inequalities in
\eqref{eq:sinktest}. This avoids the need to resolve the
$5.3\cdot10^{-21}$ distance in \eqref{eq:matchtwo} during the flight.

\section{Following one solution between the cycles}\label{sec:connection}
We prove Theorem~\ref{thm:connection}. The main difficulty in a long
initial-value calculation is how to charge a small error made early
in the flight. A bound by the largest instantaneous strain would
allow substantial growth on every revolution. Instead we choose
32 time-dependent linear functionals of the velocity error. The
equation almost closes on these functionals under linearized evolution.
This permits us to control the part of the strain that can give growth
by a small matrix inequality. Viscosity controls the error of closure.

\subsection{The approximate trajectory and the clock}
Write $N$ for the right hand side in the velocity evolution
$u'=N(u)$, $D=(-\Delta)^{1/2}$, and
$\mathcal Q(v,v)=-\mathbb P(v\cdot\nabla v)$.
By Theorem~\ref{thm:highlaunch}, the solution in \eqref{eq:past}
exists up to time zero, with an enclosure about a specified
polynomial $L$. For $0\le s\le312$ let $A(s)$ be the piecewise
polynomial of Appendices~\ref{app:road} and~\ref{app:roadcheck}.
It takes values in $\mathcal H$. Its time variable $s$ is a
comparison parameter. On each unit interval put
\[
 d=A',\quad R=d-N(A),\quad r=\|D^{-1}R\|_2 .
\]
The derivative has $\|d\|_2^2>2$. The spatial bounds along the
path are
\[
 \|A\|_\infty<4.25,\qquad
 \|\nabla A\|_\infty<6.5,\qquad
 \|\operatorname{sym}\nabla A\|_{\infty,\mathrm{op}}<4.4 .
\]
The initial discrepancies satisfy
\[
 \|u_*(0)-A(0)\|_2<3.01\cdot10^{-12},\qquad
 \|D(u_*(0)-A(0))\|_2<5\cdot10^{-9}.
\]
Indeed the comparison between $A(0)$ and $L$ costs at most
$4\cdot10^{-16}$ and $3\cdot10^{-15}$ in the respective norms.
The largest verified unit interval bound on $\|r\|_{L^2_s}$ is
below $2.81\cdot10^{-12}$. We use the individual bounds and
account for every jump of $A$.

Define $\sigma(0)=0$ and, on each open piece,
\[
 W(s)=u_*(\sigma(s)),\qquad w=W-A,\qquad
 \sigma'=1+a,\qquad a=-\frac{\langle d,w\rangle}{2\|d\|_2^2}.
\]
At a join keep $\sigma$ and $W$ continuous. While $\|w\|_2\le10^{-5}$,
$|a|\le\|w\|_2/(2\sqrt2)$, so $\sigma$ is increasing. The term $ad$
damps displacement along the path in the comparison equation.
No force is added to the physical equation. In fact
\begin{equation}\label{eq:clockerr}
 w'=B w+a\,DN(A)w+(1+a)[\mathcal Q(w,w)-R],\qquad
 B=DN(A)-\frac{d\otimes d}{2\|d\|_2^2}.
\end{equation}

\subsection{The metric and the nonlinear estimate}\label{sec:flight}

Subdivide each unit interval into 16 equal cells. Appendix~\ref{app:tube}
constructs a continuous real column operator $P(s)$ and a continuous
positive semidefinite $32$ by $32$ matrix $C(s)$ with $C(312)=0$.
Use $p$ for the following norm of $w$ and $X$ for the size of its
gradient on the flight.
\[
 z=P^*w,\qquad p^2=\|w\|_2^2+z^*Cz,\qquad X=\|Dw\|_2 .
\]
Equivalently, $p^2=\langle w,(I+PCP^*)w\rangle$. This is a moving
inner product on velocity errors along the comparison path.
It assigns extra weight to the 32 measured components while retaining
the full kinetic energy, so $p\ge\|w\|_2$. At $s=312$ the correction
vanishes and the norm becomes the ordinary $L^2$ norm.
The term from $B$ and the explicit time dependence of the metric in
$\tfrac12(p^2)'$ is, by \eqref{eq:tube-linear}, at most
\[
 \alpha p^2-\delta X^2+e(s)Xp,\qquad
 \delta=.014,\qquad
 e(s)=\|D^{-1}(P'+B^*P-PK)C^{1/2}\| .
\]
Here $K$ is the matrix representing approximate adjoint evolution,
and $\alpha$ has the four values in Appendix~\ref{app:tube}.
For each cell $j$ the bounds of Appendix~\ref{app:adjointrms} give
\[
 \|DPC^{1/2}\|\le L_j,\quad
 \|PC^{1/2}\|_{\mathbb R^{32}\to L^\infty}\le H_j,\quad
 16\int_{\mathrm{cell}\ j}e(s)^2\,ds\le E_j^2,\quad
 \frac1{2\|d\|_2}\le b_j .
\]
Write $B_0=1.00001$. Suppose provisionally $p\le P_*<10^{-5}$.
For $G=PCz$ we have
$\|DG\|_2\le L_jp$ and $\|G\|_\infty\le H_jp$.
Pair the remaining terms of \eqref{eq:clockerr} with $w+G$.
Self-advection cancels against $w$ and costs at most $H_jXp^2$
against $G$. Linearized transport, after moving the derivative onto
$G$, costs at most $2\|A\|_\infty L_jp^2$ against $G$.
Against $w$ only the strain contributes. The Laplacian in the
clock correction costs at most $|a|(X^2+L_jXp)/4$.
Thus
\begin{align}
 \tfrac12(p^2)' \le{}&
 [\alpha+b_j(4.4+8.5L_j)P_*]p^2
 -(\delta-3\cdot10^{-6})X^2 \notag\\
 &+[e(s)+(B_0H_j+b_jL_j/4)P_*]Xp
        + B_0 r(X+L_jp).\label{eq:ricflight}
\end{align}

\subsection{Propagation of the scalar bound}\label{sec:scalar}
Let $\epsilon=.00055$ and $\eta=\delta-3\cdot10^{-6}-\epsilon$.
On a unit interval denote by an overbar the average of 16 cell
values. Let $r_i$ bound the $L^2$ norm of $r$ there. Define
\begin{align*}
 q_i(P_*)&=\frac1{4\eta}\,
 \overline{\left(E_j+(B_0H_j+b_j L_j/4)P_*\right)^2},\\
 g_i(P_*)&=P_*\,\overline{b_j(4.4+8.5L_j)},\qquad
 \ell_i=\alpha_i+q_i(P_*)+g_i(P_*).
\end{align*}
Given the bound $p_i$ just after the initial jump on this interval,
the test is
\begin{equation}\label{eq:checkstep}
 \exp(\ell_i)\left[
 \sqrt{p_i^2+B_0^2 r_i^2/(2\epsilon)}
      +B_0 r_i\sqrt{\overline{L_j^2}}\right]<P_* .
\end{equation}
To prove it suffices, use Young's inequality with costs $\eta X^2$
and $\epsilon X^2$ on the two products containing $X$.
The resulting coefficient of $p^2$ is nonnegative, with integral
at most $\ell_i$ by the cellwise $L^2$ triangle inequality.
Remove it by an integrating factor. For an inequality
$\tfrac12(y^2)'\le f y+g$ with $f,g\ge0$, an upper solution is
$\sqrt{y(0)^2+2\int g}+\int f$, as is seen by differentiation
or regularization at zero. Cauchy--Schwarz on $rL_j$ now gives
the left side of \eqref{eq:checkstep} at every time in the
interval. The strict test excludes a first contact with $P_*$.

The upper bound on the left is passed to the next interval.
If $J_i$ bounds the $L^2$ jump at the beginning of that next
interval and $S_j$ dominates $C$ on its first cell, add
\[
 \sqrt{1+1.031^2\|S_j\|}\,J_i
\]
by the triangle inequality and the frame bound. The first interval
uses the initial discrepancy in place of the jump and has zero
carried error. Thus no resetting of the exact trajectory occurs.

\subsubsection*{Results of the scalar tests.}
We allow a larger initial discrepancy of $5\cdot10^{-11}$ in
$L^2$ for the extension in Corollary~\ref{cor:windows}. The
$\dot H^1$ allowance remains $5\cdot10^{-9}$. Over all 4992 cells,
$L_j<61$, $H_j<782$, $E_j<.01134$ and $\|S_j\|<677$.
We have $\sum_i\alpha_i=6.390$, $\sum_i q_i<.199$ and
$\sum_i g_i<.032$. Each of the 312 strict tests
\eqref{eq:checkstep} passes with $P_*<2.11\cdot10^{-6}$.
Here are upper bounds at selected left traces, using the independent
scalar calculation at the end of Appendix~\ref{app:sample}.
The last column accumulates $b_j P_*/16$ over preceding cells.
\begin{center}
\begin{tabular}{@{}rrr@{}}
\toprule
$s$ & $p(s^-)$ & $\sup_{0\le v\le s}|\sigma(v)-v|$\\
\midrule
40  & $4.36\cdot10^{-8}$ & $1.19\cdot10^{-7}$\\
82  & $8.75\cdot10^{-7}$ & $2.69\cdot10^{-6}$\\
105 & $1.59\cdot10^{-6}$ & $8.68\cdot10^{-6}$\\
120 & $1.74\cdot10^{-6}$ & $1.42\cdot10^{-5}$\\
200 & $1.88\cdot10^{-6}$ & $4.56\cdot10^{-5}$\\
312 & $2.06\cdot10^{-6}$ & $9.40\cdot10^{-5}$\\
\bottomrule
\end{tabular}
\end{center}

\subsection{Strong continuation along the comparison path}\label{sec:barrier}

Here we convert the $L^2$ control into an enstrophy bound without a
growth factor depending on the length of the path. Work on any initial
portion of the 312 intervals on which the strong solution exists,
$\|w\|_2\le E=10^{-5}$, and $b=1+a\ge3/4$. Write
\[
 w=W-A,\qquad d=A',\qquad
 X=\|\nabla w\|_2,\qquad Z=\|\Delta w\|_2 .
\]
If $X(0)<5\cdot10^{-9}$ then throughout this portion,
including one-sided traces at joins,
\begin{equation}\label{eq:roadbarrier}
 X<7.1\cdot10^{-5}.
\end{equation}

To see this, let $R=A'-N(A)$ on each open interval, with $N$ the
Navier--Stokes vector field in velocity form. The quadrature bound for
$R$ in Appendix~\ref{app:roadcheck} gives
$\sup_t\|R(t)\|_2<3\cdot10^{-9}$ on each piece.
Indeed the root mean square in the Chebyshev angle is less than
$3\cdot10^{-10}/1.25332$ by the check before conversion to ordinary
time. Its ratio to the supremum is at least $1/11$, by
Cauchy--Schwarz in the orthonormal cosine basis through degree 60
and $1+2\cdot60=121$.

The time adjustment has $|a|\|d\|_2\le E/2$. Thus the equation
\[
 w'= b\big[\Delta w/4-\mathbb P\big(
 A\cdot\nabla w+w\cdot\nabla A+w\cdot\nabla w\big)\big]
 +a d-bR
\]
has a controlled extra forcing. Test against $-\Delta w$.
Integrating the first transport term by parts cancels
$A\cdot\nabla\partial_j w$ against $\partial_j w$. The remaining
quadratic form on the spatial gradients of the components of $w$
costs at most $4.4 X^2$ by the strain bound. The term containing
$w\cdot\nabla A$ costs at most $6.5 E Z$ by the full gradient bound.
Both constants are verified in Appendix~\ref{app:roadcheck}.
Cubical shells give
$\sum_{k\ne0}|k|^{-4}\le24\zeta(2)+2\zeta(4)<49$, hence
$\|w\|_\infty\le7Z$ by zero mean. Using also $X^2\le E Z$ gives
\[
 \tfrac12(X^2)'
 \le b Z\left[-(1/4-7X) Z
       +10.9E+3\cdot10^{-9}+\frac{E}{2b}\right].
\]
On $7E\le X\le10^{-3}$ we have $Z\ge49E$, so the bracket is
negative since $.243\cdot49>10.9+.0003+2/3$.
Thus $X$ cannot increase through this range on a single piece.
At a join $W$ is continuous and $X$ can increase by at most
$10^{-13}$. Induction gives
$X\le7E+311\cdot10^{-13}$, proving \eqref{eq:roadbarrier}.

In particular, as long as the stated $L^2$ and clock bounds hold,
there is no loss of strong existence in the interior or at a join.
The comparison polynomials have bounded $H^1$ norm. The physical
solution therefore continues by local strong well-posedness in $H^1$.
The scalar clock can be continued on each piece since its right
hand side is bounded and locally Lipschitz in physical time there.
For the Lipschitz estimate one can test the physical equation
against the smooth polynomial $d$, transferring derivatives to $d$.

\subsection{Entry and proof of the connection}\label{sec:entry}
The preceding estimates apply on the maximal part of the clock
interval where the solution is strong and the provisional bounds
hold. The strict scalar tests, the jump bounds and
\eqref{eq:roadbarrier} extend this interval through 312. In
particular $t_*=\sigma(312)$ satisfies
$|t_*-312|<9.4\cdot10^{-5}$ by the integrated clock bound.
At the endpoint $C=0$, so $p<2.06\cdot10^{-6}$ bounds the
ordinary velocity error.
The comparison to $Y_0$ at the prescribed phase costs less than
$7.6\cdot10^{-7}$ in $L^2$ and $1.35\cdot10^{-6}$ in $\dot H^1$
by Appendix~\ref{app:road}. This proves the two finite-time
estimates of Theorem~\ref{thm:connection}.

For the entry test \eqref{eq:sinktest}, the gradient bound is
less than $.004$ and the second left side is at most
$55(2.82\cdot10^{-6})=.0001551<.0004$. The sharper projections in
Appendix~\ref{app:road} give additional room. Proposition~\ref{prop:sink}
already includes the displacement of the true orbit from the center.
It applies to $u_*(t_*)$ itself and proves \eqref{eq:future} after
absorbing the time origin into $\tau_+$. This completes the proof
of Theorem~\ref{thm:connection}. \hfill$\square$

\subsection{A measurable excursion beyond the destination}\label{sec:pulse}

Define $J(v)=\|\Pi_{\ne0}v\|_2$, the root mean square of the
departure of the velocity from its vertical average. This observable
is independent of the vertical origin. The following inequalities
refer to the physical clock with the time origin of \eqref{eq:past}.

\begin{proposition}[Overshoot and undershoot]\label{prop:pulse}
For every $y\in\mathcal K$ and the connecting solution,
\[
 .298<J(y)<.308,\qquad
 .3284<J(u_*(105))<.3297,\qquad
 .2879<J(u_*(120))<.2891 .
\]
In particular the solution is separated from \emph{every} phase
of the target family by more than $.020$ in $L^2$ at time 105 and
by more than $.008$ at time 120. These bounds hold also for the
interval of connections in Corollary~\ref{cor:windows}.
\end{proposition}

\begin{proof}
For $Y_0$ form the temporal Gram matrix $G$ of its nonzero
vertical modes in the spatial $L^2$ inner product. The squared
observable is a trigonometric polynomial with constant
coefficient $\operatorname{tr}G$ and nonconstant part bounded by
$2\sum_{h=1}^{62}|\sum_n G_{n,n+h}|$. The check in
\texttt{corridor/pulse.py} gives $.091613415$ to within $10^{-8}$
for the former and an upper bound $.002654$ for the latter.
For the arithmetic, the spatial columns at positive vertical
frequency have 154791 entries each, with the Gram doubled for
reflection. The unprojected trace is below $.1$ by positive
summation. The projection costs less than $30$ unit roundoffs in
relative input norm. With ordinary complex products each Gram
entry costs at most $\gamma_{1300000}$ times twice the product
of the column norms. Summing over entries costs at most 63 times
the unprojected trace by Cauchy--Schwarz. The resulting error,
including the diagonal sums and moduli, is below $10^{-8}$ even
in the full absolute sum. The script uses an additional $10^{-7}$
before taking square roots. This gives $.2982<J(Y_0)<.3071$,
which suffices by Theorem~\ref{thm:destination} and the
one-Lipschitz property of $J$.

At $s=105,120$ the path values of $J$ on the left are
$.32905424,.28850937$ within $2\cdot10^{-7}$, respectively.
The calculation in \texttt{observed.py} projects the Chebyshev
coefficients, sums at the endpoint and takes the norm. The sum of
input norms is below $4.11$ by Appendix~\ref{app:mass}. Projection
and summation cost below $120$ unit roundoffs times this bound,
and a norm of fewer than $170000$ real entries costs less than
$10^{-9}$ in absolute error. Inverting the clock changes the
comparison parameter by less than $.000094$. Since $\|A'\|_2<5.81$
by Appendix~\ref{app:mass}, the total error including the possible
jump is below $5.81(.000094)+10^{-13}+2.11\cdot10^{-6}<.00055$.
The asserted intervals follow. The separation in the field norm
uses the reverse triangle inequality.
\end{proof}

\begin{figure}[htbp]
\centering
\includegraphics[width=.96\linewidth]{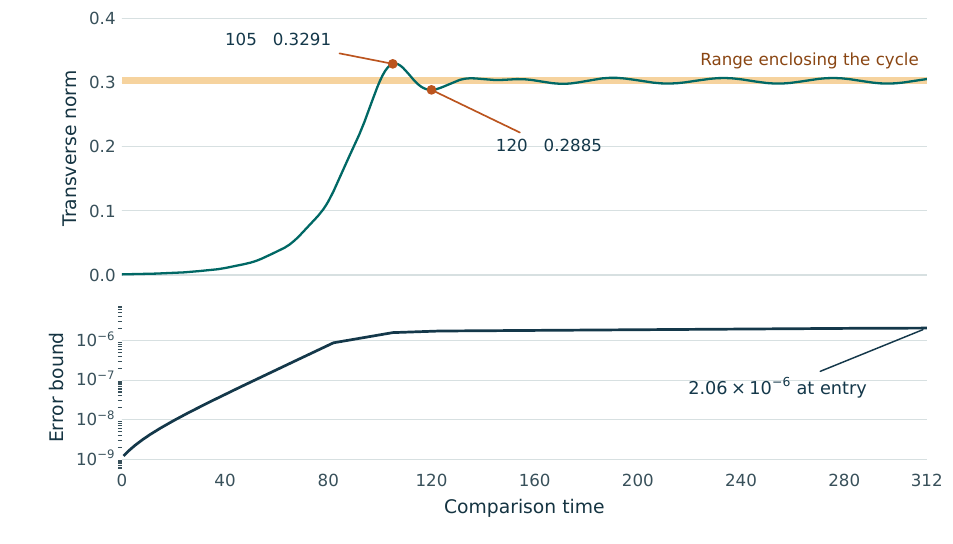}
\caption{The excursion and its error bound. The upper curve joins
integer samples of $J(A)$, with the band $.298$ to $.308$ containing
the entire attracting family. The highlighted pair is evaluated in
physical time in Proposition~\ref{prop:pulse}. The lower curve shows
upper bounds for $p$ at the ends of the unit intervals, on a
logarithmic scale. It measures uncertainty in following one exact
solution. It does not measure distance to the attracting family.}
\label{fig:flight}
\end{figure}

\subsection{Which nearby initial data must also be captured?}
\label{sec:windows}
A connection to an attractor yields an open set of captured data
around any point of the connection. Its pullback toward the unstable
cycle has a useful additional structure. It gives a test with a
prescribed phase, a linear perturbation and an explicit ratio between
successive windows.

Put $\varepsilon=10^{-3}$,
$I=[\varepsilon-10^{-11},\varepsilon]$, and choose $c_e\in\mathbb R^4$
by $V(t)c_e=Q_e(\Omega t)$, without normalizing this vector.
The field is fixed by the normalization in
Appendix~\ref{app:highlaunch}. Let $\mathcal B$ denote the set of
mean-zero solenoidal $H^1$ data with global strong evolution
converging to the attracting family $\mathcal K$ with asymptotic
phases. By Theorem~\ref{thm:destination} this is open: evolve to
strictly within its stated basin radius, then use finite-time
continuous dependence in $H^1$.

\begin{corollary}[Repeated capture windows]\label{cor:windows}
For each $a_0\in I$ there is a connection as in
Theorem~\ref{thm:connection} with $10^{-3}$ replaced by $a_0$.
For each fixed phase $0\le\theta<T$, there is a neighborhood
$\mathcal O$ of $c_e$ in $\mathbb R^4$ such that for all sufficiently
large $n$,
\begin{equation}\label{eq:windows}
 U(\theta)+a V(\theta)c\ \in\ \mathcal B,\qquad
 c\in\mathcal O,\quad a\in e^{\lambda\theta}m^{-n}I,
 \qquad m=e^{\lambda T}.
\end{equation}
One may add any perturbation in $\mathcal Y$ of $X$-norm
$\le M a^{1.7}$, for fixed $M<\infty$, with a possibly larger
starting index. In particular for the exact tangent direction
$c_e$, the set of captured amplitudes on the positive ray has
lower logarithmic density at zero at least
\[
 \frac{\log(1/(1-10^{-8}))}{\lambda T}>3.8\cdot10^{-8}.
\]
\end{corollary}

\begin{proof}
The estimates through strong continuation in
Appendix~\ref{app:highlaunch} apply with
$a(t)=a_0e^{\lambda t}$. Indeed the bounds after division by $a^2$
use only nonnegative powers of the upper amplitude. The comparison
at zero is now to the polynomial evaluated at $a_0$. Its derivatives
in amplitude are bounded in $L^2$ and $\dot H^1$ by
$\sum_{j=1}^6 j\varepsilon^{j-1}v_j<3.6$ and
$\sum_{j=1}^6 j\varepsilon^{j-1}C_j<42$, respectively, by the
table there. The change at zero costs less than $3.6\cdot10^{-11}$
and $4.2\cdot10^{-10}$. With the rounding and endpoint errors this
is inside the same $5\cdot10^{-11}$ and $5\cdot10^{-9}$ initial
bounds used in Section~\ref{sec:scalar}. This proves the first assertion.

Take a sufficiently large fixed integer $N$ so that the states
of all these trajectories at $\theta-NT$ belong to the local
graph. This follows from its germ for small amplitudes and uniqueness,
or by starting that construction at this common time. Thus
\[
 \Psi_\theta(d)\in\mathcal B,\qquad
 d\in e^{\lambda\theta}m^{-N} I c_e .
\]
The segment is compact. By openness the assertion persists with
$c_e$ replaced by any $c$ in the closure of a sufficiently small
open ball $\mathcal O$ about it. This use of openness in the full
space allows variations of the complex phases of both polarizations.

For the tangent-line assertion let $F=S_T$ in the invariant space
$\mathcal Y$ near $U(\theta)$. By Corollary~\ref{cor:graph},
$r_{\rm sp}(DF)<m^{1.7}$ at this fixed point, since
$.10004<1.7(.05964)$. Choose $r_{\rm sp}<r_1<r_2<m^{1.7}$.
The norm $\sup_{k\ge0}r_1^{-k}\|M_\theta^k v\|_X$ is equivalent
to the original norm by the spectral radius formula. On a sufficiently
small ball the map $F$ is $r_2$-Lipschitz in this norm by continuity
of its derivative. Choose $N$ large enough above to place the graph
segment and all its radial contractions strictly inside half this
ball, then choose $\mathcal O$ accordingly.

Set $l=n-N$ and $d=e^{\lambda\theta}m^{-N}a_0c$. The exact graph
points $\Psi_\theta(m^{-l}d)$ iterate to $\Psi_\theta(d)$ in $l$
steps. The proposed initial states differ from them by
$O(m^{-1.7l})$ uniformly, by analyticity. For the first $l$ iterates
the error is therefore at most $O((r_2/m^{1.7})^l)$, which also
justifies staying in the ball by induction. At step $l$ the error
tends to zero uniformly about a compact subset of $\mathcal B$.
This proves \eqref{eq:windows}. Finally in the coordinate $-\log a$
the certified intervals have constant length $\log(\max I/\min I)$
and spacing $\log m$. Taking a lower asymptotic fraction of a long
interval in this coordinate proves the density claim.
\end{proof}

The windows are sufficient intervals, and there is no assertion of
escape in the gaps. Their width is set by the accuracy of the proof.
They predict repeated capture under rescaling of the initial amplitude.
Each captured solution has just one asymptotic destination.

\section{What the two periodic solutions imply}\label{sec:discussion}
There are two distinct results about trajectories. At the planar
cycle the predicted first-exit phase depends on the velocity profile
within one turn. A growing Floquet coordinate can coexist with a
decreasing physical distance to the orbit. For the analytic
departing family the correction to the distance is cubic in amplitude.
At the nonplanar cycle every sufficiently close trajectory is captured
up to two phase shifts. This rules out future returns to the planar
cycle for those trajectories, including perturbations that break the
spatial symmetries used to compute the cycle.

\begin{proposition}[A test for terminal capture]\label{prop:limit}
Let $Y$ be a smooth, genuinely nonplanar periodic solution of period
$P$, and $\mathcal G$ a compact group of isometric symmetries
preserving the planar subspace. Suppose a global strong solution
$u(t)$ tends in $X$ to the set
$\mathcal K=\{gY(s):g\in\mathcal G,\ 0\le s\le P\}$ in distance.
Then $u$ eventually avoids a fixed tube about every planar solution.
For any bounded continuous $\mathcal G$-invariant observable $A$ on
$X$,
\[
 \lim_{R\to\infty}\frac1R\int_0^R A(u(t))\,dt
   =\frac1P\int_0^P A(Y(t))\,dt.
\]
\end{proposition}
\begin{proof}
If $Y$ were planar at one phase, invariance, uniqueness and periodicity
would make it planar everywhere. Thus the $L^2$ distance of the compact
set $\mathcal K$ to the closed planar subspace is strictly positive.
For each late $t$ take a nearest $g_t Y(s_t)$ in $X$. Uniform continuous
dependence over one period in a neighborhood of the compact family
gives $\sup_{0\le r\le P}\|u(t+r)-g_t Y(s_t+r)\|_X\to0$.
Integrate $A$ on successive intervals of length $P$ and average the
resulting sequence. The last partial interval contributes $o(1)$.
\end{proof}
For solutions entering the neighborhood in
Theorem~\ref{thm:destination}, the convergence assumption holds
in $H^1$ and also in $X$ by smoothing over a fixed positive time.
To use the proposition take the vertical translation group and
write the nonplanar orbit in physical time. The finite records
alone do not establish this convergence for their initial data.

For the eight numerical records the simplest account is a long
transient followed by capture. Table~\ref{tab:direct} gives a more
specific candidate itinerary by choosing the departing polarization
before following the flow. Corollary~\ref{cor:anchored} and Proposition~\ref{prop:floor}
show why comparing the perturbations and comparing the full fields
give different answers on the same grids.

Theorem~\ref{thm:connection} settles the itinerary of a particular
solution. Its departure and its arrival are both consequences of
the same equation with the same forcing. The finite segment in
Theorem~\ref{thm:leg} is an independent test and need not belong to
this trajectory. The proof of the connection starts with a more
accurate point on the analytic family and follows it all the way to
a phase-dependent trapping region.

The direction of the connection matters for the turbulence question.
Once captured, these trajectories cannot have infinitely many visits
to small neighborhoods of the planar orbit. Even a long stay near
an unstable periodic orbit and an accurately predicted departure do
not imply that a sample of late-time motion will visit a second saddle.
A test of repeated switching needs an invariant set with returns.
The present result provides a control case where a prediction of
continued switching along the certified trajectory would be false.

\newpage
\subsection*{Range of the result}
What might change at higher Reynolds numbers?
The numerical continuation in Section~\ref{sec:branch} follows the
nonplanar cycle towards the planar branch as viscosity \emph{increases}.
It leaves open whether either cycle persists down to $\nu=0.1$,
whether the destination remains attracting, and whether the connection
survives. Even if both cycles persist,
weaker viscous damping at high wave numbers changes the estimates
needed to follow the trajectory between them. The continuation
argument here controls a particular solution and makes no assumption
of global regularity for arbitrary three-dimensional data.

The distinction between the onset of three-dimensional motion and
transfer to small scales can be made precise. The quantity
$J(u)^2/2$ in Proposition~\ref{prop:pulse} is the energy in all
modes with $k_z\ne0$. A mode can contribute to this energy even
when $|k|$ is small. To test for a forward cascade one could instead
use the nonlinear energy flux through a wave-number cutoff $K$,
\[
 \Pi_K(u)=\big\langle P_{\le K}u,\,
 P_{\le K}[(u\cdot\nabla)u]\big\rangle_{L^2},
\]
where $P_{\le K}$ retains all spatial Fourier modes with $|k|\le K$.
With this sign convention the nonlinear contribution to the rate of
change of low-mode energy is $-\Pi_K$. The overshoot in $J$ alone
determines neither the sign nor the size of this flux. A test at
larger $\mathrm{Re}$ would ask whether the phase of departure predicts a
positive flux over a range of cutoffs as well as the next orbit visited.

\subsection*{Reproducibility}
The computational supplement contains the finite Fourier centers,
verification programs, records of the numerical replay and additional
checks of the estimates passed between calculations. The proofs use the arithmetic models
in the appendices. The large auxiliary arrays are reconstructed from
smaller inputs. Their generation uses approximate solvers, and each
regeneration requires its own residual and inequality checks.
The shooting, continuation and noisy initial-value experiments are
numerical evidence. The connection proof instead uses the bounds
in Section~\ref{sec:connection} and its supporting appendices.
Replaying \eqref{eq:checkstep} from stored scalar bounds checks
propagation conditional on those inputs. To check the inputs themselves
one must also bound the polynomial residuals, the joins, the errors of
the adjoint fields, the Fourier tails and the terminal trapping form.

\subsection*{Acknowledgments}
I thank Cunbiao Lee of Peking University for helpful discussions and the
Morningside Center of Mathematics, Chinese Academy of Sciences, for its
hospitality.

\subsection*{Use of artificial intelligence}
I used AI tools, including ChatGPT and Codex (OpenAI), to develop the
mathematical arguments, design and implement the numerical certificates,
run and audit the computations, and draft and revise the paper.
Independent checks refer to separate calculations or implementations.
They do not imply independent human review. I take responsibility for
the mathematical claims, code and text.

\clearpage
\appendix
\section{Enclosure of the planar cycle}\label{app:planar}
All torus measures in this appendix have mass one. Set $s=|k|^2$ for $k\in\mathbb Z^2\setminus\{0\}$ and write
$K_k=i(k_2,-k_1)/s$ for the Biot--Savart multiplier. For vorticity $w$ and frequency $\Omega$ we solve
\[
 \mathcal F(w,\Omega)=\Omega\partial_\tau w-\tfrac14\Delta w
           +(Kw)\cdot\nabla w-4\sin x\sin y=0 .
\]
The Fourier convention is $e^{i(k\cdot x+n\tau)}$. Set
$\|h\|_W^2=\sum_{k,n}(s+n^2/s)|h_{k,n}|^2$ and
$\|f\|_Y^2=\sum_{k,n}|f_{k,n}|^2/s$. The scalar coordinate in each space is adjoined in the Euclidean norm. We impose the phase equation
$\langle\partial_\tau w_*,w-w_*\rangle_{L^2}=0$ using the corrected center $w_*$, with $\Omega_*$ the binary64 number represented by $1.4577613465618025$.
The linearization and the border in the following calculation use this same center throughout.

\subsubsection*{Symmetry and residual.}
For the coefficient $h_{a,b,n}$ impose the following relations on its images at the same $n$,
\[
 h_{-a,-b,n}=h_{a,b,n},\qquad
 h_{-a,b,n}=-(-1)^{a+b}h_{a,b,n},\qquad
 h_{b,a,n}=-(-1)^a i^n h_{a,b,n}.
\]
These are inversion, translated reflection and a shifted interchange of coordinates with a quarter-period time translation, with the determinant sign of vorticity. They preserve the forcing and the equation. The program checks the relations, reality and zero mean on the dyadic input array. The center has degrees $(31,31,30)$, so its squared residual has degrees at most $(124,124,120)$. Exact quadrature on the $128^3$ grid and an interval upper bound at the nodes give
\[
 \|\mathcal F(w_*,\Omega_*)\|_Y\le
 \|\mathcal F(w_*,\Omega_*)\|_2 < 2\cdot10^{-10}.
\]
The scalar defect vanishes. The bounds used for the omitted modes are
\[
 \|w_*\|_\infty<7.5,\qquad \|Kw_*\|_\infty<4.3,\qquad
 \|\nabla w_*\|_\infty<12.
\]
For a field $b$ these follow by adding
$\frac12(\pi/64)^2\sum_{k,n}(|k_1|+|k_2|+|n|)^2|b_{k,n}|$
to its maximum norm on the $64^3$ grid. Indeed, project onto the direction of the field at a maximum and apply Taylor's theorem at that point. The three nodal bounds are $6.595$, $4.024$, $8.408$, and the respective additions are below $0.601$, $0.188$, $2.529$. The interval transforms enclose elementary operations by outward rounding with at least 64 significand bits. Roots of unity are enclosed by integer square roots using the cosine half-angle identity on a mesh of width $2^{-256}$. The faster $128^3$ check uses a uniform rounding bound. For $u=2^{-64}$ each chosen root differs from the exact one by less than $4u$ in modulus. A complex butterfly $a\pm\xi b$ with four real products and four sums therefore has error at most $20u(|a|+|b|)$, apart from underflow. The two input sets are disjoint at each level. Propagating through 21 levels costs at most $1024u/(1-1024u)$ times the sum of input moduli, since $(1+20u)^{21}-1$ is smaller. The code adds the sum of all input enclosure widths and $10^{-100}$ for underflow, checking a uniform error below $10^{-14}$ per transformed field before interval multiplication. The slower check rounds every butterfly outward.

\subsubsection*{Omitted inverse.}
Retain $|k|_\infty\le4$, $|n|\le63$ and the border. In the symmetry class above let $Q$ be the complementary Fourier projection, $D=Q\mathcal F_w(w_*,\Omega_*)Q$ and $f=Dh$ with $Qh=h$. Write
\[
 e=\|f\|_Y,\quad g=\|\nabla h\|_2,\quad H=\max(g,8e),\qquad
 a=\|h\|_2/H,\quad b=\|Kh\|_2/H .
\]
Take $H>0$. On $|k|\ge5$ the contributions to $a^2,b^2$ are bounded by $1/25,1/625$. The remaining modes have $|n|\ge64$, so the free diagonal has modulus greater than $93$. Bound $f$ in $L^2$ on these modes by $5e$. For the estimate of $b$, use $\|Kh\|_2=\|h\|_Y$ and write the two transport terms as divergences. Orthogonality gives
\[
 a^2\le\tfrac1{25}+\left(\frac{5/8+4.3+12b}{93}\right)^2,
 \qquad
 b^2\le\tfrac1{625}+\left(\frac{1/8+4.3a+7.5b}{93}\right)^2.
\]
Starting at $(1,1)$, simultaneous substitution gives successive upper pairs
$(.271,.135)$, $(.213,.048)$, $(.210,.043)$.
The energy identity and skew transport imply $g^2/4\le eg+12abH^2$.
Since $1/8+12(.210)(.043)<1/4$, we have $H=8e$. The free diagonal in the $Y$ norm now yields
\[
 \|h\|_W^2\le \left[64+
 \left(\frac{1+8(4.3\cdot.210+7.5\cdot.043)}{1.4577}\right)^2\right]e^2<121e^2
 \qquad (e>0).
\]
The same bounds hold on every finite square Galerkin section of the omitted space. The sections are invertible by injectivity, and bounded solutions converge along a weak subsequence to a solution of the infinite system by testing against finite Fourier sums. Thus $\|D^{-1}\|_{Y\to W}<11$.

\subsubsection*{Full feedback.}
Write the bordered derivative in blocks $A,B,C,D$, starting with the retained space. Extract one representative $0\le k_1\le k_2$ per spatial orbit, dropping inconsistent stabilizers. If the orbit size is $m$, multiply a row by $\sqrt{m/s}$ and divide a column by $\sqrt{m(s+n^2/s)}$. The nonlinear part in row $(k,n)$ from a column image $(j,p)$ is its symmetry phase times
\[
 (\ell_1j_2-\ell_2j_1)(|\ell|^{-2}-|j|^{-2})(w_*)_{\ell,n-p},
 \qquad \ell=k-j\ne0 .
\]
The frequency column is $\partial_\tau w_*$ and the last row is its $L^2$ pairing.
There are 637 retained coordinates including the border. Use 1,517 additional coordinates in the box $|k|_\infty\le7$, $|n|\le75$ to solve numerically for lifts $V,L$ of $C,B$ by the omitted block on that box. Extend the lifts by zero and form
\[
 R=C-DV,\quad T=B-LD,\quad S_0=A-BV-LR .
\]
All nonzero exterior entries in $R,T$ lie in $|k|_\infty\le38$, $|n|\le105$ by the support of $w_*$. The computation includes all 76,032 exterior labels in this larger box. The bounds are
\[
 \|V\|<.95,\quad \|L\|<.98,\quad \|R\|<.056,\quad
 \|T\|<.076,\quad \|S_0^{-1}\|<12.5 .
\]
Indeed, the exact Schur complement is $S_0-TD^{-1}R$. Writing $d,s_0,r,t,v,l$ for the bounds on $D^{-1},S_0^{-1},R,T,V,L$, the block inverse has norm at most
\[
 d+\frac{s_0\sqrt{1+(v+dr)^2}\sqrt{1+(l+dt)^2}}{1-ds_0rt}<128 .
\]
Here $D^{-1}C=V+D^{-1}R$ and $BD^{-1}=L+TD^{-1}$. The calculation is on the complexified fixed space. Uniqueness and conjugation preserve the real subspace.

\subsubsection*{Roundoff in the finite products.}
We treat the numerical lifts as exact binary arrays. Assume round-to-nearest IEEE binary64 arithmetic and conventional dot products, with $\gamma_j=j/(2^{53}-j)$. For the transport terms the normalized absolute sum per matrix entry is bounded by $8\cdot45\cdot3\cdot2$. There are at most eight images, $1/|\ell|+|\ell|/|j|^2<45$, the square root of the orbit-size ratio is below three, and the center coefficients are below two in modulus. The free diagonal adds at most two and the border entries are bounded by $30\sqrt8\cdot2$. With $\gamma_{128}$ this gives entry error below $10^{-10}$, or Frobenius error below $1.4\cdot10^{-6}$ on either rectangular array of size $78186\times2154$ or its transpose.
The Frobenius norms of each assembled rectangle and both lifts are below $55$ and $5$, respectively. Bounding a complex product with inner dimension $j$ by $\gamma_{8j+32}$ times the two Frobenius norms gives error below $10^{-9}$ per lift product. Including assembly and subtractions, the errors in $R,T,S_0$ are each below $10^{-4}$, since $1.4\cdot10^{-6}(1+5)^2+10^{-7}<10^{-4}$.

For the rounded arrays the code forms Gram matrices, accumulating exterior blocks of at most 256 labels. Each candidate eigensystem $(P,\Lambda)$ has computed Frobenius defects $\|GP-P\Lambda\|_F,\|P^*P-I\|_F<10^{-9}$. The bounds $\|G\|_F,\|\Lambda\|_F<45$, $\|P\|_F<26$ give true defects below $5\cdot10^{-9}$ for the stored $G$. Assembly of a Gram matrix costs less than $2\cdot10^{-9}$ in Frobenius norm using $\|S_0^{\rm fl}\|_F<33$, the lift bounds above and summed squared exterior residual norms below $.038$ per side. For an exact eigenvector of the Hermitian Gram matrix, multiplication by $P^*$ bounds the distance of its eigenvalue to the computed spectrum by the residual divided by the smallest singular value of $P$, including the Gram perturbation. The checks allow $2\cdot10^{-7}$ in each eigenvalue before including the $10^{-4}$ errors in the three original arrays. The supplementary scripts record the product, norm and spectral checks.

\subsubsection*{Contraction.}
Applying Cauchy--Schwarz in temporal frequency and using $\sum_n s/(s^2+n^2)\le1+\pi$ gives
$\|h\|_{L^\infty_\tau L^2_x}\le\sqrt{1+\pi}\|h\|_W$.
Also $\|Kh\|_{L^2_\tau L^\infty_x}\le\sqrt{10}\|h\|_W$ since $\sum_{k\ne0}|k|^{-4}\le8\zeta(3)<10$ by square shells. The bilinear remainder
$\operatorname{div}((Kh)g)+\alpha\partial_\tau g$
has $Y$ norm at most $7\|(h,\alpha)\|\,\|g\|_W$. With $\rho=5\cdot10^{-8}$, the fixed-inverse Newton map closes because
\[
 128(2\cdot10^{-10}+7\rho^2)<\rho,\qquad
 128\cdot14\rho<9\cdot10^{-5}.
\]
The periodic solution is smooth by planar parabolic regularity. The center coefficient at $(-1,0,1)$ has modulus greater than $.56$ and cannot vanish within the ball. Thus $2\pi/\Omega$ is the least period and belongs to $(4.31016030,4.31016061)$.

\section{A transverse eigenvalue enclosure and its symmetry partners}
\label{app:transverse}
Write $\omega_0=w_*$, $U_0=Kw_*$ and $\Omega_0=\Omega_*$ for the corrected
center from Appendix~\ref{app:planar}. Here $(U,\Omega)$ denotes the enclosed orbit
and $\rho$ the planar enclosure radius. We use normalized measures throughout. In the
$k_z=1$ block write $m=(m_1,m_2)$, $s=1+|m|^2$, and use the expansion
$\exp(i(m\cdot(x,y)+n\tau))$ with $\tau=\Omega t$. The velocity
coefficients are perpendicular to $(m,1)$. The norms $W$ and $Y$ are
weighted $\ell^2$ norms with respective multipliers
$X=(s+n^2/s)^{1/2}$ and $s^{-1/2}$. Denote the Leray projection by
$\Pi$ and set
\[
 F(z)v=\Omega\partial_\tau v+zv-\tfrac14\Delta_1v+
 \Pi\big((U\cdot\nabla_1)v+(v\cdot\nabla_1)U\big),
 \qquad \nabla_1=(\partial_x,\partial_y,i).
\]
A subscript zero on $F$ indicates substitution of the polynomial center.
Put $z_0$ equal to the stored binary64 number
$0.05976285550528512$. The seed $q$ uses horizontal degrees $16$ and
phase degree $24$. Its vertical component is defined by incompressibility.

\subsection*{Symmetry reduction and residual}
Let $I$ be horizontal inversion and $H_x$ reflection in $x$ followed by
translation by $(\pi,\pi)$. Their velocity actions are
$\operatorname{diag}(-1,-1,1)$ and $\operatorname{diag}(-1,1,1)$.
Both $F$ and $F_0$ preserve the sector
\[
 I=-1,\qquad H_x=-1,\qquad m_1+m_2+n\equiv0\pmod 2.
\]
The last condition is invariance under a simultaneous half-period
shift and horizontal translation by $(\pi,\pi)$. These identities follow
from the symmetry restrictions on the planar solution. At $m_1,m_2>0$
we normalize $(-m_2,m_1,0)$ and $(m_1,m_2,-|m|^2)$, then extend
each vector by the specified characters and divide by the square root
of the orbit size. On an axis only the stabilizer-compatible polarization
is used. In terms of the two horizontal components, retain the first for
$m_1+m_2$ even and the second otherwise. This rule includes the origin.
The horizontal seed coefficients in the nonnegative quadrant are copied
from the data, with these axis and parity restrictions, then extended by
symmetry.

Direct estimates on the polynomial center give
\begin{align*}
 \|U_0\|_\infty&<4.279,&
 \|\operatorname{sym}\nabla_h U_0\|_\infty&<3.859,&
 \|\nabla_h U_0\|_\infty&<5.555,\\
 \|q\|_\infty&<2.24,& \|\partial_\tau q\|_Y&<0.60,&
 \|F_0(z_0)q\|_Y&<1.766\times10^{-6}.
\end{align*}
Also $\|q\|_2>0.99999$ and $\Omega_0>1.4577$. The residual is evaluated
by interval transforms on a $128^3$ grid. The products have degrees
at most $(47,47,54)$, so all output coefficients are covered. The
$L^\infty$ estimates use a $64^3$ grid. For a vector or matrix polynomial
$A$, the bound added to its grid maximum is
\[
 \frac{\pi^2}{2\cdot64^2}\sum_{m,n}(|m|_1+|n|)^2\|A_{m,n}\|.
\]
Indeed, take a real norming functional at a maximizer and apply Taylor's
formula to that scalar function, whose first derivative vanishes there.
For velocity, strain, gradient and $q$, respectively, the grid bounds
are $4.024$, $3.558$, $4.954$ and $1.83232$. The coefficient sums are
less than $155.47$, $249.009$, $498.017$ and $337.079$ in that order. The strain coefficient has norm $|\widehat\omega_0|/2$.
For the velocity gradient at a grid point one may add the norm of its
skew part, $|\omega_0|/2$, to the strain bound.

\subsection*{The infinite complement}
Border the center pencil by forming
\[
 \mathcal A_0(v,b)=\big(F_0(z_0)v+bq,\langle q,v\rangle_{L^2}\big)
 \colon W\oplus\mathbb C\longrightarrow Y\oplus\mathbb C ,
\]
using an inner product linear in its second entry. The finite projection
contains the scalar border. To specify its Fourier indices set
$H=38$, $\theta=0.08$, $g=5.024576$, $M=26.625053$,
$d_{s,n}^2=(s/4+0.0597)^2+(1.4577n)^2$.
Retain precisely those sector indices with $s<H$ and
\begin{equation}\label{eq:mask-trans}
 \frac{H-s}{d_{s,n}^2}
 \left(\frac{s}{4\theta}+\frac{M^2}{1-\theta}\right)\geq H-g^2 .
\end{equation}
There are 1,258 complex coordinates including the border.
Write $Q$ for the complementary projection and $D=QF_0(z_0)Q$ there.

To see why this choice works, normalize $\|v\|_2=1$ on the
complement and suppose $f=Dv$ satisfies $\|f\|_Y\leq1/2$.
Testing against $v$ eliminates the time derivative and advection in
the real pairing. Thus $a=\|\sqrt{s}\,v\|_2$ obeys
$a^2/4\leq a/2+3.859-0.0597$, giving $a\leq g$.
The two projected lower-order terms together have $L^2$ norm at most
$4.279\sqrt{g^2-1}+5.555\leq M$, since $U_0$ is horizontal. Call their
sum $b$. Divide $f-b$ by the free diagonal. At each omitted index with
$s<H$, weighted Cauchy--Schwarz bounds $(H-s)|v_{m,n}|^2$ by the
left side of \eqref{eq:mask-trans} times
\[
 4\theta |f_{m,n}|^2/s+(1-\theta)|b_{m,n}|^2/M^2 .
\]
These latter factors have sum at most one. The supremum of the
omitted ratios is strictly below $H-g^2$ because only finitely many
horizontal indices occur and the ratios decay as $|n|\to\infty$.
Summation contradicts $H-a^2\geq H-g^2$.

For $\|f\|_Y=1$ we now have $\|v\|_2\leq2$ and
$a\leq a_0=2(1+\sqrt{1+4(3.859-0.0597)})$ by the same energy estimate.
Writing the two products as divergences gives $\|b\|_Y\leq 4\cdot4.279$.
The squared free diagonal therefore gives
\[
 \|v\|_W^2\leq a_0^2+
 \frac{(1+4\cdot4.279)^2-a_0^2/16}{1.4577^2}<15.90^2 .
\]
All estimates hold on every finite Galerkin section of the complement.
Each square section is injective, hence onto. A weakly convergent
subsequence of the uniformly bounded Galerkin solutions solves the
infinite equation, by testing first against finite Fourier sums.
This proves $\|D^{-1}\|_{Y\to W}\leq15.90$.

\subsection*{Schur correction}
Write $\mathcal A_0$ in blocks $A,B,C,D$, using the norm-scaled
coordinates. Extend the numerical lifts $V,L$ by zero outside
$|m|_\infty\leq9$, $|n|\leq46$. For
$R=C-DV$, $E=B-LD$ and $S=A-BV-LR$ one has exactly
\[
 A-BD^{-1}C=S-ED^{-1}R.
\]
The finite checks and the exterior bounds below give
\[
 \|V\|<0.88,\quad \|L\|<0.993,\quad \|S^{-1}\|<11.48,
 \qquad \|R\|<0.0196,\quad \|E\|<0.0403.
\]
Use $d=15.90$, $b=11.48$, $r=0.0196$, $e=0.0403$.
Since $d b r e<1$, the block inverse formula yields
\begin{equation}\label{eq:trans-inv}
 \|\mathcal A_0^{-1}\|\leq d+
 \frac{b\sqrt{1+(0.88+dr)^2}\sqrt{1+(0.993+de)^2}}{1-dbre}<56 .
\end{equation}
The two square roots bound the column and row factors of the inverse
using $D^{-1}C=V+D^{-1}R$ and $BD^{-1}=L+ED^{-1}$.

\subsection*{Verification of the finite inequalities}
The implementation uses the following entry formula. For an input
polarization $p$ at $j$, an output polarization $a$ at $m$, horizontal
shift $h=m-j\ne0$ and phase shift $l$, the contribution before
normalization is
\[
 -\frac{\widehat\omega_0(h,l)}{|h|^2}
 \left[(h_2 j_1-h_1 j_2)(a\cdot p)
 +(a_1 h_2-a_2 h_1)(p_1 h_1+p_2 h_2)\right].
\]
Sum over the input orbit and multiply by the square root of the
output-to-input orbit-size ratio. Apply the output $Y$ weight and
divide by the input $X$ weight. The pressure projection is implicit
in the solenoidal output polarization. The halo contains 7,160
complementary coordinates. A further 21,164 coordinates reach
$|m|_\infty\leq15$, $|n|\leq61$. The rectangular residual Grams on
this latter region are accumulated in groups of at most 96 rows or
columns.

Outside this box only the border and translated Fourier coefficients
contribute. For one shift the operator bound is
\[
 |\widehat\omega_0(h,l)|
 \left(\frac{1}{|h|}+\frac{1}{\sqrt{s_{\rm in}}}\right)
 \frac{1}{\sqrt{s_{\rm out}}} .
\]
Here $|j|/X\leq1$ bounds transport. At a horizontal face of cutoff
$K=15$, the exterior squared weight $s$ is at least $1+(K+1)^2$,
and the interior one is at least $1+\max(0,K+1-|h_i|)^2$.
At the phase face use one for each. Only the interior strip
$|j_i|>K-|h_i|$ can cross that face, with the corresponding phase
strip for the temporal shift. Use the smaller of the global lift
norm and the strip Frobenius norm, and add one for a nonempty
direct core strip. For the row residual the exterior is the input.
Sum over shifts and faces, adding the exterior border by its weighted
$\ell^2$ norm. This gives $0.00222$ and $0.00478$ for the two
exterior bounds. Their squares add to the corresponding interior
squared bounds because the exterior coordinates are orthogonal.

The arithmetic assumptions are IEEE round-to-nearest basic operations,
outward adjacent floating-point numbers for interval operations, and
ordinary dot products without reduced precision. The auxiliary
\texttt{transverse\_extra.py} checks the radix-two twiddle enclosures by
integer square roots in half-angle identities and interval powers, in
both precisions. The dense solves propose dyadic lifts and an inverse
$J$ of the computed midpoint $S_{\rm mid}$. We record the bounds used
to verify these proposals. For a complex matrix product with inner
dimension $p$ the Frobenius error is bounded by
$\gamma_{8p+16}\|A_1\|_F\|A_2\|_F$,
$\gamma_j=j2^{-53}/(1-j2^{-53})$, by summing the absolute products.
The norm diagnostics include a relative $10^{-6}$ pad. The far-strip
norms and positive sums use this pad and an absolute allowance.
In the entry formula the largest horizontal length is below $22$,
each component of $\widehat\omega_0$ has modulus below $2$, and
there are at most four summands. The absolute transport and stretching
factors after division by $|h|^2$ are at most $22$ and $1$ by
Cauchy--Schwarz on the absolute products. Including the orbit ratio
at most $2$, a $\gamma_{128}$ allowance per scalar path gives
entry error below $5\times10^{-10}$, also for the free diagonal
and border. Thus the interior and rectangular assembly errors are
bounded by $4.21\times10^{-6}$ and $6.68\times10^{-6}$ in
Frobenius norm, respectively.

The computed interior matrix and the lifts $V,L$ have Frobenius
norms below $73.58,7.01,8.55$. The exterior rectangular blocks
have Frobenius norms below $4.06,4.33$. For the interior contribution
to $S$ the assembly error is multiplied by at most
$\sqrt{1+0.88^2}\sqrt{1+0.993^2}$ from the two lift factors.
For each residual only one factor occurs. Even using the Frobenius
bounds for the products, $\gamma_{8\cdot7160+16}<6.4\times10^{-12}$
gives less than $10^{-7}$ additional error for the interior products.
For each rectangular residual the sum of product errors over the
221 groups is below $221(6.4\times10^{-12})(4.33)(8.55)<6\times10^{-8}$.
The resulting bounds are
$\|S-S_{\rm mid}\|<9\times10^{-6}$ and $10^{-4}$ for each
near residual error.

For each computed Gram $G$ the proposed eigensystem $(P,\Lambda)$
is checked through $\|GP-P\Lambda\|_F$ and $\|P^*P-I\|_F$,
both numerically below $10^{-8}$. The Gram Frobenius norms are
below $250$. With $\|P\|_F<36$, $\|\Lambda\|_F<251$,
the product bound puts each diagnostic error below $4\times10^{-8}$.
Gram formation costs less than $3\times10^{-8}$ since the largest
factor norm is $\|J\|_F<63.15$, and the summed squared Frobenius
norms of the outer residuals are below $0.00481,0.02430$.
Applying $P^*$ to a unit eigenvector of the exact Gram, and using
$\sigma_{\min}(P)\geq\sqrt{1-\|P^*P-I\|}$, therefore allows an
additive $2\times10^{-7}$ on each reported largest eigenvalue.
The resulting midpoint operator norm bounds, in the order
$V,L,J,R_{\rm near},E_{\rm near}$, are
$0.87277,0.98659,11.46668,0.019210,0.039761$.
The computed $\|I-JS_{\rm mid}\|_F<10^{-11}$ together with
$\|S_{\rm mid}\|_F<36.96$ gives $\|I-JS\|<0.0004$ including
product and assembly errors. These bounds imply all five inequalities
used in \eqref{eq:trans-inv}.

\subsection*{Passage to the exact base and isolation of the exponent}
Let $\mathcal A$ be the same border with $F(z_0)$ on the exact base.
Biot--Savart and $\sum_{m\ne0}|m|^{-4}\leq8\zeta(3)<10$ give
$\|U-U_0\|_{L^2_\tau L^\infty_x}\leq\sqrt{10}
\|\nabla_h(\omega-\omega_0)\|_2$.
Integrating the derivative of $\|v(\tau)\|_2^2$ from a phase with
at most mean energy gives
$\|v\|_{L^\infty_\tau L^2_x}\leq\sqrt{1+2\pi}\|v\|_W$.
Writing both velocity products in divergence form, then combining
the frequency and vorticity errors by Cauchy--Schwarz, gives
\begin{align*}
 \|\mathcal A-\mathcal A_0\|&\leq\sqrt{1+40(1+2\pi)}\rho<18\rho,\\
 \|F(z_0)q\|_Y&<1.766\times10^{-6}
       +\sqrt{4.48^2+0.60^2}\,\rho\leq1.992\times10^{-6}.
\end{align*}
In the second line we used the $L^\infty$ bound on $q$ and the
$L^2$ bound on $U-U_0$. Take $\rho=5\times10^{-8}$.
Set $B_*=56/(1-56\cdot18\rho)$, $a=0.000113$. The equation for
$q_*=q+w$ and $\lambda=z_0+b$ is the fixed point problem
\[
 (w,b)=-\mathcal A^{-1}\big(F(z_0)q+bw,0\big).
\]
On the $W\oplus\mathbb C$ ball of radius $a$, its norm is at most
$B_*(1.992\times10^{-6}+a^2/2)<0.000112$, and its Lipschitz
constant is at most $B_*a<0.0064$. This proves existence of a
nonzero eigenfunction. Parabolic uniqueness makes its value at each
phase nonzero, with period multiplier $e^{\lambda T}$.

In fact the exponent is real. For any other solution
$F(z_0+b')v=0$ in the same sector with $|b'|<0.01$ and $v\ne0$,
one must have $\langle q,v\rangle\ne0$. Otherwise
$\|v\|_W\leq B_*|b'|\|v\|_W$. Normalize $v$ so that
$\langle q,v\rangle=\langle q,q\rangle$. Subtract the two equations
to obtain
\[
 \|(v-q_*,b'-b)\|_{W\oplus\mathbb C}
 \leq B_*\sqrt{0.01^2+a^2}\,
 \|(v-q_*,b'-b)\|_{W\oplus\mathbb C}.
\]
Indeed the output difference in the first row is
$-b'(v-q_*)-(b'-b)w$. The prefactor is below one. Complex conjugation
followed by vertical reflection preserves $k_z=1$ and all three
sector constraints, and conjugates $\lambda$. Uniqueness therefore
forces $\lambda=\overline\lambda$. In particular
\[
 |\lambda-z_0|\leq0.000113,\qquad
 1.29317<e^{\lambda T}<1.29444.
\]

The restricted pencil also admits no generalized vector for this
root. Replacing $F(z_0)$ by $F(\lambda)$ and the border column $q$ by
$q_*$ perturbs $\mathcal A$ by at most $a$, so the new border is
invertible. If $F(\lambda)v=-q_*$, subtract a multiple of $q_*$ from
$v$ to make $\langle q,v\rangle=0$. Then $(v,1)$ lies in the kernel
of the new border, a contradiction.

Finally define $H_y=IH_x$ and
$(Gv)(x,y,z,\tau)=S v(y+\pi,x,z,\tau+\pi/2)$,
where $S$ swaps the two horizontal components. The base is fixed by
$G$. Thus $F(\lambda)$ commutes with $G$, while $H_xG=GH_y$.
The mode $Gq_*$ has $H_x=+1$, giving a second eigenfunction,
orthogonal to $q_*$ at each phase. The real and imaginary parts
after multiplication by $e^{iz}$ in the vertical coordinate give at
least four real independent expanding directions. The isolating
argument concerns one symmetry sector and one disk in the exponent
plane. Other exponents can lie outside that disk.

\section{Energy exclusion of all vertical wave numbers above two}
\label{app:k3}
Write $M_k$ for the linearized time-$T$ map in the vertical block $k$,
with the spatial $L^2$ norm. Here $U_0$ denotes the polynomial center
evaluated at the same phase as the exact solution. We prove
\[
 \|M_k\|<0.650\quad (|k|\geq 3),\qquad
 \|M_k\|<0.545\quad (|k|\geq 4).
\]
The improved cutoff uses the cost of the vertical velocity enforced by
incompressibility. The argument is uniform in the initial phase.

Let $S_0=\operatorname{sym}\nabla_h U_0$ denote the horizontal strain
and $d(\tau)=\|U(\tau)-U_0(\tau)\|_{L^\infty_x}$. The planar enclosure
gives $\langle d^2\rangle_\tau\leq 10\rho^2$. Integration by parts
transfers a derivative from the velocity error to the perturbation.
Thus for $v(x,y,t)e^{ikz}$, with $\nabla_k=(\partial_x,\partial_y,ik)$,
\begin{equation}\label{eq:energy-k3}
 \frac12\frac{d}{dt}\|v\|_2^2\leq
 -\tfrac14\|\nabla_k v\|_2^2-\langle v_h,S_0v_h\rangle
 +d(\Omega t)\|v\|_2\|\nabla_kv\|_2 .
\end{equation}
For $|k|\geq4$, use $\|S_0\|_\infty<3.859$, absorb
$\alpha\|\nabla_kv\|_2^2$ with $\alpha=\sqrt{10}\rho/(2|k|)$,
and integrate. This gives
$T^{-1}\log\|M_k\|\leq 3.859-k^2/4+|k|\sqrt{10}\rho$.

\subsection*{The horizontal comparison for \texorpdfstring{$|k|=3$}{|k| = 3}}
We show, at every phase, that
\begin{equation}\label{eq:k3-comp}
 0.249\|\nabla_k v\|_2^2+\langle v_h,S_0v_h\rangle
 \geq 0.1\|v\|_2^2 .
\end{equation}
Then \eqref{eq:energy-k3} and Young's inequality give
$T^{-1}\log\|M_k\|\leq-0.1+10\rho^2/0.004<-0.09999998$,
even for $\rho=2.5\times10^{-6}$.

For each horizontal index $m$, put $a_m=\widehat v_h(m)$.
The missing component is $-m^Ta_m/k$. Consequently the comparison
operator on $a$ has diagonal
\[
 D_m=\big[0.249(|m|^2+9)-0.1\big](I+mm^T/9)
\]
plus convolution by the Fourier coefficients of $S_0$. Each strain
coefficient of index $(h,n)$ has matrix norm $|\widehat\omega_0(h,n)|/2$.
Choose $b_h\geq\frac12\sum_n|\widehat\omega_0(h,n)|$, with
$M=\sum_h b_h<9.235$. Keep $|m|_\infty\leq8$. On the complement the
operator is bounded below by
$w=0.249(9^2+9)-0.1-M>13$. Put
$d_m=\sum_{|m+h|_\infty>8}b_h$. For an input on the retained modes,
Cauchy--Schwarz for each exterior output followed by summation bounds
the squared norm of the exterior coupling by $M\sum_m d_m|a_m|^2$.
Completing the square in the exterior variable reduces
\eqref{eq:k3-comp} to positivity of the $578\times578$ compression
with $Md_m I/w$ subtracted from each diagonal block.

\subsection*{Checking all phases}
The center has horizontal inversion symmetry, so the strain coefficients
at each phase are real. The script \texttt{certify\_k3.py} tests the
128 angles of the points
$i^p(32+ij)/(32-ij)$, $0\leq p<4$, $0\leq j<32$.
The maximal gap is at most $2/32$.
The second phase derivative of the matrix has norm bounded by
$\sum_{h,n} n^2|\widehat\omega_0(h,n)|/2<23.39$. Linear interpolation
therefore costs less than $0.01143$ in operator norm.

Here are details of the integer check. Let $A=2^{35}$, $P=2^{24}$,
$D=2^{28}$ and $G=2^{17}$. Round each real and imaginary part of
$A\widehat\omega_0$ to the nearest integer. For a nonzero coefficient
with rounded parts $u,v$, use
$(\lfloor\sqrt{u^2+v^2}\rfloor+2)/A$ as the modulus upper bound
in $b_h$ and the derivative sum. At the rational nodes, floor the two
components of each power of the phase point in units of $1/P$.
The strain multipliers for $h\ne0$ are
$-h_1h_2/|h|^2$ and $(h_1^2-h_2^2)/(2|h|^2)$ in the first row,
with the second row determined by symmetry and trace zero.
Floor the strain coefficients and the corrected diagonal blocks in
units of $1/D$. With $N_c=63^2\cdot61$, summing the coefficient
errors and bounding the final row sums costs at most
\[
 N_c/A+2(2M+N_c/A)/P+(2\cdot63^2+2)/D<0.000040.
\]
Subtract $\lceil0.075 D\rceil/D$ times the identity and call the
result $B/D$. Floating-point Cholesky only proposes an integer
factor $W$ after scaling by $G$ and rounding. At every node the
integer row-sum test gives
\[
 G^{-2}\big\|(G^2/D)B-WW^T\big\|_{\infty}<0.00795.
\]
The positive semidefiniteness of $WW^T$ now proves the comparison,
with margin exceeding $0.0555$ after all three errors. The
\texttt{--integer-gram} option performs the Gram product in integer
arithmetic. The alternative uses binary64 with all absolute partial
sums bounded by $578\max_{ij}|W_{ij}|^2<2^{53}$.

\subsection*{An energy bound on the whole space}
For the robustness estimate in Section~\ref{sec:robust}, the same
calculation supplies the following inequality for every solenoidal
mean-zero field $v$ at each phase, namely
\begin{equation}\label{eq:allcomp}
 .249\|\nabla v\|_2^2+\langle v_h,S_0v_h\rangle
       \ge -1.84\|v\|_2^2 .
\end{equation}
Here one horizontal matrix suffices for all vertical indices. In
the comparison above replace $D_m$ by
\[
 \widetilde D_m=(.249|m|^2+1.84+.249\,\mathbf1_{\{m=0\}})I
                   +.747\,mm^T .
\]
Indeed at $k\ne0$, with $t=m^Ta_m$, the missing vertical component
has modulus $|t|/|k|$. When $m\ne0$,
\[
 k^2|a_m|^2+|m|^2|t|^2/k^2
 \ \ge\ 2|m|\,|a_m|\,|t|\ \ge\ 2|t|^2 .
\]
The vertical derivative of the vertical component supplies another
$|t|^2$. For $k=0$ one has $t=0$, and for $m=0$ the mean-zero
condition leaves only $|k|\ge1$. Thus the full positive diagonal
form dominates $\widetilde D_m$ on the horizontal components.
Now $w=.249\cdot81+1.84-M>12.77$. The same exterior argument,
phase nodes and rounding scales apply. With the subtracted shift
changed to $\lceil .025D\rceil/D$, the integer calculation in
\texttt{certify\_all.py} gives maximum Gram error below $.00568$.
The remaining margin is greater than $.0078$ after interpolation and
rounding. This proves \eqref{eq:allcomp} upon summation in $k$.

\section{A space--time center for the three-dimensional orbit}
\label{app:center3}
The discrete shooting state with $N=40$ gives an initial section for
a second computation. We use angular time $\tau$ and denote the trial
frequency by $\Omega_3$. In the Fourier convention
$\exp(i(k\cdot x+n\tau))$, let $v_{k,n}$ be the binary coefficients
defined by \texttt{center3/seed.npz} and the exact expansion
\texttt{pack.py}. Their support is $|k_1|,|k_2|,|n|\le31$, $|k_3|\le13$.
The center $Y_0$ has coefficients $\mathbb P_k v_{k,n}$ with exact
Leray projection and vanishing spatial mean. Set $\Omega_3$ to the
binary64 value with hexadecimal form \texttt{0x1.88a857f78a1f3p+0}.
Then $2\pi/\Omega_3\simeq4.09643279617$.

\subsubsection*{Choice of representative.}
Write $k=(a,b,c)$, $D=\mathrm{diag}(-1,-1,1)$, and let $S$ interchange
the first two components. The stored coefficients have reality
symmetry and satisfy, at fixed $n$,
\[
 v_{-a,-b,c}=(-1)^c Dv_{a,b,c},\qquad
 v_{a,b,-c}=-Dv_{a,b,c},\qquad
 i^n v_{a,b,c}=(-1)^a DSv_{-b,-a,c}.
\]
The last relation implies $a+b+n$ even on the support. These identities
pass to the projection and express exact symmetries of the equation
with its original forcing. Vertical reflection fixes a representative
of the translation orbit. The shift of the numerical input in $z$ is
$-1.34136143445442225$. We integrated one quarter period and used
the symmetries to complete it. A Newton iteration corrected the
space--time Fourier coefficients and frequency, with corrections in
the section orthogonal to the current temporal derivative in the
chosen coefficient coordinates. The sequence of cutoffs in horizontal,
vertical and temporal frequency was $(16,7,17)$, $(23,10,23)$ and
$(31,13,31)$. Nonlinear products used padded Fourier grids. A dense
inverse on low modes and diagonal preconditioning elsewhere accelerated
the linear solves by GMRES. The result was rounded to multiples of
$2^{-66}$. Only the resulting exact coefficients enter the checks
below. No convergence claim for Newton iteration is used.

\subsubsection*{Residual and pointwise estimates.}
Put $s=|k|^2$ and define
\[
 R_3=\Omega_3\partial_\tau Y_0-\tfrac14\Delta Y_0
       -\mathbb P(Y_0\times\operatorname{curl}Y_0)-f.
\]
The computation in \texttt{center3/check.sh} gives
\begin{align}
 \|R_3\|_{L^2_{\tau,x}}&<1.12\cdot10^{-11},&
 \|R_3\|_{L^2_\tau\dot H^{-1}_x}&<5\cdot10^{-13},\label{eq:center3err}\\
 \|Y_0\|_\infty&<4.10,&
 \|\operatorname{sym}\nabla Y_0\|_{\infty,\mathrm{op}}&<3.86,
 \nonumber\\
 \|\nabla Y_0\|_{\infty,\mathrm{op}}&<5.53,&
 \|\nabla Y_0\|_{\infty,F}&<5.65.\nonumber
\end{align}
Here $F$ denotes Frobenius norm. To reproduce the residual, evaluate at
the $128$ equally spaced phases, of which only $32$ are needed by
symmetry. At each phase the $128\times128\times64$ spatial grid
separates the entire quadratic support $(62,62,26)$. The time average
of each squared spatial norm is exact by quadrature, since its degree
is at most $124$. With normalized spatial measure we compute three
inverse transforms of the complex fields
$Y_{0,j}+i(\operatorname{curl}Y_0)_j$. We take their cross product in
physical coordinates and recover its spectrum with two forward
transforms, separating packed real fields by conjugation at opposite
frequencies. Subtract from the linear part and project onto $k^\perp$.
The measured root-mean-square residuals are less than $1.093\cdot10^{-11}$
and $3.42\cdot10^{-13}$ respectively.

\subsubsection*{Rounding details.}
For
\[
 A_k=\sum_n |v_{k,n}|,\quad
 G_k=\sqrt{s} A_k,\quad
 H_k=\sum_n(s/4+1.54|n|)|v_{k,n}|,
\]
the $\ell^1$ bounds are $15.70,31.69,47$ and the $\ell^2$ bounds are
$3.1,4,4.5$, in that order. Here and below the coefficient lengths
are Euclidean. Positive sums in \texttt{masses.py} have fewer than
four million terms and allow relative $10^{-7}$ and absolute $10^{-120}$
under binary64 arithmetic. This exceeds the accumulation error using
$\gamma_j=ju/(1-ju)$ with $u=2^{-53}$.

For the residual calculation use $u=2^{-64}$ or smaller, with
round-to-nearest and at least $64$ significand bits. Integer square
roots enclose trigonometric factors by the half-angle identity at
precision $2^{-256}$, followed by dyadic rounding with error at most
$2u$ in each component. The explicit $63$-term temporal sums cost
at most $100u$ times the sum of coefficient lengths by the product
rule and the $\gamma_j$ bound. The projection
$p\mapsto p-k(k^Tp)/s$ adds at most $16u|p|$ by Cauchy--Schwarz on
absolute products. Forming the curl adds at most $10u\sqrt{s}|p|$.
Consequently the packed spatial inputs have total $\ell^2$ error
below $200u(\|A\|_2+\|G\|_2)<1500u$ and the unprojected linear term
including the force has error below $130u\|H\|_2+20u\|f\|_2<700u$.

Each radix-two butterfly $a\pm wb$ costs at most $20u(|a|+|b|)$,
including the twiddle error. Relative to the $\sqrt2$ scaling of a
butterfly pair, this gives a layer error at most $40u$ by
Cauchy--Schwarz. In fact the $20u$ coefficient may be replaced by
$12u$ in the pointwise bound since the complex product uses four
real products, two additions and a twiddle error below $3u$.
Thus $20u$ suffices for a layer. In normalized $\ell^2$ the twenty
layers cost at most $430u$ times the input norm. The computed
velocity and curl together differ from the exact nodal fields by
less than $5000u$ in root mean square and $1024\cdot5000u$ in
supremum norm. Using the $\ell^1$ bounds above, the cross product
therefore costs less than
$[5000(32+17)+8\cdot17\cdot5]u<250000u$ in root mean square.
The forward transforms add at most $28000u$, since the exact product
has root mean square below $16\cdot4$. Separation of components,
addition of the linear part and projection leave the total below
$300000u<2\cdot10^{-14}$. The negative Sobolev weight is at most one.
A relative allowance $10^{-8}$ on the final norms covers all positive
sums, including a negligible absolute underflow allowance $10^{-100}$.
This proves \eqref{eq:center3err}.

\subsubsection*{Nodal estimates and interpolation.}
The nodal velocity is below $4.052$. For the gradient the same inverse
transforms of paired derivative components in binary64 give a uniform
Frobenius error below $10^{-9}$ by the $5000u$ estimate. For the
gradient and the strain divide each nodal matrix by $16$ and iterate
$B\mapsto B^TB$ three times. The Frobenius norm of the last iterate
bounds the eighth power of the initial operator norm. The computed
scaled matrices are in the ball of Frobenius radius $0.35$ initially
and stay there. Each product costs less than $10u$ in this norm,
and the exact map is $2$-Lipschitz on the unit ball. Thus adding
$10^{-9}$ before taking the eighth root covers all errors including
the input. The nodal gradient has Frobenius norm below $5.477$ and
operator norm below $5.356$. The nodal strain has operator norm
below $3.773$.

Finally, tensor-product linear interpolation has error bounded by the
sum of the one-variable second derivative bounds times the
corresponding squared mesh sizes divided by eight, since each
interpolation is a contraction in supremum norm. Put
$L=k_1^2+k_2^2+4k_3^2+n^2$. The sums of $L|v_{k,n}|$ and
$L\sqrt{s}|v_{k,n}|$ are below $148.31$ and $568.32$.
Multiply these by $\pi^2/(2\cdot128^2)$ for the velocity and
gradient errors. For the strain use half the gradient allowance
since the symmetrized coefficient of $u\otimes k$ has operator norm
$|u||k|/2$ when $k$ is real and $k\cdot u=0$, also for complex $u$.
This gives the stated continuum supremum bounds.

\section{An inverse on the symmetry class of the nonplanar state}
\label{app:inverse3}
This appendix proves the existence and enclosure in
Theorem~\ref{thm:destination}. All time norms use normalized angular
measure. The key step is to add damping in a few low modes of the
linearization. The damped operator admits an energy estimate on the
entire space. Removing the damping then requires only a small
matrix inversion and error bounds on its coupling to the other modes.

\subsection{Uniform coercivity after adding damping}\label{sec:spcoerc}
Set $D=(-\Delta)^{1/2}$ on solenoidal mean-zero fields and write
$x=Dv$, $s=|k|^2$. Normalize the output of the velocity equation by
$D^{-1}$. For a complex spectral shift $\zeta=b+i\eta$ define
\[
 L_\zeta=(\Omega_3\partial_\tau+\zeta)D^{-2}
       +\tfrac14 I+N,\qquad
 N x=D^{-1}\mathbb P\big((Y_0\cdot\nabla)v+(v\cdot\nabla)Y_0\big).
\]
The domain in space--time $L^2$ is given by
$\partial_\tau D^{-2}x\in L^2$.
The Hermitian part of $N$ at each phase is the solenoidal compression
of $H=D^{-1}(\operatorname{sym}\nabla Y_0)D^{-1}$. Put
$\alpha=1.9$ and let $R$ extract the coordinates with $s\le11$ and
$|n|\le5$, multiplied by $\sqrt{\alpha/s}$. Let $B_\zeta=L_\zeta+R^*R$.
For $|\eta|\le.767$ and $b>-.0621$ we claim
\begin{equation}\label{eq:inverse3B}
 \|B_\zeta^{-1}\|_{2\to2}\le
 \frac{1.0975}{.0621+\min(0,b)} .
\end{equation}
Here the space can also be restricted to any one of the symmetry
sectors invariant under the operators below.

Let $T$ have symbol $2i\alpha/(\Omega_3 n+\eta)$ on $s\le11$, $|n|>5$
and zero elsewhere. Write $P$ for the spatial projection $s\le11$.
Taking the real part of the pairing of $B_\zeta x$ with $(I+T)x$ adds
$2\alpha/s$ on that support from the imaginary diagonal. The cross
term from $N$ costs at most $\alpha/s$ times the squared input there
plus $\alpha s/(\Omega_3 n+\eta)^2$ times the squared output of $N$.
Consequently, with $C=\sqrt{\alpha}\,P D N/(5.5\Omega_3)$, it suffices
to establish the following instantaneous inequality at every phase:
\begin{equation}\label{eq:aug3}
 \begin{pmatrix}
 .25I+H+\alpha P D^{-2}&C^*\\ C&.99997I
 \end{pmatrix}
 \ \ge\
 \begin{pmatrix}.0621 I&0\\0&0\end{pmatrix}.
\end{equation}
Indeed $6\Omega_3-.767>\sqrt{.99997}\,(5.5\Omega_3)>8.415$.
Minimizing over the second component gives the negative term
$-C^* C/.99997$, which covers the squared output on the high
temporal frequencies. The norm of $I+T$ is below $1.0975$.
The free diagonal
$A=(\Omega_3\partial_\tau+\zeta)D^{-2}+\tfrac14 I$
has a bounded inverse for the indicated shifts. While this
normalized inverse alone does not decay at high spatial frequencies,
$NA^{-1}$ is compact. Indeed $N$ is a finite sum of Fourier shifts
followed or preceded by bounded matrix multipliers. For each shift
the coefficient acting on input $(k,n)$ is bounded by a fixed
constant times $1/|k|$ by divergence form. When $|k|$ is bounded
and $|n|\to\infty$ the factor $A^{-1}$ tends to zero. Thus each
composed shift is a norm limit of finite-rank operators.
Since $R$ has finite rank, the Fredholm alternative upgrades the
lower bound to \eqref{eq:inverse3B}.
The same estimate holds after orthogonal compression to the complement
of the extracted coordinates. In fact this projection commutes with
$T$ and the free diagonal, and the damping vanishes on its range.
Thus the compressed energy pairing agrees with the full one for
every input in the complement, and the compactness argument applies
unchanged.

\subsubsection*{A finite comparison with the full spatial exterior.}
Split the first component of \eqref{eq:aug3} at $s=42$.
Retain the entire auxiliary component. On the exterior $s>42$ the
diagonal lower bound after subtracting $.0621 I$ is
$.1879-3.86/s$ by Appendix~\ref{app:center3}.
There are no other blocks to estimate between exterior coordinates
once this lower bound is used.
For $43\le s\le104$ retain the cross block exactly. Denote this
rectangular block from the shell to the retained variables by $F$.
For $s>104$ the squared norm of the corresponding cross block
is below $.00022$. Thus, by completing the square, the far exterior
costs less than $.0019 I$ on the retained variables.

Here is the far estimate. For $h=m-j$ write $A_h=\sum_n |v_{h,n}|$
as in Appendix~\ref{app:center3}. In the rows $0<|m|^2\le42$ for $H$
and $0<|m|^2\le11$ for $C$, respectively, and columns $|j|^2>104$,
the block norms are bounded by
\[
 \frac{|h| A_h}{2|m||j|},
 \qquad
 \frac{2\sqrt{\alpha}|m| A_h}{5.5\cdot1.53\,|j|}.
\]
The second bound follows by writing both velocity products as
divergences. Positive summation over the finite shift support gives
maximum row and column sums bounded by $(.012607,.016993)$ and
$(.000971,.004139)$, respectively. Adding the two products proves
the squared bound by the Schur test.

\subsubsection*{The phase and symmetry checks.}
The implementation in \texttt{nonplanar/energy.py} uses all four
characters of horizontal inversion with vertical translation by
$\pi$, and of vertical reflection. Both are spatial symmetries.
For a representative $(a,b,c)$ choose $c\ge0$ and either $a>0$ or
$a=0,\ b\ge0$. Use unit polarizations along
$(-b,a,0)$ and $(ac,bc,-a^2-b^2)$, with the two horizontal unit
vectors on the vertical axis. Extend by the two signed actions, drop
inconsistent stabilizers, and divide by the square root of the orbit
size. These are orthonormal coordinates. Each character has $594$
retained velocity coordinates, $84$ or $86$ auxiliary coordinates,
and $1,634$ shell coordinates. Conjugating by the phases $i^c$
makes the instantaneous matrices real, since horizontal components
and the vertical component have the same real or imaginary type at
fixed $c$ by reality and the two spatial symmetries.

For one quarter of a period use the 101 nodes
$e^{i\tau_j}=(100+ij)/(100-ij)$, $0\le j\le100$. The exact
quarter-period symmetry covers the rest of the circle. At each node
with retained matrix $A$ on the left of \eqref{eq:aug3}, the test
checks positivity of
\[
 A-\operatorname{diag}(.065 I,.005 I)
 -F\operatorname{diag}_{43\le s\le104}(.185-6.8/s)^{-1}F^*
 -.004 I .
\]
The shell entry used here is smaller than the available diagonal
even after reserving $.0048 I$ for interpolation, since
$2.94/104>.002$. Linear interpolation of the \emph{augmented}
matrix including the shell cross terms costs at most $.0048 I$.
Indeed its second derivative has norm below
$58.6+2\sqrt{11\alpha}\,34.4/(5.5\cdot1.53)<96$, by the coefficient
sums $\sum |k| n^2|v_{k,n}|/2<58.6$ and
$\sum n^2|v_{k,n}|<34.4$. The maximal gap is at most $.02$.
The interpolation is applied before minimizing over shell coordinates.
The remaining velocity margin is at least
$.065+.004-.0048-.0019-.0002=.0621$.
On the auxiliary block the same argument gives a margin
$.005+.004-.0048-.0019-.0002=.0021$
when the diagonal is $I$, and hence more than enough for the
reduction to $.99997I$. The last $.0002$ covers arithmetic error.

\subsubsection*{Arithmetic for the energy test.}
Use the floating-point model of Appendix~\ref{app:transverse}.
The code evaluates the node powers as integer quotients rounded to
binary64, then uses explicit finite temporal sums. For a row
polarization $a$ and column polarization $p$ at $m,j$, the unweighted
entry for $N$ is
\[
 i\big[(U_h\cdot j)(a\cdot p)+(p\cdot h)(a\cdot U_h)\big],
 \qquad h=m-j,\quad U_h=\widehat Y_0(h,\tau).
\]
For $H$ replace the bracket by
$[(a\cdot h)(U_h\cdot p)+(p\cdot h)(a\cdot U_h)]/2$.
The row representative is real. Sum over column images and multiply
by the square root of the row-to-column orbit size ratio divided by
$|m||j|$. An entry error of $10^{-9}$ suffices. To see this, the
absolute paths in each projected Fourier coefficient cost at most
$2 A_h$, including the Leray subtraction. With the norm weights,
the two derivative factors cost at most $1+2$ by
$|h|\le |m|+|j|$. The additional factor for $C$ is below one.
There are at most four images, ratio at most two, $A_h<16$, and
$\gamma_{1024}$ covers the $63$-term sums, normalization, projection
and all scalar arithmetic, giving less than $10^{-9}$ also with the
diagonal added. The scaled shell block has Frobenius norm below 16
and its scaling is below seven. Its error is below
$7\sqrt{680\cdot1634}\,10^{-9}<8\cdot10^{-6}$.
Using the sharper $\gamma_{1024}\cdot 2\cdot16\cdot3\cdot4\cdot2
<10^{-10}$ in the same count gives error below $8\cdot10^{-7}$.
This leaves less than $.00003$ in the Schur product, including
rounding via $\gamma_{8\cdot1634+32}16^2$.
The proposed Cholesky factor has Frobenius norm below 30 and the
checked Frobenius residual is below $10^{-8}$. Together the errors
are below $.0002$. Positive sums for coefficient and exterior
bounds allow $10^{-7}$ relative and $10^{-100}$ absolute error,
using at most $7\cdot10^6$ summands. This completes the proof of
\eqref{eq:aug3}.

\subsection{Removing damping and fixing time phase}
We restrict to the space--time symmetries of Appendix~\ref{app:center3}
and suppress the subscript zero on $L_0,B_0$. The operators and $R^*R$
preserve this subspace. Let $p=D^{-1}\partial_\tau Y_0$. We solve
\[
 Lx+p\omega=g,\qquad p^*x=0 .
\]
This phase equation is $\langle\partial_\tau Y_0,v\rangle=0$.
Put $W=[R^*,p]$, $\Lambda=\operatorname{diag}(I,0)$ and
$c=(Rx,-\omega)$. The system becomes
$Bx-Wc=g,\ \Lambda c-W^*x=0$. For approximate solutions $Y,X$ of
$BY=W$, $B^*X=W$, define
\[
 D_1=BY-W,\quad E_1=B^*X-W,\quad
 S=\Lambda-W^*Y+X^*D_1,\qquad Y_+=\binom{Y}{-e^*}
\]
with $e$ the final coordinate vector. Substituting $x=w+Yc$ gives the
exact elimination
\begin{align*}
 (B-D_1 S^{-1}E_1^*)w&=(I-D_1 S^{-1}X^*)g,\\
 (x,\omega)&=(w,0)+Y_+ S^{-1}(X^*g-E_1^*w).
\end{align*}
In particular, only the products with the actual residuals matter.
The certificate below establishes invertibility of $S$ and
\begin{equation}\label{eq:four3}
\begin{array}{ll}
 \|Y_+ S^{-1} X^*\|<64,&\|Y_+ S^{-1}E_1^*\|<1.7,\\
 \|D_1 S^{-1} X^*\|<.8,&\|D_1 S^{-1} E_1^*\|<.020 .
\end{array}
\end{equation}
Using \eqref{eq:inverse3B} now bounds the inverse into $(x,\omega)$ by
\[
 64+\frac{2.7\cdot1.8}{.0621/1.0975-.020}<210 .
\]
Use 250 in what follows. All equations extend from complex coordinates
to real solutions by uniqueness and conjugation.

\subsubsection*{The finite computation.}
The script \texttt{verify3.py} uses spatial representatives
$a\ge |b|$, $c\ge0$ for wave vector $(a,b,c)$ with $a+b+n$ even.
In this paragraph $a,b,c$ denote indices. In addition to the two
spatial actions, exchanging $a,b$ multiplies the swapped vector by
$(-1)^{a+c}i^n$ by the center symmetries. The polarizations above
are compatible or incompatible individually on the diagonals.
On the vertical axis choose the two unit directions parallel to
$(1,\pm1,0)$. This gives an orthonormal basis by the same orbit
construction. There are 235 damped coordinates. We compute both
lifts in the 3,951 coordinates
\[
 |k|^2\le60,\quad |k_3|\le4,\quad |n|\le10
\]
and extend by zero. The matrix formula above uses
$\widehat Y_0(m-j,n_{\rm out}-n_{\rm in})$ in place of $U_h$.
The additional diagonal is $.25+i\Omega_3 n/s$ plus the damping.
There are 30,584 further coordinates out to
$|k|^2\le196$, $|k_3|\le7$, $|n|\le16$. These are included explicitly
in the residual Grams, accumulated in batches of at most 384 rows.

\subsubsection*{Far exterior.}
For a lift $Q$ let $q_j$ be the Frobenius norm of its rows at the
individual \emph{unreduced} space--time index $j$. To obtain $q_j^2$,
sum the squared norms of its representative rows each divided by
its orbit size. Orthogonality of polarizations makes this exact.
Let $d_j$ denote spatial wave number length, and use $a_h=|v_{h}|$
for the unprojected center coefficient length, now indexed in
space and time. By divergence form the norms of the far rows of
$BY,B^*X$, respectively, are bounded by the positive convolutions
\[
 2\sum_j a_{m-j}\frac{y_j}{d_j},\qquad
 \frac{2}{d_m}\sum_j a_{m-j}x_j .
\]
Here $y_j,x_j$ are from $Y,X$, respectively. Reality gives
$a_{-h}=a_h$. The diagonal parts have no far contribution.
The direct summation in \texttt{far.cpp} omits shifts below $10^{-9}$
in computed coefficient length. Their total mass is below $3\cdot10^{-5}$,
so the discarded norm costs at most $6\cdot10^{-5}$ times the
respective lift Frobenius norm, by Young's inequality. The remaining
exterior sums have $\ell^2$ norms below $.00766,.00583$, respectively.
The far frequency column has norm below $10^{-4}$.
Positive sums allow relative $10^{-6}$ and absolute $10^{-100}$ for
rounding, covering the $77^2\cdot35\cdot83$ possible outputs and
the fewer than seven million center shifts. Thus both far residuals
have Frobenius norm below $.0086$.

\subsubsection*{Finite error allowances.}
Treat $X,Y$ as exact binary arrays. Let $M$ be the computed inverse
of $S_{\rm fl}$, the stored approximation to $\Lambda-W^*Y$.
The following bounds use Frobenius norms unless specified.
The observed upper bounds for $B$ on the finite section, $Y,X,W$
on that section, $S_{\rm fl},M$ are $67,12,13,10,13,44$.
Both interior lift residuals and $I-MS_{\rm fl}$ are numerically
below $10^{-10}$. Each exterior rectangle coupling to the section
has norm below 5. The entry error is below $10^{-10}$ by the same
absolute-path count, with at most eight images, ratio below three,
individual coefficient length below two, and
$(8\cdot3\cdot3\cdot4+30)\gamma_{512}<10^{-10}$.
The term 30 covers the diagonal and the scaled scalar column
with its $|n|\le16$ on these rectangles. Hence the section,
each exterior rectangle and the interior $W$ differ from exact
assembly by at most $4\cdot10^{-7},1.2\cdot10^{-6},10^{-8}$,
respectively. Only the frequency column and the diagonal of $R^*$
are nonzero in $W$.

The stored Grams of $Y_+,X$ have Frobenius norms below 16 and errors
below $10^{-8}$ using $\gamma_{8\cdot3951+32}13^2$.
A Cholesky residual check for $3.9I-Y_+^*Y_+$ and $8.9I-X^*X$
gives spectral norms $\|Y_+\|<2$, $\|X\|<3$.
Indeed the computed factors have Frobenius norm below 50 with
residuals below $10^{-8}$, and the margin $.1$ absorbs all rounding.
The error of each interior product is below
$\gamma_{8\cdot3951+32}67\cdot13<4\cdot10^{-9}$. This gives
$\|D_{1,\rm int}\|_F<9\cdot10^{-7}$ from the forward lift
bound. Consequently $\|S-S_{\rm fl}\|<2.8\cdot10^{-6}$ using
$3\cdot9\cdot10^{-7}$ for the last term and the checked errors of
$W^*Y$. The rounding allowance for $I-MS_{\rm fl}$ is below
$10^{-9}$, including the measured defect. The Neumann estimate
with $\|M\|<44$ yields $\|S^{-1}-M\|<.006$.

For either near residual, including the interior and explicit exterior,
assembly and products cost less than $6\cdot10^{-6}$ in Frobenius
norm. For example on the outer rectangle the bound is
$3\cdot1.2\cdot10^{-6}+10^{-7}
 +80\gamma_{8\cdot3951+32}\,5\cdot13<4\cdot10^{-6}$.
The two computed near residual Grams have traces below $.0081,.083$,
respectively. The error of forming these Grams of the rounded arrays
is below $10^{-8}$ by the same product bounds and positive trace
bounds. Since the far rows are orthogonal to the near ones, the true
Grams are bounded above in quadratic form by the computed Hermitian
parts plus $10^{-4}I$. Indeed
\[
 10^{-8}+.61(6\cdot10^{-6})+.0086^2<10^{-4}.
\]
In particular $\|D_1\|<.11,\ \|E_1\|<.31$.

Finally let $G_Q$ be the upper Gram for $Q=Y_+,X,D_1,E_1$,
using $10^{-7}I$ as padding for the first two. For each pair
$U,V$ in \eqref{eq:four3} use
$\|U M V^*\|^2\le\operatorname{tr}(G_U M G_V M^*)$ by the
Hilbert--Schmidt bound. The square roots are below
$63,1.62,.75,.0191$, respectively.
The trace allowances are $10^{-4}$ for the first product and $10^{-6}$
for the others. The scalar summation and matrix products cost at
most $20\gamma_{8\cdot236+32}\|G_U\|_F\|G_V\|_F44^2$ by forming
the three products successively and using Cauchy--Schwarz in the
trace. The Gram norms are below $16,16,.003,.021$ in the stated
order. Adding $.006\|U\|\|V\|$ proves \eqref{eq:four3}.
The script \texttt{certify.py} performs these final checks.

\subsection{Closing the nonlinear equation}
Write $v=Y_{\rm true}-Y_0$, $\omega=\Omega_{\rm true}-\Omega_3$ and
$A_0=\Omega_3\partial_\tau-\Delta/4$. Use the complete graph space
with norm the maximum of
\[
 \frac{(\|\nabla v\|_2^2+|\omega|^2)^{1/2}}{r},\qquad
 \frac{\|A_0v\|_2}{t_0},\qquad
 r=1.5\cdot10^{-10},\quad t_0=2\cdot10^{-9}.
\]
The inverse just derived, with velocity forcing $f_1$ and zero phase
row, gives the first numerator bounded by
$250\|D^{-1} f_1\|_2$. For $f_1\in L^2$, the equation then gives
the second numerator bounded by $\|f_1\|_2$ plus ten times the first
numerator. Indeed $\|\partial_\tau Y_0\|_2<1.53$ by a direct
coefficient sum and $(4.10+5.53)^2+1.53^2<100$.

On the closed unit ball, orthogonality yields
$\|\partial_\tau v\|_2\le t_0/\Omega_3$, $\|\Delta v\|_2\le4t_0$
and $\|\partial_\tau v\|_2\|\Delta v\|_2\le2t_0^2/\Omega_3$.
Integrating the derivatives of the squared spatial norms from a
point of at most mean value gives
\begin{align*}
 \sup_\tau\|v\|_{L^2_x}^2&\le r^2+4\pi r t_0/\Omega_3
                         <(1.6\cdot10^{-9})^2,\\
 \sup_\tau\|\nabla v\|_{L^2_x}^2&\le r^2+8\pi t_0^2/\Omega_3
                         <(8.2\cdot10^{-9})^2.
\end{align*}
The estimates hold first on polynomials and extend by completion.
By cubic shells,
$\sum_{k\ne0}|k|^{-4}\le24\sum_{j\ge1}j^{-2}+2\sum_{j\ge1}j^{-4}<49$,
so $\|v\|_{L^2_\tau L^\infty_x}\le 28t_0=5.6\cdot10^{-8}$.

For two unit-ball inputs $(v,\omega),(w,\sigma)$, the bilinear
remainder $\mathbb P((v\cdot\nabla)w)+\omega\partial_\tau w$
has $L^2_\tau\dot H^{-1}_x$ norm below $10^{-16}$, by divergence
form and the first trace estimate. Its $L^2$ norm is below
$5\cdot10^{-16}$ by the second trace estimate. Applying the fixed
inverse to minus the sum of $R_3$ and this remainder on the diagonal
maps the ball into itself by \eqref{eq:center3err}. The Lipschitz
constant is less than $.001$ by twice the bilinear bounds.
This gives the required exact periodic solution in
$C_\tau H^1_x\cap L^2_\tau H^2_x$ with time derivative in $L^2$.
It is smooth by strong-solution regularization and periodicity.
The center's first temporal Fourier coefficient has spatial norm
greater than $1.056$ and its nonplanar part has space--time norm
greater than $.3026$ by Parseval. Both remain nonzero on this ball.
Hence $2\pi/\Omega_{\rm true}$ is the least period and lies within
$4.1\cdot10^{-10}$ of $4.096432796173721$.

\section{Floquet spectrum of the nonplanar cycle}\label{app:spectral3}
We count characteristic values by a finite determinant with both
directions of coupling to its infinite complement retained. We first
work with $L_\zeta$ from Appendix~\ref{app:inverse3}, centered at
$Y_0$. In this appendix $z$ in a matrix argument denotes $\zeta$.
Only in the final step do we change the base flow and its frequency.

\subsection{A complete symmetry decomposition}
Write $I_h$ and $Z$ for the velocity pushforwards by
$(-x,-y,z+\pi)$ and $(x,y,-z)$, respectively, and $Q$ for the
pushforward by $(\pi-y,-x,z)$. The center and exact cycle are fixed
by $I_h,Z$ and satisfy $QY(\tau)=Y(\tau+\pi/2)$ in angular time.
These unitary spatial actions commute. The commuting finite-order
symmetries of the pencil give an orthogonal sum with
\[
 I_hw=pw,\quad Zw=qw,\quad
 Qw(\tau)=i^g w(\tau+\pi/2),\qquad
 p,q=\pm1,\quad g=0,1,2,3.
\]
Conjugation exchanges $g=1,3$ and conjugates the spectral parameter.
It therefore suffices to count on twelve polygons symmetric about
the real axis. This reduction allows arbitrary perturbations of the
three-dimensional velocity in the mean-zero class.

Put $D_h=\operatorname{diag}(-1,-1,1)$ and let $S_h$ interchange the
first two components. At fixed temporal index $n$, generate the
coefficient images of $w_{a,b,c}$ by
\[
 w_{-a,-b,c}=p(-1)^cD_hw_{a,b,c},\qquad
 w_{a,b,-c}=-qD_hw_{a,b,c},\qquad
 w_{b,a,c}=p(-1)^{a+c}i^{n+g} S_hw_{a,b,c}.
\]
In particular $a+b+n+g$ must be even. Take representatives
$a\ge|b|,\ c\ge0$ with the two polarizations
$(-b,a,0),(ac,bc,-a^2-b^2)$, or $(1,\pm1,0)$ on the vertical axis.
Normalize, drop inconsistent images and divide by the square root of
the orbit size. These rules exhaust the solenoidal space since on
each exceptional axis or diagonal the stabilizers are diagonal in
the stated polarizations.

\subsection{Elimination with approximate right and left solutions}
Let the core consist of $s=|k|^2\le11,\ |n|\le5$. In this splitting write
$L_z=\left(\begin{smallmatrix}A&B\\ C&D_c\end{smallmatrix}\right)$.
The compression $D_c$ to the complement has no added damping there.
The test multiplier in Appendix~\ref{app:inverse3} preserves the
complement. Its coercivity proof and the same compact perturbation
argument give, for $|\Im z|\le.767$,
\begin{equation}\label{eq:compl}
 \|D_c^{-1}\|^{-1}\ge
 \frac{.0621+\min(0,\Re z)}{1.0975}>
 \begin{cases}
 .056&\Re z\ge-.0003,\\
 .0425&-.015\le\Re z<-.0003 .
 \end{cases}
\end{equation}
For $\Re z\ge1.9$ the same bound applies to the entire $L_z$,
since $(\Re z)D^{-2}$ supplies the core damping. No spectral values
farther to the right need be searched.

Let $V,W$ be finitely supported approximations to
$D_c(0)^{-1}C(0)$ and $D_c(0)^{-*}B(0)^*$, respectively. Use the
following exact triangular operations on the full operator:
\begin{equation}\label{eq:lift3}
 \begin{pmatrix}1&-W^*\\0&1\end{pmatrix}
 L_z
 \begin{pmatrix}1&0\\-V&1\end{pmatrix}
 =
 \begin{pmatrix}\mathcal S&T\\R&D_c\end{pmatrix},
 \quad
 \begin{aligned}
 R&=C-D_cV,\quad T=B-W^*D_c,\\
 \mathcal S&=A-BV-W^*R .
 \end{aligned}
\end{equation}
The column transformation preserves the domain. The slope of
$\mathcal S$ in $z$ is $E_0+W^*E_1V$, where $E_0,E_1$ denote
$D^{-2}$ on core and complement. A poor approximate solve can thus
be detected by its residuals. No bound on the condition number of
the solver is needed.

The finite lifts use $s\le S$, $|n|\le J$, $|k_3|\le Z_0$, with
$s+2k_3^2+\lfloor n^2/2\rfloor\le H$ when $H$ is specified.
For $p=1,\ g=0,2$ take $(S,J,Z_0,H)=(90,12,5,114)$,
for $(-1,1,1)$ take $(73,11,4,96)$, and otherwise take
$(60,10,4,\infty)$. The core orders are $230$--$238$ and
the enlarged orders $3944$--$6133$. Outside this enlargement we
evaluate a further set of rows selected by the estimate below.
All other rows are included through a bound, with no spectral
truncation assumption.

\subsubsection*{Matrix assembly and arithmetic.}
Use the arithmetic assumptions of Appendix~\ref{app:transverse}.
For output $k$, input $j$, row polarization $a$ and signed column
image $v$, let $u$ denote the projected center coefficient at the
difference of both indices, including temporal frequency. The term in
$N$ is
\[
 \frac{i}{|k||j|}
 \left[(u\cdot j)(a\cdot v)+(a\cdot u)(v\cdot(k-j))\right].
\]
Sum over input images and multiply by the square root of the
output-to-input orbit size ratio. In the outer rectangles the code
uses $v\cdot k$ for the last dot product. For the adjoint use $-i$
and replace the second product by $(a\cdot j)(v\cdot u)$, by reality
and solenoidality. The diagonal in the interior is
$.25+i\Omega_3 n/s$ at zero shift.

Here are details of the tolerances entering the contour calculation.
The files in \texttt{pole/} treat the computed lifts as exact binary
arrays. Zero-shift assembly costs less than $6\cdot10^{-12}$ per
complex entry. Indeed the unprojected vector norm is below four,
and the absolute paths of the projection cost at most eight in
Euclidean norm by Cauchy--Schwarz. Including the weights, the two
terms cost at most $8(1/|k|+1/|j|+1/|k|)$ per image, and the image
factor is $\sqrt{b_k b_j}\le 8$ for orbit sizes $b_k,b_j$.
The diagonal is below 21 on the enlarged interior. A
$\gamma_{240}$ bound on $8\cdot24+21$ suffices, including square
roots, normalization, real and imaginary parts, the projection,
dot products and accumulation of eight images. The polarizations
before normalization have exact integer components up to powers
of $i$. Underflow costs less than $10^{-70}$ in these bounds.

The verifier uses the looser size limits $h<9000$ for enlarged
order and $l<70000$ for total explicit rows. It checks
$\|V\|_F,\|W\|_F<11$, $\|V^*V\|_F<12$, $\|W^*W\|_F<18$
and $\|E_1V\|_F,\|E_1W\|_F<2$. In particular the two stacked
maps with identity have norms below 4 and 5, respectively.
Frobenius norms of the interior operator and either exterior
rectangle are below 130 and 30. For a product of inner dimension
$m$ use $\gamma_{8m+32}$ times the product of the Frobenius norms.
This allows less than $2\cdot10^{-8}$ per full residual product,
using addition in quadrature over disjoint row blocks. Rounding in
the diagnostic norms is covered by the slack in the displayed bounds
(the recorded values are strictly interior even with a relative
allowance $10^{-6}$). The rounded interior residuals at zero have
norm below $10^{-9}$. The stored constant matrix differs from the
computed $A(0)-B(0)V$ by less than $10^{-10}$. Thus the error in
$\mathcal S(0)$, including $W^*R(0)$ on the interior, is bounded by
\[
 20h\,(6\cdot10^{-12})+6(2\cdot10^{-8}+10^{-9})+10^{-10}.
\]
The slope discrepancy in a separate product is below $10^{-11}$,
and its rounding error below $2\cdot10^{-9}$. This gives
$3\cdot10^{-6}$ for the whole pencil on $|z|<2.1$.

For $R,T^*$ retain the rounded explicit exterior rows, the exact
omitted rows, and the interior terms $-zE_1V,-\overline z E_1W$.
Each omitted zero-shift interior residual together with the explicit
assembly error costs at most
$5\sqrt{lh}\,(6\cdot10^{-12})+2\cdot10^{-8}+10^{-9}
<5\cdot10^{-6}$. The three retained row sets are disjoint.
For the explicit exterior Gram matrices the computed traces are
below 3. With blocks of at most 320 rows, the product error plus
accumulation is less than $10^{-9}$ by summing
$\gamma_{8\cdot320+32}$ times each squared Frobenius norm and
allowing 220 additions. The mass Grams are separately recomputed
within $10^{-12}$ and have the same $10^{-9}$ allowance by the
$h$-term product bound. This explains all four tolerances below.

\subsubsection*{Omitted residuals in the stability calculation.}
The following weighted Schur estimate permits an irregular finite
exterior. Use $i=(k,n)$ and $r=(l,m)$ for full space--time indices,
$|i|=|k|$, $|r|=|l|$, with nonzero spatial frequencies. Let
$u_h$ majorize the Euclidean norm of each velocity coefficient of
the approximate orbit, for $h=r-i$. We use the norm before the Leray
projection and take maxima over the spatial symmetries and reversal of
temporal frequency. For the primal and adjoint residuals, respectively,
the coupling between normalized coordinates is bounded by
\[
 K^+_{ri}=2u_{r-i}/|i|,\qquad K^-_{ri}=2u_{r-i}/|r|.
\]
Indeed, the transport and stretching terms are the divergence of two
tensor products. Its derivative costs $|r|$ before the output weight
$1/|r|$ is applied. The input weight supplies $1/|i|$. The adjoint
interchanges the roles of the indices, and $u_h=u_{-h}$.

Let $A$ be the stack of the core identity and the relevant lift,
with the sign chosen for the residual. Choose strictly positive
weights $w_i$ on the input support, constant on each symmetry orbit,
and write $K$ for either kernel. For an omitted set $O$ of output
indices define
\[
 t_r=\sum_i K_{ri}w_i,\qquad
 d_i=w_i^{-1}\sum_{r\in O}K_{ri}t_r .
\]
For any core vector $a$, weighted Cauchy--Schwarz at each output gives
\[
 \sum_{r\in O}\left(\sum_iK_{ri}|(Aa)_i|\right)^2
 \le \sum_i d_i |(Aa)_i|^2 .
\]
Here the coefficients on the left are the full vectors after
isometric extension from symmetry representatives. Since $d_i$ is
constant on each orbit, the right side equals
$\|\operatorname{diag}(\sqrt{d_i})Aa\|_2^2$ in representative
coordinates, repeating the weight for each allowed polarization.
The choice of the signs of the rows of $A$ is immaterial for this
bound. In practice $w_i$ is the maximum row norm over the polarizations
divided by the square root of the orbit size, floored at $10^{-14}$.
The explicit exterior is selected using the two $t_r$ values and
contains all admissible polarizations at every selected label.
Neither these weights nor the ranking of labels requires an error
bound. For a fixed label of orbit size $b_r$, the first sum can be
computed by sending each representative input $i$ with multiplicity
$b_i$ through all shifts, then dividing the accumulated output by $b_r$.
The second sum uses all shifts from one input representative.

\subsubsection*{Arithmetic for the tail estimate.}
The code \texttt{tail.py} treats the computed magnitudes at most
$10^{-10}$ separately. Their total is below $5\cdot 10^{-6}$, with
a factor $1.00001$ allowed on summation, and the contribution is at
most twice that total times $\|A\|$ by Young's inequality. The other
shifts number fewer than $400000$. Both contractions in
\texttt{tail.cpp} are positive sums. Each first sum has at most
$8\cdot20000$ contributions, since each input representative and
output image determine a single shift. Each second sum has at most
$400000$. Thus the usual binary64 $\gamma_j$ bound with
$j=10^6$ per sum suffices, including the scalar factors and the
three-component norms. A factor $1.00002$ on the resulting norm
covers these errors and the scaling of the rows.

For either matrix whose norm is needed, divide by a padded Frobenius
bound $F$ and form its Gram matrix. The arrays have at most $20000$
rows and $600$ columns, so the complex product bound
$\gamma_{8\cdot20000+32}$ puts the error below $10^{-9}$ after scaling.
Check the Frobenius defects of the candidate Gram eigensystem and its
orthogonality below $10^{-8}$. The eigenvector matrix has Frobenius
norm below $25$ and the diagonal entries are bounded by $1.001$.
With $\gamma_{8\cdot600+32}$ each diagnostic error is below $10^{-9}$.
Applying the adjoint of the candidate eigenvector matrix to an
eigenvector of the exact scaled Gram therefore bounds the squared
operator norm by $F^2(\lambda_{\max}^{\rm calc}+10^{-7})$. If
$F<10^{-12}$ the Frobenius bound suffices directly. The implementation
allows a further $10^{-12}$ absolute error in each final estimate.

\subsection{A contour test for the number of exponents}
\label{sec:contourtest}
We give the details of the finite-dimensional argument because the
unperturbed pencil can be badly conditioned near the two neutral
exponents. In each sector let $\mathcal S(z)$ be the lifted core
matrix, $R(z),T(z)$ the two lift residuals and $D(z)$ the omitted
block $D_c(z)$ of \eqref{eq:lift3}. The exact Schur matrix is
\[
 \mathcal K(z)=\mathcal S(z)-T(z)D(z)^{-1}R(z).
\]
Only the determinant on this finite core is used.
Suppose $D$ is invertible throughout a closed polygon and
$\mathcal S$ is invertible on its boundary. There it suffices to test
\begin{equation}\label{eq:schurcontour}
 \|D(z)^{-1}\|\,\|R(z)\mathcal S(z)^{-1}T(z)\|<1 .
\end{equation}
Indeed, multiplying the correction by $\theta\in[0,1]$ leaves the
Schur matrix invertible on the boundary, by the identity relating
$I-AB$ and $I-BA$. The argument principle applied to the resulting
determinants shows that $\mathcal K$ and $\mathcal S$ have the same
number of zeros counted with multiplicities. This test retains the
directions of both residuals, which is important near a pole of the
core inverse.

\subsubsection*{Finite input and pole counting.}
Write $s+zM$ for the stored pencil. The inputs to this step are
$\|\mathcal S(z)-s-zM\|\le 3\cdot10^{-6}$ and decompositions
$R=R_b+\delta R$, $T=T_b+\delta T$, with
$\max(\|\delta R\|,\|\delta T\|)\le e=5\cdot10^{-6}$.
On a segment with $|z|\le r$ the upper Gram matrices used for
$R_b^* R_b$ and $T_b T_b^*$ are, respectively,
\[
 G_r=G+r^2G_V+[\ell^2+10^{-9}(1+r^2)]I,\qquad
 H_r=H+r^2H_L+[\ell^2+10^{-9}(1+r^2)]I .
\]
The displayed stored matrices are understood to be Hermitian parts,
and $\ell$ is the upper bound for either exterior tail in that sector.
The terms proportional to $r^2$ act on the finite lift support. They are orthogonal
to the two exterior residuals at $z=0$.

Let $P,\Lambda$ be proposed right eigenvectors and diagonal roots for
$s+zM$, and $Q$ a proposed inverse of $MP$. All three are now fixed
dyadic arrays. The script checks invertibility of $P$ by a numerical
inverse $V_0$ with $\|I-PV_0\|<10^{-6}$, and verifies
\[
 b\ \ge\ \|I-MPQ\|,\quad b<10^{-4},\qquad
 d\ \ge\ 3\cdot10^{-6}+\|sP+MP\Lambda\|\,\|P^{-1}\|.
\]
In particular $MP$ is invertible. The comparison pencil
$\widehat{\mathcal S}=MP(zI-\Lambda)P^{-1}$
is within $d$ of $\mathcal S$ and has known roots with their full
multiplicities. Set $J=P(zI-\Lambda)^{-1}Q$. Whenever
$\eta=b+d\|J\|<1$, the line segment between the two pencils is
invertible, since right multiplication by $J$ gives a distance at
most $\eta$ from $I$. This second homotopy verifies the count without
a hypothesis on the accuracy or separation of the proposed
eigenvectors.

The error in using $J$ in \eqref{eq:schurcontour} is estimated before
taking the product of the large unweighted inverse norms. In fact
\begin{equation}\label{eq:productcontour}
 \|R\mathcal S^{-1}T\|
 \le \|RJT\|+\frac{\|RJ\|}{1-\eta}
       \big(d\|JT\|+b\|T\|\big).
\end{equation}
To see this, write $\mathcal S^{-1}=J(\mathcal S J)^{-1}$ and
$I-\mathcal S J=I-MPQ+(\widehat{\mathcal S}-\mathcal S)J$.
We bound the four norms of $J,R_bJ,JT_b,R_bJT_b$ on each segment.
An arbitrary error of norm $e$ in each residual adds at most
$e\|J\|$ to each one-sided term and
$e(\|R_bJ\|+\|JT_b\|)+e^2\|J\|$ to the two-sided term.
Use $\|T\|\le\sqrt{\|H_r\|}+e$.

\subsubsection*{Bounds between test points.}
For a segment centered at $z_c$ with half-length at most $h$, put
$v_i=1/(z_c-\Lambda_{ii})$ and bisect until
$q=h\max_i |v_i|<0.56$. The four bounds use the same diagonal
resolvent between factors whose Gram matrices $A,B$ are bounded
above by
\[
 A=P^*G_rP\ \text{or}\ P^*P,\qquad
 B=QH_rQ^*\ \text{or}\ QQ^*.
\]
Replacing a Gram matrix by a Loewner upper bound increases the
resulting operator norm bound, by factoring the original map
through the square root of the upper bound by a contraction.
For $k=0,\ldots,6$ set $w_i=h^k v_i^{k+1}$. The Frobenius norm
squared of the corresponding Taylor term with these factors is
$w^*(A\circ B^{\mathsf T})w$, where $\circ$ denotes entrywise
multiplication. The sum of omitted terms is bounded by
\[
 \frac{\sum_i |h^7v_i^8|\sqrt{A_{ii}B_{ii}}}{1-q}.
\]
For the constant term a sharper bound is sometimes needed.
Let $C=A\operatorname{diag}(v)B\operatorname{diag}(\overline v)$.
Its spectral radius is the square of the desired norm. Hence
$\|C^j\|_F^{1/(2j)}$ is an upper bound for any positive integer
$j$. The script takes the best of the bounds from successive
squarings up to $j=64$, stopping earlier when sufficient. A failed
segment test prompts bisection.

\subsubsection*{Rounding in the contour calculation.}
Here are the allowances used in \texttt{cover.py}. All core orders are
below $260$. In the arithmetic model above, the Frobenius error of a
matrix product is bounded by $g\|A\|_F\|B\|_F$, $g=6\cdot10^{-13}$,
which exceeds $\gamma_{8\cdot512+64}$. Reported Frobenius norms are
enlarged by $1+10^{-8}$ with an additional $10^{-70}$ for underflow.
This covers even a sequential dot product with $2^{18}$ entries.
For the residual of $MPQ$ the two products cost
$g(\|M\|_F\|P\|_F+\|(MP)_{\rm fl}\|_F)\|Q\|_F$,
and the check adds $10^{-10}$. For $sP+MP\Lambda$ use
\[
 g\big(\|s\|_F\|P\|_F+
   (\|M\|_F\|P\|_F+\|(MP)_{\rm fl}\|_F)\max_i|\Lambda_{ii}|\big).
\]
The slack in $g$ includes diagonal scaling and the final addition.
For a Gram transformation $W^*(G+aI)W$ the program adds
$3g\|W\|_F^2(\|G\|_F+a)I$ after symmetrization, or
$2g\|W\|_F^2 I$ for $W^*W$. Combining the constant and $r^2$
parts uses an additional diagonal pad of $2\cdot10^{-14}$ times
the sum of their Frobenius bounds.

The tests use $z_0=0$, dyadic segment midpoints with $10^{-13}$
added to each half-length, $10^{-7}\le |z_c-\Lambda_{ii}|<10^4$,
and explicit real division by the squared modulus.
Subtraction, division and at most eight complex multiplications
cost less than $10^{-11}$ relative error in each Taylor coefficient
in modulus, apart from underflow. The quadratic form bound adds
$(3\cdot10^{-10}+10^{-14})\|A\circ B^{\mathsf T}\|_F\|w\|_2^2$
and $10^{-70}$ before the square root. For $C$ the initial error
bound is $(g+10^{-11})\|A\|_F
\|\operatorname{diag}(v)B\operatorname{diag}(\overline v)\|_F$.
If the present Frobenius error is $f$ and the computed matrix has
norm bounded by $m$, the next error is bounded by
$g m^2+2mf+f^2$. Positive scalar bounds use relative pads of at least
$10^{-10}$ and absolute pads where needed. Finally the omitted
Taylor terms use a factor $1.00001$. The certified tests and counts
are reproduced by \texttt{verify\_contours.py}.

\subsubsection*{Inverse of the full pencil on the contour.}
Let $E=(I,-V^{\mathsf T})^{\mathsf T}$ be the core column lift,
$F=(I,-W^*)$ the row lift and $J_h$ the inclusion of the omitted
space. Here $W^*$ is the row correction used to form the Schur
matrix. If $\mathcal L$ denotes the full pencil, block elimination
gives exactly
\begin{align*}
 \mathcal L^{-1}
  &=E\mathcal S^{-1}F+
     (J_h-E\mathcal S^{-1}T)
        (D-R\mathcal S^{-1}T)^{-1}
     (J_h^*-R\mathcal S^{-1}F).
\end{align*}
Indeed the two block triangular changes of variables with columns
$(E,J_h)$ and rows $(F,J_h^*)$ give the block matrix with entries
$\mathcal S,T,R,D$. Now put $\kappa=\|R\mathcal S^{-1}T\|$, let
$\delta$ be the lower bound on $1/\|D^{-1}\|$ and write
$j_0,r_0,t_0$ for upper bounds on
$\|\mathcal S^{-1}\|,\|R\mathcal S^{-1}\|,\|\mathcal S^{-1}T\|$.
Writing $u=\|E\|$ and $v=\|F\|$ gives
\[
 \|\mathcal L^{-1}\|\le
 uvj_0+\frac{(1+ut_0)(1+vr_0)}{\delta-\kappa}.
\]
The one-sided estimates used here are
\[
 j_0=\frac{\|J\|}{1-\eta},\qquad
 r_0=\frac{\|RJ\|}{1-\eta},\qquad
 t_0=\|JT\|+j_0(d\|JT\|+b\|T\|).
\]
They follow by the same identity as \eqref{eq:productcontour}.
Each estimate is applied on the individual segment, before maximizing
the resulting inverse bound.

\subsubsection*{Numerical certificate.}
Use the rectangle $[-.0003,1.9]+i[-.767,.767]$.
For $p=1$ and $g=0$ include the additional rectangle
$[-.015,-.0003]+i[-.085,.085]$ and test the outer boundary of the
union. We take $u=4,v=5$ as upper bounds. The omitted block has
$\delta=.056$ in the first rectangle and $\delta=.0425$ in the
additional one. The largest bounds for $\kappa$ are less than
$.05416$ on the right edge, $.01399$ on the added edges, and
$.05195$ elsewhere. In all cases $b<2.53\cdot10^{-8}$,
$d<3.06\cdot10^{-6}$ and $\eta<.05$ on the segments tested.
The table gives the number of core coordinates, number of accepted
segments, an upper bound for the full inverse norm, and the
algebraic count. Sector $g=3$ follows by complex conjugation from
$g=1$. There is exactly one simple zero in each of the two enlarged
polygons and no zero in any other sector.
\begin{center}
\small
\begin{tabular}{rrr r r r r}
\toprule
$p$ & $q$ & $g$ & Core & Segments & $\|\mathcal L^{-1}\|$ & Count\\
\midrule
$-1$ & $-1$ & 0 & 230 & 14 & 10700 & 0\\
$-1$ & $-1$ & 1 & 232 & 11 & 9800 & 0\\
$-1$ & $-1$ & 2 & 230 & 12 & 10300 & 0\\
$-1$ & 1 & 0 & 230 & 14 & 10600 & 0\\
$-1$ & 1 & 1 & 232 & 18 & 9800 & 0\\
$-1$ & 1 & 2 & 230 & 12 & 13600 & 0\\
1 & $-1$ & 0 & 235 & 26 & 34800 & 1\\
1 & $-1$ & 1 & 238 & 12 & 24700 & 0\\
1 & $-1$ & 2 & 235 & 24 & 35000 & 0\\
1 & 1 & 0 & 235 & 38 & 47300 & 1\\
1 & 1 & 1 & 238 & 13 & 25100 & 0\\
1 & 1 & 2 & 235 & 22 & 29700 & 0\\
\bottomrule
\end{tabular}
\end{center}

\subsection{Changing to the exact orbit and interpreting the count}
The perturbation must be bounded on the chosen $L^2$ space.
Changing the coefficient of $\partial_\tau$ directly would fail this
test. Instead set $r=\Omega_3/\Omega_{\rm true}$ and multiply the
physical Floquet equation by $r$, writing $z=r\lambda_{\rm phys}$.
In normalized coordinates the new pencil is
\[
 \widetilde L_z=(\Omega_3\partial_\tau+z)D^{-2}
                  +r(\tfrac14 I+N_Y).
\]
Here $N_Y$ is defined with $Y$ in place of $Y_0$. By divergence form
$\|N\|\le2\|Y_0\|_\infty$. The product estimate
$\|uv\|_2\le7\|Du\|_2\|Dv\|_2$ for mean-zero fields follows by
Young's inequality as detailed in Appendix~\ref{sec:basin}.
Consequently, uniformly in $z$,
\[
 \|\widetilde L_z-L_z\|
 \le |r-1|(.25+2\cdot4.10)+14r\,(8.2\cdot10^{-9})
 <1.2\cdot10^{-7}.
\]
All symmetry projections still commute. The contour inverse bound
$50000$ times this perturbation is below $.0061$. The straight
homotopy is therefore invertible on every sector boundary, with
inverse below $51000$. Its complementary block stays invertible
throughout by \eqref{eq:compl}. The exact finite Schur determinants
have the same counts as before. The bound to the right of $1.9$
persists as well.

Both $\partial_\tau Y$ and $\partial_z Y$ are nonzero by the
coefficient bounds. After multiplication by $D$ they lie in the
kernel at zero, respectively in $(1,1,0)$ and $(1,-1,0)$.
Each uses the entire algebraic count of its polygon. Thus $z=0$
is the only characteristic value for $\Re z\ge-.0003$,
$|\Im z|\le\Omega_3/2$, and the two singularities are simple
within their sectors. In particular, there can be no nontrivial
chain $\widetilde L_0 x_1=-D^{-2}x_0$ with
$0\ne x_0\in\ker\widetilde L_0$. Such a chain, projected to a
sector with nonzero $x_0$, would give a vector polynomial with
residual $O(z^2)$, hence a determinant zero of order at least two
after analytic elimination of the complement. The core component
of a null vector cannot vanish.

Let $E(t,s)$ denote the physical variational evolution. Its period
map on $H^1$ is compact by parabolic smoothing. For any nonzero
multiplier $\mu$ take a logarithm with
$\lambda_{\rm phys}=P^{-1}\log\mu$ in the fundamental strip.
An eigenvector $w$ gives the periodic field
$e^{-\lambda_{\rm phys}t}E(t,0)w$, smooth by periodicity.
Its normalized representative lies in the kernel just counted.
The two tangent vectors remain nonzero at every phase by forward
uniqueness and periodicity, and vertical reflection makes them
orthogonal. A generalized eigenvector at one, with
$(E(P,0)-I)w=w_0$ and $w_0$ a nonzero eigenvector, would give the
periodic field $E(t,0)w-(t/P)E(t,0)w_0$. Its equation has right
hand side $-E(t,0)w_0/P$. After scaling, this is precisely the
excluded chain, up to a nonzero constant. This proves the claimed
semisimplicity and multiplier bound at every phase. Time changes
of the initial phase and vertical translations conjugate the
periodic pencils by isometries, so the same inverse bounds hold
for every member of the family with the correspondingly transported
symmetry projections.

\section{An explicit basin estimate for the nonplanar orbit}
\label{sec:basin}
This section converts the contour bound into a sufficient test for
entry into the basin. We keep the dependence on the inverse bound
explicit because the estimate is quite conservative.
Write $Y(t)$ for the exact nonplanar orbit in physical time, $P$ for
its period, $\rho=\Omega_{\rm true}/\Omega_3$ and
$\|u\|_j=\|(-\Delta)^{j/2}u\|_{L^2_x}$ on mean-zero solenoidal fields.
Set
\[
 Q(v,w)=-\mathbb P((v\cdot\nabla)w),\qquad
 C(t)v=Q(Y,v)+Q(v,Y),\qquad A(t)v=\tfrac14\Delta v+C(t)v .
\]
Let $B\ge1$ bound the inverse of
$F(\zeta)=\rho^{-1}(\partial_t-A(t))+\zeta$
from periodic $L^2_t\dot H^{-1}_x$ to $L^2_t\dot H^1_x$
on the boundary of each sector's polygon. Here $\partial_t$ acts on
$P$-periodic functions. Thus the time diagonal in $F$ is
$i n\Omega_3$. Use the spectral count and semisimplicity established
above. Put
\[
 \beta=.0003\rho,\qquad K=10^4 B,\qquad d_*=(720K^2)^{-1}.
\]
With the true pencil bound $B=51000$ this gives $K=5.1\cdot10^8$
and $d_*>5.3\cdot10^{-21}$.

\subsubsection*{Entry test.}
If a state is within distance $d\le d_*$ of the time and vertical
translation orbit of $Y$ in $\dot H^1$, its solution exists globally
forward and approaches a fixed translate of $Y$ exponentially.
In coordinates aligned with the initial comparison state,
the distance to the orbit at physical time $s\ge0$ is at most
$24Kd\exp[-\beta(s-P/100)]$.
For $s\ge P+P/100$ the comparison translate can be held fixed.
All estimates are invariant under either initial translation.

\subsubsection*{Weighted inverse.}
On the line $\Re\zeta=-.0003$ in a fundamental frequency interval,
the periodic inverse is bounded by $99B$. In a sector with a neutral
mode the left boundary extends to $-.015$ for $|\Im\zeta|\le.085$.
The operator
$\zeta F(\zeta)^{-1}/(\zeta+.030)$ is analytic inside that polygon
after removal of the simple pole at zero. The prefactor has modulus
at most one on the boundary. Apply the maximum principle to scalar
matrix elements and use
$|\zeta+.030|/|\zeta|\le99$ on the line. In the other sectors
the line is already on the boundary. Orthogonality permits taking
the maximum over sectors.

For a time interval $I$ put
\[
 U_j(w;I)=\|e^{\beta t}w\|_{L^2(I;\dot H^j)},\qquad
 X(w;I)=\max\{U_2(w;I),\ \sup_{t\in I}e^{\beta t}\|w(t)\|_1\}.
\]
These time integrals are unnormalized. On the whole real line the
inverse $R$ of $\partial_t-A$ satisfies
\[
 U_1(Rf;\mathbb R)\le M U_{-1}(f;\mathbb R),\qquad M=100B.
\]
Indeed, after conjugation by $e^{\beta t}$ use the Fourier transform
in the integer period index. The transform of $u$ at frequency
$\xi\in[-\pi/P,\pi/P]$ is
$\sum_{j\in\mathbb Z} e^{-i\xi(t+jP)}u(t+jP)$ on $0\le t<P$.
It is periodic in $t$ and preserves the norm with frequency measure
$P\,d\xi/(2\pi)$. The transformed operator is
$\rho F((i\xi-\beta)/\rho)$. Now $\rho>.999$ gives the asserted bound.

\subsubsection*{Solving the linear problem with two phase corrections.}
Let $h$ be the initial discrepancy, let $f$ be supported on $t\ge0$,
and set $E=12\|h\|_1+U_0(f;\mathbb R)$. On the whole line define
\[
 j(t)={\bf1}_{t>0}e^{t\Delta/4}h,\qquad
 w=j+R(f+Cj).
\]
The jump at zero is $h$. We suppress $\mathbb R$ in whole-line norms
and take one-sided traces at the jump. First $X(j)\le1.42\|h\|_1$
by Fourier integration. For two mean-zero factors,
$\|uv\|_{L^2_x}\le7\|u\|_1\|v\|_1$.
Indeed the absolute values of their Fourier coefficients have
$\ell^{4/3}$ norms at most
$(\sum_{k\ne0}|k|^{-4})^{1/4}$ times the respective $\dot H^1$
norms. Use Young's convolution inequality and the cubic shell
bound $\sum_{k\ne0}|k|^{-4}<49$. This also works for vector
contractions using coefficient lengths. The center estimates
$\|Y_0\|_\infty<4.10$, $\|\nabla Y_0\|_{\infty,\mathrm{op}}<5.53$
and $\sup_t\|Y-Y_0\|_1<10^{-8}$, with phases matched, give
\[
 \|Cv\|_{-1}\le8.21\|v\|_1,\qquad
 \|Cv\|_0\le9.63\|v\|_1+1.4\cdot10^{-7}\|v\|_2.
\]
Use divergence form for the first estimate. Thus
$U_1(w-j)\le ME$ and $U_1(w)\le1.12ME$.
For $y=e^{\beta t}(w-j)$ the heat equation has right hand side
$g=e^{\beta t}(f+Cw)+\beta y$. Fourier integration gives
$\|y\|_{L^2_t\dot H^2_x}\le4\|g\|_{L^2}$ and
$\sup_t\|y(t)\|_1\le\sqrt{2}\|g\|_{L^2}$.
To justify the regularity first keep the center terms fixed at their
known $L^2_t\dot H^1_x$ inputs. The term linear in $y$ from
$Y-Y_0$ composed with the heat inverse is a contraction on both
$L^2_t\dot H^1_x$ and $L^2_t\dot H^2_x$, with bound
$4\cdot1.4\cdot10^{-7}$ using divergence form on the first space.
Uniqueness in the first space identifies the solutions.
Consequently
\[
 X(w)\le1.42\|h\|_1+4\big[
 E+(9.63\cdot1.12+\beta)ME+1.4\cdot10^{-7}X(w)\big],
 \qquad X(w)\le48ME.
\]

Write $T=(\dot Y,\partial_zY)$. For $t<0$ we have $w(t)=T(t)c$
for a constant $c\in\mathbb R^2$. Indeed $w$ is homogeneous there.
At any fixed phase the stable spectral subspace of the period map
multiplied by $e^{\beta P}$ has spectral radius below one. Applying
its powers to the bounded data $e^{\beta(t-mP)}w(t-mP)$ and
letting $m\to\infty$ kills the stable component. The two periodic
tangent solutions span the remaining subspace.
They are orthogonal by vertical reflection. Both have root mean
square spatial $L^2$ norm over one period exceeding $1/4$, by the
first temporal and nonplanar coefficient bounds and Parseval.
Hence $|c|\le4 e^{\beta P}U_1(w)/\sqrt P\le3U_1(w)$.

On $t\ge0$ set $\chi=(1-t/P)_+$ and
\[
 v=w-\chi Tc,\qquad (a,b)=-\chi' c .
\]
Then $v(0)=h$ and
$(\partial_t-A)v=f+a\dot Y+b\partial_zY$.
Since $Tc$ on $[0,P]$ is the translate of $w$ on $[-P,0)$,
$X(v;[0,\infty))\le(1+e^{\beta P})X(w)$.
Also $\|(a,b)\|_\infty\le3U_1(w)/P$ using the Euclidean norm.
Thus the linear construction satisfies
\[
 Z(v,a,b):=\max\{X(v;[0,\infty)),100\|(a,b)\|_\infty\}
 \le100ME=KE .
\]

\subsubsection*{Closing the nonlinear problem.}
Work in the complete norm $Z$ with $v$ continuous in $\dot H^1$
and $a,b$ real essentially bounded functions supported on $[0,P]$.
Apply this linear construction with
\[
 f=(1+a)Q(v,v)+a A(t)v+b\partial_z v
 \quad (t\ge0).
\]
On a closed $Z$-ball of radius $r\le1$ we have
$U_0(f)\le8r^2$ and Lipschitz bound $15r$ into $U_0$.
For the latter use $7(2+.03)+2(10+1)/100<15$, from the product
bound and $\|Av\|_0\le10\|v\|_2$.
Take $r=24Kd$ with $d=\|h\|_1\le d_*$.
Then $Kr\le1/30$, $K(12d+8r^2)\le r$ and the Lipschitz
constant is at most $1/2$. The fixed point is a strong solution in
the adjusted coordinates, as the equation gives a locally $L^2$
time derivative.

If $\mathcal N$ denotes the forced Navier--Stokes vector field,
$W=Y+v$ satisfies
$W_t=(1+a)\mathcal N(W)+b\partial_zW$.
With $s=t+\int_0^t a$ and $q=\int_0^t b$,
$W(t,x,y,z-q)$ is the physical solution at time $s$,
by vertical translation invariance of the forcing.
The clock increases strictly and both phase corrections are constant
after $t=P$. The bound follows from $\|v(t)\|_1\le r e^{-\beta t}$
and $|s-t|\le P/100$.

\section{A periodic energy estimate and the unstable trajectory}
\label{app:launch}
Let $A_0(\tau)$ denote the velocity generator linearized about the
planar polynomial $U_0(\tau)$, and $D=-\Delta$. In the real space
$\mathcal H$ of Section~\ref{sec:launch}, we construct a symmetric
finite-rank trigonometric polynomial $C(\tau)$ and write $M=I+C$,
$p(v)^2=\langle Mv,v\rangle$. The following inequalities hold for
all $\tau$:
\begin{align}
 .93I\le M\le196I,\qquad
 \|C'\|\le320,\qquad \|\nabla Cv\|_2\le32p(v),\label{eq:metric-size}\\
 \tfrac12\Omega_*\langle C'v,v\rangle+\langle Mv,A_0v\rangle
 \le .10p(v)^2-.01\|\nabla v\|_2^2 .\label{eq:metric-coerc}
\end{align}
Primes denote angular derivatives, and $\Omega_*$ is the planar center
frequency. In particular no estimate of a numerical eigenvalue gap
is needed to obtain \eqref{eq:metric-coerc}.

\subsection*{Representatives and candidate matrices}
The correction acts separately in $|k_z|=j$, $j=0,1,2$. In each block
use one $m=(x,y)$ from the pair $\pm m$, taking $x>0$ or $x=0,\ y\ge0$.
For $m\ne0$ use the normalized vectors
$(-y,x,0)$ and $(jx,jy,-|m|^2)$, the second only for $j>0$. At $m=0$
only $j=1$ occurs and both horizontal units are taken. Multiply by
$i^{j+1}$, extend to the sign images using the two symmetries, and
divide by the square root of the orbit size. This gives a real
orthonormal basis of the block. Use the core $D\le 14^2$ and auxiliary
cutoff $D\le19^2$, where $D$ acts as multiplication by $|m|^2+j^2$.
The core dimensions are $306,610,592$.

Write $A=A_0-.10I$. In these coordinates each planar velocity
coefficient is $i b_h$ with $b_h=(h_2,-h_1,0)\widehat\omega_0(h)/|h|^2$.
For row polarization $a$, column image $p$ at wave vector $k$ and
shift $h$ from column to row, the matrix entry contribution is
$(b_h\cdot k)(a\cdot p)+(p\cdot h)(a\cdot b_h)$, with $h$ padded by
zero. Sum over the column images with the symmetry signs and multiply
by the square root of the row-to-column orbit-size ratio. Add the
diagonal $-D/4-.10I$. Leray projection is implicit in the row vector.

The generator of \texttt{connect/metric.py} proposes $C$ by solving a
forced Lyapunov equation on the core, adding a positive cost to low
spatial frequencies. The cost is supported on $D\le14$ and obtained
from the positive part of the normalized symmetric generator there,
with smoothing and padding. A three-stage Gauss method and a discrete
Lyapunov solve give twelve candidate matrices on a quarter-period.
Their accuracy as solutions to that auxiliary problem is immaterial.
Take these symmetric binary matrices as exact. Extend to 48 samples
by conjugating with the signed permutation for the forward quarter
turn. It sends the coefficient at $(-y,-x,j)$ to $(x,y,j)$ by
swapping horizontal components, reversing their signs and multiplying
all components by $(-1)^x$. This action and $A_0$ are covariant
under the quarter-period shift by the planar symmetries. Interpolate
each entry trigonometrically with degree 24, splitting the Nyquist
mode equally. The extension of $C$ outside the core is zero.

\subsection*{Checks between nodes and beyond the cutoff}
Let subscripts $c,e$ denote core and exterior, and $b$ the part of
the exterior through the auxiliary cutoff. On the core define
\[
 B=-D_c^{-1/2}(\Omega_* C'+MA_{cc}+A_{cc}^*M)D_c^{-1/2}.
\]
For the following nodal bounds use 256 equidistant angles and symmetry.
The symbol $\Delta_2$ denotes the unscaled centered second difference.
The assertions include rounding allowances.
\begin{center}
\small
\begin{tabular}{@{}ll@{}}
\toprule
Test & Bound at the nodes\\ \midrule
$B$, $C$ &$B\ge .1999I,\quad C\ge-.0021I$\\
$C D_c C$ &$C D_c C\le 900(M+10^{-6}I)$\\
$\|C\|_F,\ \|\Omega_* C'\|_F$ &$<194.1,\ <420.1$\\
$\|\Delta_2 B\|_F,\ \|\Delta_2 C\|_F,\ \|D_c^{1/2}\Delta_2 C\|_F$
 &$<.00181,\ <.491,\ <1.261$\\
$\|D_c^{-1/2} C A_{cb}D_b^{-1/2}\|_F$ &$<.0331$\\
Strip sum \eqref{eq:strip-launch}&$<.0191$\\
\bottomrule
\end{tabular}
\end{center}
For the last row put $W_h=\sum_n(|\Re\widehat\omega_0(h,n)|+
|\Im\widehat\omega_0(h,n)|)$. The sum is
\begin{equation}\label{eq:strip-launch}
 \sum_{|h|>5}W_h\left(\frac{1}{|h|}+\frac1{19}\right)
 \left\|D_c^{-1/2}C\,\mathbf1_{\{\sqrt{D_c}\ge19-|h|\}}\right\|_F .
\end{equation}
This bounds the corresponding operator from beyond the auxiliary
cutoff. Each shift of the full Fourier coefficients into the core must
land in the indicated strip. The transport and stretching factors after
input weighting are at most $W_h/|h|$ and $W_h/19$. The orthogonal
projection onto the symmetry space preserves the strip.

We give the interpolation estimates explicitly. For degree $d$ put
$b_d=(\pi d/256)^2$. The supremum norm is bounded by the maximum nodal
norm divided by $1-b_d/2$. Indeed the error of linear interpolation
is at most $l^2\sup\|f''\|/8$ for mesh $l=2\pi/256$, and Bernstein's
trigonometric inequality gives $\sup\|f''\|\le d^2\sup\|f\|$ by scalar
pairing. This also applies in a product space with the weighted sum of
the strip norms. A sharper bound for the linear interpolation error is
\[
 \frac{\max\|\Delta_2 f\|}{8(1-5b_d/6)} .
\]
To see this, apply linear interpolation to $f''$ and use the centered
difference error $l^2\sup\|f^{(4)}\|/12$ at each node. Bernstein
applied to $f''$ gives the claim. With degrees 54 for $B$ and 24 for
$C$, the errors for $B,C,D_c^{1/2}C$ are below $.00036,.067,.171$,
respectively. Thus $B\ge .199I$ and the first two bounds of
\eqref{eq:metric-size} hold. For the third, interpolate the gradient
linearly, use Jensen's inequality at the endpoints and add the error.
The result is at most
$30\sqrt{p(v)^2+.067001\|v\|_2^2}+.171\|v\|_2<32p(v)$.

For the full weighted negative symmetric form, the $C$ contribution
to the off-diagonal block is at most
$.0331/(1-b_{54}/2)+.0191/(1-b_{24}/2)<.063$.
For $A+A^*$ only twice the strain enters the off-diagonal block. Its
norm from the core strip $\sqrt D>7$ after weighting is at most
$2(3.859)/(7\cdot14)$. From $\sqrt D\le7$ the shifts have $|h|>7$,
giving at most $.45/14$ since $\sum_{|h|>7}W_h<.45$.
Combining by squares gives less than $.0851$. The exterior diagonal
is bounded below by $.5-2(3.859)/196>.46$. As
$(.199-.13)(.46-.13)>.149^2$, the full form exceeds $.13 I$.
This is stronger than \eqref{eq:metric-coerc} in these three blocks.
For $j=3$, take $96\%$ of \eqref{eq:k3-comp} and bound the remaining
strain in modulus by $0.04(3.859)$. For $j\ge4$ use
$.24j^2-3.859>-.10$. This proves \eqref{eq:metric-coerc}.

\subsection*{Arithmetic of the nodal checks}
The assumptions are those of Appendix~\ref{app:transverse}.
The verification program \texttt{connect/certify.py} encloses the
768th roots of unity using $1/768=1/3-85/256$, integer square roots
and half angles with denominator $2^{256}$. It verifies root component
errors below $2\cdot10^{-16}$ and errors below $3\cdot10^{-15}$ for
the real cardinal weights and their first derivatives. Each of the
48 candidate matrices has Frobenius norm below 194. The sums with
these weights cost below $2\cdot10^{-10}$ in $C$ and $4\cdot10^{-9}$
in $\Omega_* C'$, using $\gamma_{64}$ for products and summation.

The quantity $\max_h W_h$ is less than $1.5$. The matrix entry formula
has at most four terms, orbit ratio factor at most two and absolute
polarization product bounds from Cauchy--Schwarz. With column length
at most 19, the allowance
$32(19+1)1.5\gamma_{256}<10^{-10}$ per entry includes coefficient
summation, root errors, normalizations and the diagonal. The
$610\times1130$ dimensional bound gives Frobenius error below $10^{-7}$
on the rectangle. Its computed Frobenius norm is below 850. Therefore
$\gamma_{620}(194)(850)$ plus both operand errors propagated through
the product gives less than $2.1\cdot10^{-5}$ in $CA$. Assembly of $B$
costs below $5\cdot10^{-5}$, and the near rectangular norm allows
$10^{-4}$. The strip and norm sums use nonnegative terms with relative
pad $10^{-6}$ and absolute pad $10^{-5}$ for the strip test, including
the interpolation arithmetic. The strip width is rounded upward at
spacing $2^{-10}$. The three matrix lower bounds are verified by
Cholesky proposals with factor norms below 100 and residuals below
$10^{-7}$ before product rounding. The additional error is below
$10^{-7}$, including the $C D_c C/900$ assembly within the stated
allowances. The script \texttt{checks.py} checks the scalar budgets.

\subsection*{Nonlinear launch from the infinite past}
We prove Theorem~\ref{thm:launch}. The polynomial seed $q$ of
Appendix~\ref{app:transverse} has space-time norm between $.99999$
and $1.00001$ and $\|q-Jq\|_2<10^{-10}$, as checked by summing the
squares of the horizontal representatives and the vertical components
determined by divergence. Here $J$ conjugates the coefficients at
$(-m,-n)$ and reverses the last component. The check uses the same
$2^{-100}$ flooring and error bound as Section~\ref{sec:phases}.
In the remainder of this proof $q(t)$ denotes the real profile in
Section~\ref{sec:launch}. The projection $(1+J)/2$ is contractive.
The horizontal inversion character makes $J$ act as complex
conjugation of the spatial coefficients at fixed time, or conjugation
and $n\mapsto-n$ on the full Fourier array. For the unprojected
seed of Appendix~\ref{app:transverse} the $L^2_{\tau,x,y}$ norm of
its difference from its $J$-image is below $10^{-10}$. This follows
by summing coefficient squares in \texttt{connect/checks.py},
rounding the two horizontal components down in each real coordinate
to multiples of $2^{-100}$ and bounding the resulting norm error by
$49\cdot33\cdot2\cdot33\cdot2^{-100}$ using incompressibility.
The seed norm exceeds $.99999$, so $q_s$ is nonzero.
The reflected partners are orthogonal, including in the weighted
norms, and forming the real field with the $\sqrt2$ normalization
preserves the norms. In particular
\[
 \|q-q_0\|_W\le.000113,\quad
 \sup_t\|q-q_0\|_2<.00024,\quad
 \langle\|\nabla q\|_2^2\rangle_t^{1/2}<1.881.
\]
Here $\langle\cdot\rangle_t$ denotes the period average, and the
trace estimate in Appendix~\ref{app:planar} was used. For the base
error put $d(t)=\|U(\theta+t)-U_0(\Omega(\theta+t))\|_\infty$. Then
$\langle d^2\rangle_t\le10(5\cdot10^{-8})^2$ and the uniform
$H^1$ seminorm error is below $1.36\cdot10^{-7}$.

Set $\bar v=\langle |v|^2\rangle_z^{1/2}$ and $Q=\|\bar q\|_{L^4_{x,y}}$.
For a mean-zero field $v$, even with many vertical harmonics,
\[
 \|\bar v\|_{L^4_{x,y}}^2\le8\|v\|_2\|\nabla v\|_2.
\]
Indeed bound $\bar v^2$ along each coordinate circle by its mean plus
half its total variation. Multiply the two bounds, integrate and
apply Cauchy--Schwarz and Poincar\'e. The constant $1+2\pi$ suffices.
By the seed supremum estimate $\|\bar q_0\|_\infty\le\sqrt2(2.24)$.
The period-averaged fourth power for $\bar q_0$ is thus bounded by
$2(2.24)^2(1.00001)^2$, and the correction has $L^4$ norm in
$(t,x,y)$ below $.001$ by the inequality above applied to $q-q_0$.
Consequently $\langle Q^4\rangle_t<10.2$.

Start the true solution at a finite negative time with state
$U+a q$ and put $v=u-U-aq$, $p=p(v)$, $X=\|\nabla v\|_2$.
Since $q$ has a single vertical frequency, $\sup_z |q|\le\sqrt2\bar q$.
It follows that $\|q\otimes v\|_2\le4.1 Q\sqrt{pX}$ and
$\|q\otimes q\|_2\le\sqrt2 Q^2$. The correction $Cv$ has at most
$5\cdot29^2$ spatial frequencies. Hence $\|\nabla Cv\|_\infty\le
65\cdot32p$. The energy identity, with $M$ at the actual angular
phase, now gives
\begin{align*}
 pp' \le{}& .10002p^2-.01X^2 +1.04d p(X+64p)\\
 &+4.1aQ\sqrt{pX}(X+64p)+\sqrt2\,a^2 Q^2(X+32p)+2260p^3 .
\end{align*}
The difference in angular speeds costs at most
$320(5\cdot10^{-8})p^2/(2\cdot.93)$. All transport terms act on the
test field by integration by parts. Transport of $v$ by a solenoidal
field cancels against $v$ itself, leaving the stated factor $64$ for
the two cross terms tested against $Cv$. Self-advection contributes
only through that correction.

Young's inequality gives, with $y=p^2$,
\begin{align}
 \tfrac12 y'+.002X^2
 &\le (.10602+b(t)+g(t)+2260p)y+86000 a^4Q^4,\label{eq:launch-ineq}\\
 b(t)&=67d+271d^2,\qquad
 g(t)=4\cdot10^9(aQ)^4+8000(aQ)^{4/3}.\notag
\end{align}
Allocate $.001,.002,.001,.004$ of the $X^2$ coefficient to the
terms with $dX$, $X^{3/2}$, $X^{1/2}$ and $a^2Q^2X$, respectively,
and $.006p^2$ to $32\sqrt2\,a^2Q^2p$.
On the bootstrap interval $p\le 10^4 a^2$, one has
$\langle b\rangle_t<.000012$, $\int_{-\infty}^0g<.056$ and
$\int 2260p<.019$ over the interval. For these estimates use
$\lambda>.05964$ and, for a nonnegative periodic $f$ and $\sigma>0$,
\[
 \int_{-\infty}^t e^{-\sigma(t-s)}f(s)\,ds
 \le \frac{4.32\,\langle f\rangle_t}{1-e^{-4.31\sigma}}.
\]
Including a fractional period of $b$, the integrating factor from $s$
to $t$ is at most $1.18\exp(2\cdot.10605(t-s))$. The initial error
vanishes, so
\[
 \frac{y(t)}{a(t)^4}\le
 \frac{1.18\cdot172000\cdot10.2\cdot4.32}
 {1-\exp[-4.31(4\cdot.05964-2\cdot.10605)]}<9300^2 .
\]
This improves the bootstrap. Integrating \eqref{eq:launch-ineq}
over the same interval through $t$ gives
$\int X^2\le3\cdot10^{10}a(t)^4$.

For strong continuation choose the starting times a whole number of
periods apart with $\|\nabla q\|_2\le2$ there, possible by the mean
bound. Put $w=u-U$, $H=\|\nabla w\|_2$, $L=\|\Delta w\|_2$.
The Fourier inequality $\|w\|_\infty\le6L$ follows by counting
$24n^2+2$ points on the cubic shell of radius $n$ and subtracting
the excess of the shell estimate on $n=1$ (the exact sum there is
$6+12/4+8/9$). Thus, while $H\le.01$, testing by $-\Delta w$ gives
\[
 \tfrac12(H^2)'+.18L^2\le(10+d)HL .
\]
Indeed $U_0$ and its gradient cost $4.279+5.555$, and the two terms
absorbed on the left cost at most $(6H+6\cdot1.36\cdot10^{-7})L^2$.
On any preceding interval of length $.001$,
$\int H^2\le2(4.32\cdot1.881^2 a(t)^2+3\cdot10^{10}a(t)^4)
<40a(t)^2$. Some point in this interval therefore has $H\le200a(t)$.
Use the initial point if the available interval is shorter. Growth
of $H$ to $t$ is at most $\exp(\int(10+d)^2/.72)<e^{.28}$, giving
$H(t)\le300a(t)<.01$. This closes continuation by the local strong
theory in $H^1$.

Let the starting times tend to $-\infty$. The uniform $H^1$ bound
and local parabolic smoothing give compactness on each fixed compact
time interval, discarding a unit interval from each initial time.
For instance the uniform local $H^1$ existence interval gives
uniform higher Sobolev bounds away from its left endpoint, and the
equation then bounds the time derivatives. A diagonal limit is smooth,
retains the estimates and is asymptotic to $U$. The uniform trace error
of the seed and the planar enclosure give the last ball stated in
Theorem~\ref{thm:launch}.

\subsection*{Proof of Corollary~\ref{cor:line}}
First, $\|\nabla q(t)\|_2\le200$ at every phase. Indeed the
enstrophy estimate above applies to the linear profile, dropping
the favorable $-\lambda q$ term. On the preceding $.001$ units
some point has norm at most $1.881\sqrt{4.32/.001}$, and the
growth factor is at most $e^{.28}$. Thus the continuation argument
applies to starts at arbitrary $-L$, including its short initial
interval. Put $v=u-U-aq$, $v_L=u_L-U-aq$, $Z=u_L-u$,
$P=p(Z)$ and $X_Z=\|\nabla Z\|_2$. The preceding proof gives
$p(v),p(v_L)\le10^4a^2$, $\|\nabla v\|_2\le500a$ and
$\int_{-\infty}^0\|\nabla v\|_2^2\le3\cdot10^{10}\varepsilon^4$.

For mean-zero $Z$,
$\|Z\|_4^2\le12P^{1/2}X_Z^{3/2}$. Indeed Hausdorff--Young and
H\"older give the upper bound
\[
 (r^2\|Z\|_2^2+X_Z^2)
 \left(\sum_{k\ne0}(r^2+|k|^2)^{-2}\right)^{1/2}.
\]
The sum is bounded by $26\sum_{n\ge1}(r^2+n^2)^{-1}
\le13\pi/r$ using cubic shells. Take
$r=X_Z/(\sqrt3\|Z\|_2)$ for $Z\ne0$ and use $\|Z\|_2\le1.04P$.

Test the difference equation by $MZ$. The terms involving the base
and $aq$ are as in \eqref{eq:launch-ineq}, with no forcing loss.
The two extra advections are $(Z\cdot\nabla)v$ and
$(v_L\cdot\nabla)Z$. Against $Z$ their total costs at most
$12\|\nabla v\|_2 P^{1/2}X_Z^{3/2}$, and against $CZ$ their cost
is at most $2260(p(v)+p(v_L))P^2$ by integration by parts.
Spending $.004X_Z^2$ on the first term gives
\[
 PP'\le \big(.10002+b(t)+g(t)+4520\cdot10^4 a^2
         +3.5\cdot10^{10}\|\nabla v\|_2^4\big)P^2 .
\]
The integral of the coefficient from $-L$ to zero is at most
$.10004 L+.096$. Here the fourth-power integral uses the product of
the squared supremum and the squared integral norm above.
Since $P(-L)\le9300a(-L)^2$, $2\lambda-.10004>.01924$
and $1.04\cdot9300e^{.096}<11000$, this proves \eqref{eq:line}.

For any second solution with $O_{L^2}(a^2)$ remainder, replace
$v_L$ in the same comparison by that remainder. The coefficient
$4520\cdot10^4$ may increase but its contribution stays integrable
at $-\infty$. At any fixed sufficiently early time the difference
therefore vanishes by taking $L\to\infty$. Strong uniqueness extends
the equality to the common interval. In particular this applies to
the reflected branch of Corollary~\ref{cor:graph}.

\section{Enclosure of the finite transition}\label{app:leg}

\subsubsection*{Definition of the approximate solution.}
To generate the coefficients we embedded the $32^3$ field $v_0$ in
Table~\ref{tab:direct} into a $64^3$ grid, evolved for $1.05538$ and
applied $Q^{-1}$. On the next interval of length $h=10529/10000$
we fitted a degree-23 Chebyshev polynomial to the 129 states from
128 steps. The following definition uses only the rounded output.
Let $b_{j,k}$ be the integer triples in \texttt{bridge/leg64.npz},
with $|k_1|,|k_2|\le21$, $0\le k_3\le12$, $0\le j\le23$. Extend to
negative $k_3$ by reversing the third component. Let $\sigma_l=i$
for even $l$ and $1$ for odd $l$. The field is
\[
 A(t,x)=\sum_{j,k} a_{j,k} T_j(2t/h-1)e^{ik\cdot x},\qquad
 a_{j,k}=2^{-48}\sigma_{k_3}\mathbb P_k b_{j,k},
\]
where $T_j(\cos\phi)=\cos(j\phi)$ and $\mathbb P_0=0$. The reflection
and reality identities are checked on the integers. The input array
and this exact projection specify $A$ regardless of the preceding fit.

\subsubsection*{The finite checks.}
Define $R=A_t-\tfrac14\Delta A-\mathbb P(A\times\operatorname{curl}A)-f$.
The programs \texttt{audit.py} and \texttt{radial.cpp} verify
\begin{align}
 \|R\|_{L^2(0,h;L^2)}&<2\cdot10^{-7},&
 \|A\|_\infty&<4.5,\label{eq:legdata}\\
 \|\nabla A\|_{\infty,F}&<7,&
 \|\operatorname{sym}\nabla A\|_{\infty,\mathrm{op}}&<5.25.
 \nonumber
\end{align}
Here $F$ denotes the pointwise Frobenius norm and the spatial measure
is normalized. For reproducibility we detail both the quadrature and
arithmetic margins. Set $2t/h-1=\cos\phi$. The arithmetic mean over
128 equally spaced angles integrates $\|R\|_2^2$ exactly with respect
to normalized $d\phi$, since its degree is at most 92. There are 65
distinct time arguments. The measured root mean square was below
$9.1\cdot10^{-8}$. Add $10^{-8}$ in this norm for rounding and multiply
by $\sqrt{\pi h/2}$ to pass to ordinary time, using $|\sin\phi|\le1$.
For each angle the spatial products use a $128\times128\times64$
transform. All modes of the product have componentwise magnitudes at
most $(42,42,24)$, so its complete Fourier support is recovered.

The maxima of speed, gradient and symmetric gradient on the grids
are below $4.04,5.38,5.06$, respectively, the last two in Frobenius
norm. The derivative grids have sizes $64,64,32$. Let
$D_{j,k}=|k_1|+|k_2|+2|k_3|+j/2$. The sums
\[
 \frac12(\pi/64)^2\sum_{j,k}D_{j,k}^2|k|^b|a_{j,k}|
\]
are below $.41$ for $b=0$ and $1.29$ for $b=1$. They bound the
respective interpolation errors by Taylor expansion of a norming
functional at a maximum. For the trace-free symmetric gradient,
the operator norm is at most $\sqrt{2/3}$ times the Frobenius norm.
This proves the three pointwise comparisons.

\subsubsection*{Rounding.}
We use binary64 arithmetic under the assumptions of
Appendix~\ref{app:planar}. The integers
$|k|^2 b_{j,k}-k(k\cdot b_{j,k})$ fit in the exact binary64 integer
range, with the intermediate products computed in signed 64-bit
arithmetic. Only division by $|k|^2$ rounds. The sums of
$|a_{j,k}|$ with weights $1,|k|,|k|^2,j^2$ are below $17,33,90,21$,
respectively. These positive sums and the interpolation tests have
relative padding $10^{-4}$, exceeding $\gamma_{10^7}$ with
$\gamma_s=s/(2^{53}-s)$. The cosine table uses integer square roots
and half-angle identities at denominator $2^{256}$. Its component
errors are below $2^{-53}$. For the derivative table use
\[
 T_j'(\cos\phi)=j\sum_{l=1-j,\,3-j,\ldots,j-1}\cos(l\phi)
 \quad(j\ge1).
\]
After multiplication by $2/h$ the tabulated derivative error is
below $(1+j^2)2^{-51}$. Thus the 24-term sums, including projection
and gradient factors, have summed errors bounded by
$\gamma_{256}$ times the corresponding coefficient majorants.

Each unnormalized radix-two butterfly has operator error at most
$20\cdot2^{-53}$ times the exact operator norm, by bounding the
four products and sums in the complex multiplication and the final
additions. The same factor bounds the absolute error relative to the
sum of input moduli at a single output. Through at most 20 stages
the relative allowance is $\gamma_{512}$. This applies to the
normalized $L^2$ transform by unitarity and to nodal values by
disjoint input supports within each stage. The resulting nodal
velocity and curl errors are below $3\cdot10^{-12}$ and
$4\cdot10^{-12}$. With the coefficient sums above, the pointwise
cross product error is below $2\cdot10^{-10}$, using
$34(3\cdot10^{-12})+17(4\cdot10^{-12})+18\cdot34\gamma_{64}$.
The return transform contributes less than $10^{-10}$ in $L^2$
and the linear terms and final projection less than $10^{-10}$,
using $\gamma_{256}(18\cdot34+90+42+2)$ for the latter.
The squared-norm summation has relative error below $10^{-9}$.
These budgets fit inside the $10^{-8}$ allowance in the norm,
including negligible underflow.

\subsubsection*{Continuation.}
For $w=u-A$, write $e=\|w\|_2$, $X=\|\nabla w\|_2$ and
$Z=\|\Delta w\|_2$. The energy inequality and \eqref{eq:legdata}
give, up to the strong existence time,
\[
 e(t)\le e^{5.25t}e(0)+
 \sqrt{\frac{e^{10.5t}-1}{10.5}}\|R\|_{L^2(0,h;L^2)}
 <5\cdot10^{-5}.
\]
Indeed $e(0)\le X(0)\le10^{-7}$ and the two factors are below
$253$ and $79$. Cubical shells give
$\sum_{k\ne0}|k|^{-4}\le24\zeta(2)+2\zeta(4)<49$, hence
$\|w\|_\infty\le7Z$. Testing against $-\Delta w$ yields
\[
 \tfrac12(X^2)'\le -\tfrac14 Z^2+
 (4.5X+7e+7XZ+\|R\|_2)Z .
\]
While $X\le.01$, use $X^2\le e Z$ and
$4.5\sqrt{e Z}\le.10 Z+4.5^2e/.40$. Consequently
\[
 \tfrac12(X^2)'\le-.08Z^2+(58e+\|R\|_2)Z
 \le (58e+\|R\|_2)^2/.32 .
\]
Integration gives $\sup X<.008$ by the preceding bounds, closing the
bootstrap. Local strong well-posedness and continuation with bounded
$H^1$ norm now give existence and uniqueness up to $h$.

\subsubsection*{Endpoint distances.}
For an endpoint $a=A(0)$ or $A(h)$ and either reference polynomial
$B(\tau)$, set $c_l(\tau)=\langle a_l,B_l(\tau)\rangle_{x,y}$ in
vertical Fourier mode $l$. At fixed phase the squared distance
minimized over one vertical translation is bounded below by
\[
 \|a\|_2^2+\|B(\tau)\|_2^2-
 2\Re c_0(\tau)-4\sum_{l>0}|c_l(\tau)| .
\]
The choice of zero translation gives an upper bound. For the planar
center these agree. The code \texttt{endpoint.py} evaluates both on
$65536$ angular phases by forming temporal Fourier correlations.
The minima of the square roots of the lower and upper expressions
agree to the shown precision, $.286107$ and $.299738$ for the
planar center at the two endpoints and $.103438$ and $.090514$
for $Y_0$. The speed in angular phase is below $3$ for each polynomial
by summation of absolute harmonic norms with weight $|n|$.
Thus reducing the lower distance bound by $.000145$ covers all phases.

For clarity, the sum of unweighted harmonic norms is below $10$ for
either reference, and the sum of the spatial norms of the Chebyshev coefficients of $A$ is below $4$.
The error allowed per squared distance is $10^{-6}$. Each inner
product at fixed vertical harmonic has length at most $3\cdot63^2$.
The longer endpoint squared norm uses at most $3\cdot43^2\cdot13$
terms. Each remaining summation has length at most 127. With the
same root bounds as above, an allowance $\gamma_{4\cdot10^6}$ on
absolute product sums covers the arithmetic, including initial
projections and complex moduli. Cauchy--Schwarz first in space, then
summation over time harmonics, bounds the resulting squared-distance
error by $\gamma_{4\cdot10^6}(10+4)^2<10^{-6}$.
For the projections one may apply the error bound first to the
unprojected coefficients, whose norms are included in this allowance.
For the planar orbit add $10^{-6}$ in distance for the enclosure
from Appendix~\ref{app:planar}. Adding the solution error proves
the intervals in Theorem~\ref{thm:leg}.

\section{An enclosed high-order launch from the planar cycle}
\label{app:highlaunch}

For forward verification we need one point on an unstable trajectory
much more accurately than in Theorem~\ref{thm:launch}. We use
a degree-six polynomial in the growing amplitude and correct its
constant and linear coefficients before estimating its defect.

\begin{theorem}[Enclosed departure]\label{thm:highlaunch}
Let $L$ be the real Leray projection of the velocity stored in
\texttt{series/launch.npz}, extended from nonnegative vertical indices
by the reflection in Section~\ref{sec:launch}. There is a smooth
solution in $\mathcal H$ for $t\le0$ satisfying
\[
 \|u(0)-L\|_2<3\cdot10^{-12},\qquad
 \|\nabla(u(0)-L)\|_2<4\cdot10^{-9}.
\]
As $t\to-\infty$ it is on the family of Corollary~\ref{cor:graph},
with
\[
 u(t)=U(t)+a(t)Q_e(\Omega t)+O_{H^1}(a(t)^2),
 \qquad a(t)=10^{-3}e^{\lambda t}.
\]
Here $Q_e$ is a nonzero real Floquet profile of vertical frequency
one, with equal amplitudes and opposite signs in the two
reflection sectors as specified below.
\end{theorem}

\subsection*{Finite data and checks}

Use $\varepsilon=10^{-3}$ and write $A=\sum_{j=0}^6 a^jV_j(\tau)$.
Here $\tau$ is angular time. For $j=0$, use the stream function
$\psi$ in \texttt{stream.npz} and velocity multiplier $i(y,-x,0)$
at horizontal frequency $(x,y)$. The angular speed $\omega_c$ and
both parts of each coefficient of $\psi$ are stored as
$2^{-36}{\rm hi}+2^{-94}{\rm lo}$. For $j\ge1$ take the Leray
projection of the binary components returned by
\texttt{unpack.py} and \texttt{quantize.py} in \texttt{series}.
The horizontal degrees are $(42,31,31,25,20,16,11)$ and the angular
degrees are $(44,31,31,26,20,16,11)$. Only vertical harmonics
$-j,-j+2,\ldots,j$ occur. These are real, mean-zero fields in
$\mathcal H$ with $x+y+n$ even at temporal frequency $n$. They
satisfy $GV_j=(-1)^j V_j$ for the operator of
Appendix~\ref{app:transverse}. These identities are checked before
projection by signed permutations. Write $\lambda_c$ for the stored
binary rate, with $|\lambda_c-z_0|<10^{-9}$.

Define
\[
 R_j^{\rm fld}=(\omega_c\partial_\tau+j\lambda_c-\Delta/4)V_j
 -\Pi\!\!\sum_{i+l=j} V_i\times\operatorname{curl}V_l
 -\mathbf 1_{j=0}\Pi f,\qquad 0\le j\le6.
\]
The table bounds $|V_j|$ and $|\nabla V_j|,|\operatorname{curl}V_j|$
uniformly by $v_j,C_j$, and the space-time $L^2$ norms of $V_j$ and
$\partial_\tau V_j$ by $B_j,D_j$. The last two columns bound
$R_j^{\rm fld}$ in $L^2_\tau\dot H^{-1}$ and $L^2_\tau L^2$,
respectively. All means are normalized.
\begin{center}
\small
\begin{tabular}{@{}rrrrrrr@{}}
\toprule
$j$ & $v_j$ & $C_j$ & $B_j$ & $D_j$ & $R_j$ & $T_j$\\ \midrule
0 &12&19&3&2&$1.7\cdot10^{-17}$&$1.7\cdot10^{-17}$\\
1 &3.51&41&1.001&1.1&$9\cdot10^{-14}$&$2\cdot10^{-12}$\\
2 &40&106&5.5&5.8&$4\cdot10^{-12}$&$10^{-10}$\\
3 &82&283&4&7.2&$4\cdot10^{-8}$&$10^{-6}$\\
4 &165&625&13&17&$2\cdot10^{-5}$&$.0005$\\
5 &420&1707&13&40&$.003$&$.05$\\
6 &818&3670&37&84&$.5$&$5$\\
\bottomrule
\end{tabular}
\end{center}
The first four columns follow from sums of lengths of Fourier
coefficients, with weights $1,|k|$, and Parseval with weights $1,|n|$,
before projection, with one exception. For $V_1$ the coefficient at
vertical index one has real horizontal part and purely imaginary
vertical part in horizontal physical coordinates. Each part has
length below $1.717$ at the $128^3$ nodes in $(x,y,\tau)$. Thus the
full field at these nodes is bounded by $2(1.717)$ for every $z$.
Linear interpolation successively in the three variables adds at most
$199\pi^2/(2\cdot128^2)$ by the absolute coefficient sum weighted by
$k_x^2+k_y^2+n^2$.

\subsubsection*{The constant term.}
For the first row the scalar vorticity residual is computed with
integer arithmetic. With $s=x^2+y^2$, its coefficients are
\[
 (in\omega_c+s/4)s\psi+(x\psi)*(ys\psi)-(y\psi)*(xs\psi)
 +xy\,\mathbf 1_{\{|x|=|y|=1,\,n=0\}}.
\]
Here products with coordinate letters are multipliers and $*$ is
convolution. Multiply by $2^{188}$ and fold modulo 128 in each
coordinate. For each of fourteen primes $p<2^{30}$,
\texttt{modular.py} verifies primality and a primitive 128th root
$r$ by trial division and $r^{64}=-1\bmod p$. Substitute $r^{32}$
for $i$ and evaluate the expression at all grid points by radix-two
transforms over the finite field. The average of the squares is the
folded squared norm modulo $p$, by reality and character orthogonality.
The modular products in \texttt{modular.cpp} use Montgomery arithmetic
with radix $2^{32}$, so $p^2+2^{32}p<2^{64}$ prevents overflow.
The product of the primes exceeds $2^{416}$, while the integer to
reconstruct is below $[2^{188}(2^{13}+4+2\cdot64^2)]^2<2^{416}$
by the linear and vorticity coefficient sums checked in
\texttt{exact.py}. Reconstruction gives an unscaled norm below
$1.63\cdot10^{-17}$. For shells indexed by $\max(|x|,|y|,|n|)$,
the sum of products of vorticity mass and differentiated vorticity
mass over pairs with indices summing to at least 64 is below
$10^{-21}$. These bound velocity and vorticity derivative masses
as well. Removing such pairs changes each of the folded and unfolded
norms by at most this amount. The remaining frequencies do not fold.
The velocity residual is bounded by the vorticity residual by
incompressibility and zero mean.

\subsubsection*{Positive orders.}
The routine \texttt{audit.cpp} evaluates the angular series at each
of the first 32 of 128 nodes and computes horizontal convolutions
on the $128^2$ grid. The quarter symmetry supplies the other phases.
At fixed vertical harmonic the horizontal components of velocity
are real in physical space and its last component is imaginary.
Curl has the opposite pattern. Thus one complex array per component
stores their sum. Negative vertical indices follow by reflection.
For each output index sum all ordered pairs of vertical indices
and orders. The first two components of the cross product are packed
as real and imaginary parts for the return transform. Separate them
by conjugate reflection, subtract from the unprojected linear term,
then apply the Leray projection. The constant spatial mode is dropped.
Take Parseval sums, counting positive vertical indices twice.
For the same shell index as above the sum over $i+l=j$ of products
of velocity mass in $i$ and $|k|$-weighted mass in $l$, restricted
to shell indices summing to at least 64, is below $10^{-20}$
for each $j$. Removing these terms before applying quadrature and
before estimating the true norm costs at most $2\cdot10^{-20}$
in total. The remaining angular and horizontal quadratures are exact.

\subsubsection*{Roundoff for positive orders.}
Use round-to-nearest with unit roundoff $u_r\le2^{-64}$ for the
transforms and residual arithmetic, without reassociation. A pad
$10^{-90}$ suffices for underflow. Integer half angles in
\texttt{audit.py} check root components within $2u_r$.
For each spatial index sum the lengths of the unprojected temporal
coefficients with weights $1,|k|,|k|^2/4+1.47|n|+.06j$.
The respective spatial $\ell^2$ norms $A_j',G_j',H_j'$ have bounds
\[
\begin{array}{c|rrrrrrr}
 j&0&1&2&3&4&5&6\\ \hline
 A_j'&3.2&1.61&8&7&16&29&55\\
 G_j'&4&3.3&11&18&38&91&188\\
 H_j'&5&5.3&20&39&90&234&512
\end{array}
\]
The direct angular sum costs at most $110u_r$ times the corresponding
absolute sum (at most 89 terms, including the two-part input conversion,
root and complex product errors). A projection and curl add at most
$16u_r$ and $10u_r$ times the appropriate sums by Cauchy--Schwarz
in the three components. Thus one may use
$160u_r(A_j'+G_j')$ for the packed input and $140u_r H_j'$ for
the linear part. A complex butterfly $a\pm wb$ incurs error at most
$9u_r(|a|+|b|)$ per output by the four real products, root error
and additions. The layer error relative to its operator norm is at
most $14u_r$, so the 14 layers cost at most $200u_r$ in normalized
$\ell^2$.

For orders 0 and 1 the nodewise spatial root mean squares of the
velocity and curl at fixed nonnegative vertical index are bounded by
$(2.64,3.42)$ and $(.73,1.37)$, respectively. Thus the packed norms
are below $4.4,1.6$. These bounds can first be enlarged by the
preceding input and transform errors using $A_j'+G_j'$, then used
to sharpen the transform errors. The total errors at physical nodes
in root mean square are at most $2200u_r,1150u_r$, respectively,
and pointwise at most 128 times as large. At the same nodes velocity
and curl lengths are bounded by $(4.03,6.60)$ and $(2.44,4.28)$.
For order 1 the product error per positive vertical harmonic is below
\[
 [(4.03+6.60)1150+(2.44+4.28)2200+1000]u_r
 <29000u_r .
\]
The last allowance covers products of errors and scalar roundoff.
The return transform costs below $2100u_r$ by
$200(4.03\cdot1.37+6.60\cdot.73)$, and separation, linear terms
and projection cost below $5000u_r$. Including both signs the result
is below $10^{-14}$.

For clarity a coarser rule suffices for later orders. Per ordered
pair use
\[
 \sqrt2 u_r\big(v_i' E_l+c_l' E_i+300 v_i' c_l'+200 H_j'\big)
\]
where $v_i',c_i'$ bound the nodal lengths for one vertical index
and $E_i u_r$ bounds the packed root mean square error.
Here $300$ covers the return transform, at most 16 additions per
fixed output index for either component, products, separation,
projection and second-order errors. The number of ordered pairs
including all nonnegative output harmonics is at most 84.
At order 2 there are two pairs of each type $(0,2),(2,0)$
and three of type $(1,1)$. Use the bounds above and
$(v_2',c_2',E_2)=(41,107,7000)$, giving less than $10^{-12}$.
For orders 3 through 6, even the common bounds $(818,3670,90000)$
give less than $10^{-8}$. The checks in \texttt{inspect\_inputs.py}
include these absolute allowances and a relative pad $10^{-5}$
for norm and tail sums (fewer than $10^7$ nonnegative summands
even in binary64). The same pad covers the conversion of the two-part
stream function to extended precision in these checks.

\subsection*{Correction in the first two orders}

Write $w$ for the vorticity of the exact planar orbit in angular
coordinates. The integer checks in \texttt{exact.py} give
$\|(s\psi-w_*,\omega_c-\Omega_*)\|_{W\times\mathbb R}<10^{-9}$
even using the larger squared Fourier weight $s+n^2$. The phase
residual is below $10^{-19}$. Applying the fixed border inverse
of Appendix~\ref{app:planar} to the difference equation gives
\[
 \Delta_0:=\|(w-s\psi,\Omega-\omega_c)\|_{W\times\mathbb R}
 \le128\big[1.7\cdot10^{-17}+7(5\cdot10^{-8}+10^{-9})\Delta_0\big].
\]
The residual allowance here includes the phase by the sharper
$1.63\cdot10^{-17}+2\cdot10^{-21}$ estimate. Hence
$\Delta_0<h:=3\cdot10^{-15}$.

Let $r=(1-H_x)(V_1)_{k_z=1}$ and denote the sector seed in
Appendix~\ref{app:transverse} by $q$. Since $G$ interchanges the
two $H_x$ sectors and $G^2=1$ on these profiles, the positive
vertical coefficient of $V_1$ is $(r-Gr)/2$. The map from $r$ to
the resulting real field preserves all the Hilbert norms in the
table and the $W$ norm, by orthogonality, including the matching
negative harmonic. Here $Jr=r$. The same identities apply to the
linear residual. In particular on the exact base
\[
 \|F(\lambda_c)r\|_Y
 \le R_1+(2v_1+D_1)h .
\]
Indeed the two advection terms are divergences, and the derivative
error uses $|\Omega-\omega_c|D_1$.

The comparison in \texttt{delta.py}, using both horizontal components
in the canonical quadrant and recovering the last by divergence,
gives $\|r-q\|_2<10^{-6}$. Thus the scalar $\kappa$ for which
$r-\kappa q_*$ is orthogonal to $q$ has $|\kappa-1|<2\cdot10^{-6}$.
Use the border with operator $F(\lambda_c)$, column $q_*$ and row
given by $q$. Its inverse norm is bounded by
\[
 \frac{56}{1-56(18\cdot5\cdot10^{-8}+10^{-9}+.000113)}<57 .
\]
Apply it to $(F(\lambda_c)r,0)$ to obtain
$(r-\kappa q_*,\kappa(\lambda_c-\lambda))$. Set
$r_e=(1+J)(\kappa q_*)/2$, and let $Q_e$ have coefficient
$(r_e-Gr_e)/2$ at $k_z=1$, completed by reflection.
Since $\lambda$ is real this is a Floquet profile. We have proved
\[
 \|Q_e-V_1\|_W<q_b,\qquad
 |\lambda-\lambda_c|<q_b,\qquad q_b=7\cdot10^{-12}.
\]
In particular $Q_e\ne0$ by the distance to $q$ and the near
$J$-invariance in Appendix~\ref{app:launch}.

\subsection*{Control from the infinite past}

The metric of Appendix~\ref{app:launch} respects vertical parity.
On even and odd harmonics, respectively, we will use
\[
 \|\nabla Cv\|_2\le K p(v),\qquad \|Mv\|_2\le S p(v),\qquad
 (K,S)=(18,7.1),\ (30,14).
\]
For vertical indices $0,1,2$, \texttt{sharper.py} repeats the nodal
Gram check with $c=17,28,5$ in place of 30, obtaining
$CDC\le c^2(M+10^{-5}I)$ and Frobenius bounds $48,194,1.36$
on $C$. For the first check the previous assembly allowance
$10^{-7}$ can be scaled by $900/25$. With the interpolation errors
of Appendix~\ref{app:launch} the gradient constants are bounded
by $1.036c+.18$. The second check bounds $S$ by the square root
of the upper spectral bound on $M$. On higher harmonics $M=I$.

Take the germ of Corollary~\ref{cor:graph} with tangent $Q_e$.
The reflection fixes this germ by uniqueness. Continue it from
sufficiently negative time and set
\[
 A^*=U(t)+a Q_e(\Omega t)+\sum_{j=2}^6 a^j V_j(\Omega t),
 \qquad v=u-A^*,\quad p=p(v),\quad X=\|\nabla v\|_2 .
\]
In particular $p=O(a^2)$ in the past. The equation defect of $A^*$
starts at order two. At each order $2\le m\le12$ split it into
a term bounded in $\dot H^{-1}$ by $r_m(t)$ and a term bounded in
$L^2$ by $s_m(t)$. We can take periodic, nonnegative functions
with root mean squares bounded by
\begin{align*}
 \rho_m={}&R_m+2v_m h+2v_{m-1}q_b+
 30\mathbf 1_{m=2}q_b^2+
 \mathbf 1_{m>6}\sum_{i+l=m}v_iB_l,\\
 \sigma_m={}&h D_m+m q_b B_m.
\end{align*}
All table entries outside $0,\ldots,6$ mean zero. This follows by
expanding the two corrected factors in the quadratic terms and
testing the divergence in $\dot H^{-1}$. In detail, for
$Q(t)=\|\overline{Q_e-V_1}\|_{L^4_{x,y}}$ with vertical root mean
square as in Appendix~\ref{app:launch}, the same interpolation
and trace estimates give $\langle Q^4\rangle_t\le267q_b^4$.
Thus the quadratic error at order two costs at most
$\sqrt{2\cdot267}\,q_b^2$. The speed discrepancies on $V_m$
give $\sigma_m$.

Put $\mathcal R=\sum_{m=2}^{12}a^m r_m$ and
$\beta=\sum_{m=2}^{12}a^m(K_m r_m+S_m s_m)$, where $K_m,S_m$
are chosen by the parity of $m$. Use $b,g$ of \eqref{eq:launch-ineq}
with the new $Q$ in $g$. Testing against $Mv$ gives
\begin{align*}
 pp'&\le\alpha p^2+\beta p+\mathcal R^2/.012,\\
 \alpha&=.10002+b+g+2260p+178a+1720a^2 .
\end{align*}
Indeed the $L^2$ part of the test against an $\dot H^{-1}$
defect costs $\mathcal R X$, and the remaining defect terms cost
$\beta p$. For the transport terms with $\sum_{j=1}^6 a^jV_j$,
the test against $v$ costs at most $1.04(3.56)a pX$ by cancellation.
Against $Cv$ their bound is $1.04(48v_1+60\cdot.041)a p^2$.
Here $V_1$ couples only opposite vertical parities, giving the factor
$2(18+30)p_{\rm even}p_{\rm odd}\le48p^2$, and
$\sum_{j=2}^6\varepsilon^{j-1}v_j<.041$.
Allocate $.001,.003,.002,.003$ of the $X^2$ coefficient to
the planar error, the $Q$ terms as in \eqref{eq:launch-ineq},
the polynomial and the defect. This leaves a nonnegative
gradient term which we drop.

While $p\le10^{-9}$ and $t\le0$,
\[
 \int_s^t\alpha\le .10004(t-s)+3.1 .
\]
Indeed $\langle b\rangle_t<.000012$, and the integrals of the
last two terms are bounded by
$178\varepsilon/.05964+1720\varepsilon^2/(2\cdot.05964)$.
For $g$ use the fourth moment bound and period summation as in
Appendix~\ref{app:launch}. For $\xi>0$ put
$S(\xi)=4.32/(1-e^{-4.31\xi})$ and $\xi_m=.05964m-.10004>0$.
Multiplying by the integrating factor and integrating from the
past gives
\[
 \frac{p(t)}{a(t)^2}\le e^{3.1}
 \sum_{m=2}^{12}\varepsilon^{m-2}
 \left[S(\xi_m)(K_m\rho_m+S_m\sigma_m)
       +\sqrt{S(2\xi_m)/.006}\,\rho_m\right]<2.5\cdot10^{-6}.
\]
To justify the two terms, after removing $\alpha$ compare with
the sum of the time integral of the transformed $\beta$ and the
square root of the integral of the transformed $\mathcal R^2/.006$.
Squaring and differentiating this sum gives a supersolution.
The initial term vanishes by $p=O(a^2)$ and $\xi_2>0$.
Apply the triangle inequality in weighted $L^2$ to the square
root and sum over periods. The script \texttt{checks.py} verifies
the scalar estimates with rational bounds, giving less than
$2.473\cdot10^{-6}$. This closes the bootstrap in $p$.

\subsection*{Strong continuation and rounding to the launch field}

For $w=u-A(a(t),\Omega t)$, the trace bound gives
\[
 e=\|w\|_2\le1.04p+2.04(h+a q_b)<d_*=2.7\cdot10^{-12}.
\]
On every preceding interval of length one, the spatial $L^2$ norm
$r_A(t)$ of the defect of $A$ at the exact speeds has time $L^2$
norm at most $3L_*$, where
\[
 L_*=\sum_{j=0}^6\varepsilon^j(T_j+hD_j+j q_b B_j)
      +\sum_{i+l>6}\varepsilon^{i+l}v_i C_l<4\cdot10^{-14}.
\]
The factor three covers an entire period in physical time.
Also $|A|<12.1$, $|\nabla A|<20$. Put
$\chi=\|\nabla w\|_2$ and $Z=\|\Delta w\|_2$. While $\chi\le.01$,
\begin{align*}
 \tfrac12(e^2)'+\chi^2/4&\le20e^2+r_A e,\\
 \tfrac12(\chi^2)'&\le-.18 Z^2+(12.1\chi+20e+r_A)Z
 \le-.08 Z^2+(387e+r_A)Z .
\end{align*}
Use $\|w\|_\infty\le6Z$ from Appendix~\ref{app:launch} and
$\chi^2\le e Z$. The first inequality gives a point in the preceding
unit interval with $\chi^2\le4(d_*^2/2+20d_*^2+3L_*d_*)$.
Integrating the second from that point adds at most
$(387d_*+3L_*)^2/.16$. Thus $\chi<3.5\cdot10^{-9}$.
This bootstrap starts in the remote past by the germ and the
planar vorticity trace bound. Local strong continuation reaches zero.

Finally \texttt{delta.py} checks
$\|A(\varepsilon,0)-L\|_2<5\cdot10^{-15}$ by summing the stored
angular coefficients, subtracting the launch array and projecting
the difference. Taking real parts can only decrease the norm.
The computed bound is below $4\cdot10^{-15}$.
The extra $10^{-15}$ covers the extended-precision sums
($150u_r$ times an absolute coefficient sum below 13),
the optional preliminary binary64 projection at order one
($30\cdot2^{-53}\varepsilon\cdot15$), and the norm reduction.
For the earlier comparison with the canonical seed the same operations
in binary64 cost below $10^{-10}$ in norm, using the axis and
divergence formula of Appendix~\ref{app:transverse}.
Every spatial frequency in the final comparison has length below 60,
so the gradient cost is at most $60(5\cdot10^{-15})$.
This proves Theorem~\ref{thm:highlaunch}. \hfill$\square$

\section{Computing a comparison path and matching its endpoints}
\label{app:road}
The path consists of 312 degree-30 Chebyshev polynomials on
unit intervals. Appendix~\ref{app:roadcheck} specifies the precise
Fourier representation, verifies the equation defect and bounds the
jumps. This appendix describes the construction and the separate
arithmetic comparisons at either end. We do not require a global
error estimate for the integration scheme.

\subsubsection*{Generating the candidate.}
For each retained frequency $k$ let $s=|k|^2$ and
$F(u)=f+\mathbb P(u\times\operatorname{curl}u)$. With step
$h=1/224$, the numerical update before enforcing solenoidality is
\[
 u_{k,i+1}=e^{-hs/4}u_{k,i}
             +\sum_{j=0}^{41} b_{s,j}F_k(u_{i-j}).
\]
The array \texttt{road/alt224.npy} contains the coefficients,
including the factor $h$. They approximate, for a temporal frequency
$\omega$ and $\theta=h\omega$, the response
\[
 \sum_{j=0}^{41} b_{s,j}e^{-ij\theta}
 \simeq h\frac{e^{i\theta}-e^{-hs/4}}{hs/4+i\theta}.
\]
The right side follows by integrating a harmonic source against
the heat semigroup over a step. To choose the coefficients we match
the first nine moments and use a linear program at selected values
of $s$ to limit oscillatory response, then interpolate the weights
and restore the moments. The starting field is obtained from
\texttt{series/launch.npz}. The values of $F$ at prior times are
initialized from the same expansion in the growing amplitude. A
$72^2\times30$ grid and symmetry reduction are used for speed at
the proposal stage only. This grid need not integrate quadratic
products exactly. At each integer interval we fit the 225 samples
by unweighted least squares, correct the fit once by the residual,
restore the symmetries, and round the coefficients to multiples
of $2^{-66}$. The error tests use the resulting polynomial and
independent quadrature with full product support.

\subsubsection*{The initial field.}
At a time endpoint the Chebyshev factors are $1$ or $(-1)^j$.
All path endpoint sums in \texttt{road/endpoints.py} use integers.
At time zero compare the unprojected coefficients to the stored launch
array, padding both by zero as needed and clearing the denominator
$2^{256}$. Apply the same orthogonal projections to both sides.
In particular the Leray projection and taking the real part of the
physical field cannot increase either norm. Direct sums of squares
give discrepancies below $4\cdot10^{-16}$ in spatial $L^2$ and
$3\cdot10^{-15}$ in $\dot H^1$. These are added to the uncertainty
of the exact backward-asymptotic solution at the launch.

\subsubsection*{The terminal field.}
At time 312 choose an angular phase $\tau_D$ by fitting the
comparison field to $Y_0$ in $L^2$. The fit only proposes the phase,
which is fixed for the following check by
\[
 e^{i\tau_D}=i^a\frac{2^{52}+ib}{2^{52}-ib},\qquad
 a=1,\qquad b=-420973951506436.
\]
No vertical translation is used. The sine and cosine of $n\tau_D$
for $0\le n\le31$ are rational. Round each down to a multiple of
$2^{-88}$ using integer division. The chart coefficient at each
spatial index is real, since the negative temporal harmonics pair
with the positive ones after dividing by $\sigma_c$ of
Appendix~\ref{app:roadcheck}. Each unprojected component of the
center coefficients has modulus below one, as checked by the script.
Hence the rounding error per component is at most $126\cdot2^{-88}$.
There are fewer than $600^2$ scalar components including reflected
modes, and $|k|<47$. The resulting error in either norm is below
$2\cdot10^{-20}$. Clearing denominators and summing the squared
discrepancies before Leray projection gives, for the terminal field
$A_D$,
\[
 \|A_D-Y_0(\tau_D)\|_2<7.6\cdot10^{-7},\qquad
 \|A_D-Y_0(\tau_D)\|_{\dot H^1}<1.35\cdot10^{-6}.
\]
Here the bounds include the rounding allowance. In both endpoint
checks integer square roots give upper bounds by rounding up on a
grid with at least 30 additional bits.

\subsubsection*{Metric coordinates at arrival.}
The check in \texttt{road/sinkscore.py} also compares the 28
real coordinates of the terminal metric. In its notation write
$\beta=\Phi(\tau_D)^*(A_D-Y_0(\tau_D))$. The Leray projection can
be omitted in the scalar products against solenoidal polarizations.
For an integer polarization $p$ of squared length $N$ in an orbit
of multiplicity $m$, the spatial coordinate before applying $\Phi^*$
is the dot product of $p$ with the real chart coefficient multiplied
by $(-1)^{\lfloor c/2\rfloor}\sqrt{m/N}$. The sign converts the
phase $\sigma_c$ to the convention $i(-i)^c$ of the terminal basis.
The script rounds the square root down on the same grid, whose
spacing we denote by $e=2^{-88}$. The exact multiplier is at most
two. Each rounded displacement component is below one and
$\|p\|_1\le675$, so the spatial coordinate error is at most
$675(2\cdot126+1)e$ and its computed modulus is at most 1350.
The 18 harmonics and constant of $\Phi$ have complex coefficients
of modulus less than 32. Their sum is bounded by 1200 and the
evaluation error per matrix entry by $36\cdot64e$. With fewer than
$10^4$ spatial coordinates, the resulting error in each $\beta_j$
is at most
\[
 10^4\big[1200\cdot675\cdot253 + 1350\cdot36\cdot64\big]e
 <10^{-14}.
\]
For the stored matrix $C$, all entries have modulus below 1200.
Form the quadratic expression with exact dyadics and enlarge the
square root by $1.1\cdot10^{-11}$, since
$\sqrt{28\cdot1200}\sqrt{28}\,10^{-14}<1.1\cdot10^{-11}$.
The resulting bounds are
\[
 \big(\|A_D-Y_0(\tau_D)\|_2^2+\beta^T C\beta\big)^{1/2}
 <7.9\cdot10^{-6},\qquad |\beta_0|<2.6\cdot10^{-7}.
\]
These checks refer to the polynomial center. The true cycle
enclosure and the positive-time propagation error enter separately
in the final comparison.

\section{A residual bound on a long piecewise polynomial path}\label{app:roadcheck}
We describe a calculation that does not rely on the order or stability
of the integrator that produced the numerical trajectory.
The files in \texttt{road/traces/} specify individual polynomial
segments. The verifier in \texttt{roadcheck/} treats each stored
binary coefficient as an exact dyadic rational. Write $a$ for one of
the velocity polynomials, with time $t$ measured from its left endpoint.
For $\xi=2t/h-1$ its coefficients are
\[
 \widehat a_k(t)=\sigma_c\mathbb P_k
       \sum_{j=0}^{J}T_j(\xi) v_{j,k},\qquad
 k=(p,q,c),\quad
 \sigma_c=\begin{cases}i& c\text{ even},\\1& c\text{ odd}.\end{cases}
\]
Here $h=1$, $J=30$, $|p|,|q|\le31$ and $|c|\le13$.
$T_j(\cos\phi)=\cos(j\phi)$ and $v_{j,k}$ is the real triple
at indices $(j,:,31+p,31+q,c)$ in the array \texttt{v} for $c\ge0$.
Set $v_{j,p,q,-c}=\operatorname{diag}(1,1,-1)v_{j,p,q,c}$.
The verifier checks this reflection at zero, the zero mean, and
\[
 v_{j,-p,-q,c}=(-1)^c\operatorname{diag}(-1,-1,1)v_{j,p,q,c}.
\]
These identities imply reality and give the common spatial symmetries.
The Leray projection in the definition is exact.

\subsubsection*{Space and time grids.}
Define $R=\partial_t a-\Delta a/4-f+\mathbb P\operatorname{div}(a\otimes a)$.
Throughout this appendix spatial measures are normalized.
At $N=2J+1$ Chebyshev nodes
$\phi_l=(l+1/2)\pi/N$, compute the full residual.
Its squared norm in either $X=L^2$ or $\dot H^{-1}$ has polynomial degree
at most $4J$ in $\xi$. Exact quadrature and $\sin\phi\le1$ give
\[
 \frac1h\int_0^h\|R(t)\|_X^2\,dt\le
 \frac{\pi}{2N}\sum_{l=0}^{N-1}\|R(h(1+\cos\phi_l)/2)\|_X^2 .
\]
The same bound is evaluated after projection onto $0<|k|^2\le20$.

The transform uses a $128^2\times64$ grid shifted by half a cell in $z$.
Since $a\otimes a$ has degrees at most $(62,62,26)$, there is no
aliasing. The two spatial symmetries reduce the vertical grid to
$z_l=(2l+1)\pi/64$ for $0\le l<16$. For each horizontal frequency,
write $u_c=(\mathbb P_k\sum_jT_j v_{j,k})$. The horizontal components
at these nodes are
$i u_{0,h}+2\sum_{c>0}\sigma_c u_{c,h}\cos(cz_l)$, and the vertical
component is $2i\sum_{c>0}\sigma_c u_{c,3}\sin(cz_l)$.
After the horizontal inverse Fourier transform the three real velocity
components are multiplied in pairs. Pack the six distinct products in
three complex transforms, with pairs
$(a_1^2,a_1a_2),(a_2^2,a_2a_3),(a_3^2,a_3a_1)$.
Recover each pair from opposite horizontal frequencies by conjugation,
including both real and imaginary parts. This splitting is isometric
with the two products given equal weight.

For a product with zero or two vertical factors, let $P_l$ denote the
horizontal coefficient on the reduced vertical grid. At even $c$ its
vertical coefficient is the mean of $\Re P_l\cos(cz_l)$, at odd $c$
it is $i$ times the mean of $\Im P_l\cos(cz_l)$. With one vertical
factor replace cosine by sine, and use $\Im P_l$ for even $c$ and
$-i\Re P_l$ for odd $c$. These formulae follow from parity and
orthogonality of the sampled functions. Apply $i k_j$ to the
corresponding tensor column and sum. The code groups the two horizontal
terms before transforming vertically and applies $\mathbb P_k$ once
to the complete residual. The linear part can use the unprojected
coefficients because this final projection commutes with time and
space derivatives. We count multiplicities two for nonzero vertical
frequencies represented by their positive member, and two for each
nonzero horizontal pair represented by $(p,q)$ with $p>0$ or
$p=0,q>0$.

\subsubsection*{Pointwise bounds.}
Velocity is sampled on the same grid. The full gradient and the strain
are sampled on a $64^3$ grid with the same vertical shift, at every fourth
time node and both extreme nodes. Define
\[
 L_m=\sum_{j,k}|k|^m|v_{j,k}|,\qquad
 D_m=\sum_{j,k} j^2|k|^m |v_{j,k}| .
\]
For velocity and gradient in the Euclidean and Frobenius norms,
respectively, the interpolation errors added to the nodal maxima are
\begin{equation}\label{eq:roadinterp}
 \frac{\pi^2}{2}\left(\frac{L_{m+2}}{64^2}+\frac{D_m}{b_m^2}\right),
 \qquad (m,b_m)=(0,2N),(1,N/2).
\end{equation}
Indeed in each spatial coordinate and in $\phi$, interpolate linearly
using positive weights. The one-dimensional bound is the squared
mesh size times the supremum of the second derivative divided by eight.
The tensor-product error is bounded by the sum of these errors, since
linear interpolation is contractive in the supremum norm. The ends
in $\phi$ are covered by even reflection. Summing the spatial
second-derivative multipliers gives $|k|^2$.

For the operator norm of $S=\operatorname{sym}\nabla a$ use half of
\eqref{eq:roadinterp} for $m=1$. Indeed, in a quadratic form along
a unit vector $b$, the coefficient has size at most
$|b\cdot k|\,|b\cdot\mathbb P_k v|\le |k||v|/2$.
At each node compute $F=\|S\|_F^2/2$ and check
$F<d^2$ and $dF+|\det S|<d^3$ with $d=3.875$.
For the exact real trace-free matrix the characteristic polynomial
is $t^3-Ft-\det S$, so the two tests put every eigenvalue strictly
between $-d$ and $d$.

\subsubsection*{Rounding.}
Use the arithmetic model of Appendix~\ref{app:transverse} and
$u=2^{-53}$. The spatial and temporal cosine tables have absolute
error at most $u$. This is checked against rational enclosures of $\pi$
from $16\arctan(1/5)-4\arctan(1/239)$ using 100 alternating terms,
and integer enclosures of 40 cosine terms after quadrant reduction.
The denominator for fixed point calculations is $2^{256}$. The
derivative of $T_j$ in comparison time is evaluated by summing
$(2j/h)\cos(l\phi)$ over $l=1-j,3-j,\ldots,j-1$. Checking against
the integer intervals before rounding gives absolute error at most
$2j^2u/h$. With $D=(-\Delta)^{1/2}$, put
$V_j=(\sum_k|v_{j,k}|^2)^{1/2}$ and
$W_j=(\sum_k|k|^4|v_{j,k}|^2)^{1/2}$. The verifier checks
\begin{align*}
 \sum V_j&<7,&
 \sum(j+4)V_j&<60,&
 \sum(j+4)(2j^2/h)V_j&<500,&
 \sum(j+5)W_j&<200 .
\end{align*}
For $L_0,L_1$ it checks $40,80$, respectively, as upper bounds.
The margins for positive sums cover $10^{-7}$ relative error and
$10^{-70}$ absolute error, by $\gamma_{10^8}$ and the input sizes.
The pointwise estimates include $10^{-8}$ for the nodal velocity and
gradient errors and a factor $1.00001$ on interpolation with $22/7$
used for $\pi$. In fact $\gamma_{512}$ times the respective $L_m$
bounds suffices for the nodal errors, following the individual terms
through projection and the transform stages. Errors in the two scalar
strain tests are below $10^{-5}$ by the nodal gradient bound (less
than ten), the quadratic and cubic formulas, and the available
$\gamma_{512}L_1$ error on the matrix. The check requires this margin.

Here are details of the smaller absolute errors needed for the
residual. All grid $L^2$ norms below use normalized weights, including
the multiplicities just described. Sampled velocity has computed
maximum below $4.499$, and the exact nodal bound is below $4.5$.
\begin{enumerate}
\item The Chebyshev sums proceed from highest to lowest degree.
For degree $j$ at most $j+1$ additions affect the term. Thus the
time rows have velocity and derivative errors below $60u$ and $500u$
in spatial $L^2$, respectively. The velocity error after multiplication
by $D^2$ is below $200u$. A three-component projection costs at most
$12u$ times its input norm, by bounding the absolute dot product with
Cauchy--Schwarz before division by $|k|^2$. This gives $145u$ total
velocity error before transforming.
\item The forward vertical synthesis separates into cosine and sine
blocks with at most eight inputs of each parity. With the normalized
weights every absolute matrix entry is bounded by $\sqrt{2/16}$.
The root errors, products and additions cost at most
$\gamma_{11}\sqrt{2\cdot8}<45u$ in operator norm by the Frobenius
bound. Each horizontal FFT layer costs less than $6u$ relative to
the layer norm. Indeed the complex product costs at most
$(1+\sqrt2)u+O(u^2)$, the two components of the root contribute
$\sqrt2 u$, and rounding the two outputs of the butterfly adds
$u+O(u^2)$. The horizontal transforms have fourteen layers and cost
less than $85u$. The exact signal norm on this grid is below $4.5$,
and all the perturbed input norms remain below $4.51$.
Thus the velocity error in grid $L^2$ is below $800u$.
\item In grid $L^2$ the tensor product error is below $7230u$, using
the two nodal velocity bounds and one rounded product per entry.
Use the full matrix Frobenius norm with off-diagonal entries counted
twice. In the packed horizontal analysis, the change between this
norm and the six-entry norm can cost $\sqrt2$. Allow $126u$ times
the tensor norm for both FFT and splitting, including the half-sums.
The tensor norm remains below 21.
\item The divergence followed by $D^{-1}$ is contractive. To account
for the order of operations in the code, temporarily normalize the two
horizontal multipliers by $|(p,q)|$, with zero contribution at
$(0,0)$. Their sum on each row costs at most $\gamma_2$ times the
norm of its two entries. Group this horizontal result and the vertical
column as two vectors. Vertical analysis is a contraction on each
parity block. Its entry errors are bounded by
$\gamma_{20}\sqrt{2/16}$, so the operator error is below $114u$
by the Frobenius bound for sixteen inputs and sixteen outputs.
Combine the vectors with normalized weights $|(p,q)|/|k|$ and
$c/|k|$. These weights are only for the error estimate and introduce
no division in the implemented divergence. Including the horizontal
products and final vertical multiplication and sum, allow $125u$
times 21 for this step.
\item For the linear part, the final aggregation in
\texttt{roadcheck/aggregate.py} checks the sharper bounds
$\sum(j+4)(2j^2/h)V_j<41$ and $\sum(j+5)W_j<51$,
including the allowance for positive sums. Here $h=1$.
Since the time derivative omits $j=0$, its norm is below $41/5$.
The diffusive term has norm below $51/20$. The row errors cost
at most $41u$ and $51u/4$ before diagonal multiplication.
The weights $|k|^2/4$ are exactly representable, and multiplication
and two additions, including the force of norm less than $2$,
cost less than $40u$ more. Thus the conservative bounds $620u$
on the error and $113$ on the norm suffice.
The addition and final Leray projection cost less than $14u$ times
135 in $\dot H^{-1}$. Summing the errors gives
\[
 [7230+21(126+125)+620+14\cdot135]u < 1.8\cdot10^{-12}.
\]
The $L^2$ error is below $2\cdot10^{-10}$ since the largest included
spatial index has length below 94. For the low projection the $L^2$
allowance is $9\cdot10^{-12}$. The same absolute errors apply to
the root mean squares over nodes. The implementation inflates
computed norms by $1.000001$ before adding the errors, and uses
$1.25332$ as an upper bound for $\sqrt{\pi/2}$.
\end{enumerate}

\subsubsection*{Joins.}
Compute one-sided endpoint traces by summing the coefficients at
$\xi=\pm1$ from highest to lowest degree, then projecting. Use
extended precision with at least 64 significand bits. Before
subtraction each trace has $L^2$ error at most
$(60+12\cdot7)2^{-64}$, by the same bounds. The script
\texttt{stream.py} computes the norms of the differences of successive
traces. It multiplies the computed norms by $1.000001$ and adds
$10^{-16}$ in $L^2$ and $5\cdot10^{-15}$ in $\dot H^1$, since
the largest input spatial frequency has length below 47.
These are jumps of the comparison field. A continuous solution of the
PDE incurs the corresponding increase in its comparison error,
not a jump in the physical state.

\subsubsection*{Uniform bounds used in the proof.}
The script \texttt{aggregate.py} matches segment indices and input
hashes across the checks. The following strict upper bounds apply
on every unit interval, with the time norm taken on that interval.
The low projection retains $0<|k|^2\le20$.
\[
\begin{array}{c|cc}
 & L^2_t\dot H^{-1}_x & L^2_t L^2_x\\ \hline
 R &4\cdot10^{-12}&3\cdot10^{-10}\\
 R_{\mathrm{low}}&3\cdot10^{-12}&1.3\cdot10^{-11}
\end{array}
\]
These bounds include multiplication by $1.25332$ after padding the
root mean square in the Chebyshev angle. The uniform bounds for
$|a|$, $\|\nabla a\|_F$ and $\|S\|_{\mathrm{op}}$ are $4.25$, $6.5$
and $4.4$, respectively. At each of the 311 interior joins both the
$L^2$ and the $\dot H^1$ jump are below $10^{-13}$.

\subsubsection*{Envelopes in individual spatial modes.}
The check \texttt{roadcheck/tight.py} supplies arrays
$Q_k,Q^{tt}_k$ bounding $|\widehat a_k(t)|$ and
$|\partial_t^2\widehat a_k(t)|$ throughout all stages, with both
derivatives taken in the comparison parameter $s$ of Section~\ref{sec:connection}, denoted here by $t$. The arrays store $c\ge0$,
the negative modes having identical bounds by reflection.
Work before Leray projection, which can only decrease the norm.
Write $A_{mj}=2j(2-\mathbf1_{m=0})$ when $m<j$ with $j-m$ odd
and zero otherwise. Use $B=I$ for the velocity or $B=A^2$ for
its second derivative, as $h=1$. All entries are exact
nonnegative integers. For $b_m=\sum_j B_{mj} v_{j,k}$ evaluate
$\sum_m b_m\cos(m\phi)$ at the 65 nodes $\phi=l\pi/64$,
$0\le l\le64$. To the largest sampled norm add
\[
 \sum_{m,j}\left[\tfrac12(22/(7\cdot128))^2 m^2+10^{-10}\right]
 B_{mj}|v_{j,k}|.
\]
The first term covers linear interpolation by the second angular
derivative. For the second, the script forms the cosine matrix times
$B$, then multiplies by the velocity array. With absolute cosine
table error below $2^{-53}$, the usual dot-product bound
$\gamma_{31}$ applied twice shows that the cost in vector norm is
below $10^{-11}\sum B_{mj}|v_{j,k}|$. A factor $1.000001$ and an
absolute $10^{-70}$ cover evaluation of the nonnegative bounds and
the sampled norms. Take the maximum over all segments. The preliminary
alternative \texttt{envelope.py} uses only the triangle inequality
$\sum_j|v_{j,k}|$ for the velocity.

\section{Converting the comparison path to local data}
\label{app:mass}
We detail the error bounds used for the velocity, tangent and
squared tangent norm. On a unit interval write $x=2(t-\lfloor
t\rfloor)-1$ in its interior and let $v_n$ be the unprojected
spatial Fourier coefficients of $T_n(x)$, $0\le n\le30$.
Endpoints always use the polynomial of the selected interval.
Let $g$ project to $0<|k|\le17$, $|k_3|\le7$ in the symmetry
space under consideration. Write
\[
 d=gA',\qquad H=\|A'\|_2^2,\qquad D=|\nabla|.
\]
Thus $H$ includes modes outside $g$. In the real orthonormal basis
of \texttt{lyap/lyap.py}, multiply the dot product of the stored
chart vector and the unit polarization by the square root of its
multiplicity and by $(-1)^{\lfloor(k_3+1)/2\rfloor}$ for
$k_3\ge0$. This sign follows by dividing the phase of the path
by $i^{k_3+1}$. Here $t$ is the comparison parameter $s$ of Section~\ref{sec:connection}.

\subsubsection*{Local powers and envelopes.}
Use $r=16t-j-1/2$ on $j\le16t\le j+1$ and $a=j\bmod16$.
The columns of $U_a$ are the coefficients in ascending powers
of $r$ of $T_n((2a-15+2r)/16)$. The script \texttt{road/mass.py}
forms these columns multiplied by $16^n$ with integer arithmetic,
then converts to binary64 and rescales by a power of two.
Let $L$ be the Chebyshev derivative matrix for $d/dt$,
\[
 L_{\ell n}=(4-2\delta_{\ell0})n\,
     {\bf1}_{n>\ell,\ n-\ell\ {\rm odd}}.
\]
Write $b_n=\|v_n\|_2$, $V_{an}=\sum_q2^{-q}|(U_a)_{qn}|$,
and drop the last column of $V$ when it multiplies $L$.
The script checks the four inequalities
\[
 \sum_n b_n<4.11,\qquad \sum_\ell(Lb)_\ell<5.81,\qquad
 \max_a(Vb)_a<5.01,\qquad \max_a(VLb)_a<7.01.
\]
It uses the stricter floating point thresholds $4.1$, $5.8$,
$5$, $7$. All sums for these four tests are nonnegative with
fewer than $2\cdot10^5$ operations on a summand's path to the
output. Below we use binary64 round-to-nearest with
$u=2^{-53}$ and $\gamma_n=nu/(1-nu)$. Rounding of a product or
sum of nonnegative quantities, even with square roots, changes
these tests by a relative factor of less than $10^{-9}$.
Spatial norms count both signs of the vertical frequency.
The stored nonzero input components are at least $2^{-66}$
in modulus. Underflow in cancellation terms, if present, may
be covered by an absolute $10^{-100}$ allowance. Indeed the
operations consist of sums, products and divisions by denominators
at least one, with one square root at most along each path in the
norm sums. Even before cancellation all rescaled transform entries
are below $2^{80}$ by the three-term recurrence, well within the
binary64 exponent range.

\subsubsection*{Tail bounds and velocity powers.}
Write $\Lambda=\{|k_1|,|k_2|\le14,\ |k_3|\le8\}$. The
Fourier $\ell^1$ norm in this paragraph sums Euclidean vector
lengths. For the exterior of $\Lambda$ we sum $\|v_n\|_{\ell^1}$
restricted to this exterior, using $|T_n|\le1$ on the interval.
For the other exterior, that of $g$, the bound on
$\|(1-g)D^{-1}A'\|_2$ is $(VLe)_a$ where
$e_n$ is the weighted norm of $v_n$, with weight $|k|^{-1}$,
on that exterior. Both formulas exploit contraction by the
Leray projection, and use a relative enlargement of $10^{-9}$
and an absolute enlargement of $10^{-100}$ in the code.
For the velocity powers on $\Lambda$, first form $U_a v$
before projection. For each degree $q$, the code enlarges the
resulting Fourier $\ell^1$ norm by the same allowances plus
\[
 10^{-13}\sum_n |(U_a)_{qn}|\,
            \|v_n|_\Lambda\|_{\ell^1}.
\]
This covers input conversion and the dot products of length 31,
whose absolute errors are bounded by $\gamma_{35}$ times the
corresponding sums of absolute products. The relative margins
on positive sums also cover the exterior calculation with fewer
than $2\cdot10^6$ terms.

\subsubsection*{Tangent and mass in powers.}
A further check in \texttt{road/masscheck.py} replaces $V$ by
$V^+_{an}=\sum_q|(U_a)_{qn}|$. It verifies
$\max_a(V^+Lb)_a<8.01$ with floating point threshold $8$ and
the same allowance as for $V$. This stronger envelope permits
an unweighted error estimate. For arrays $c_q$ write
$\|c\|_*=\sum_q\|c_q\|$, with
the Euclidean or absolute value norm as appropriate. The code
stores $d$ in Chebyshev coefficients. Calling its transform
\texttt{T[a]@d} gives the local powers. For $H$ the code first
projects each $v_n$ by the Leray matrix, applies $L$, then forms
the spatial Gram matrix of the 30 derivative coefficients.
Transform both indices by $U_a$ restricted to degrees at most 29
and sum the resulting antidiagonals. The saved arrays obey
\[
 \|\widehat d-d\|_*<10^{-11},\qquad
 \|\widehat H-H\|_*<10^{-10}.
\]
Here and below a hat denotes the computed array after transformation.

For details of these margins, the componentwise error in computing
$k\cdot v$ is bounded by $\gamma_4 |k|\|v\|_2$ at each mode.
Division by $|k|^2$, multiplication by $k$ and subtraction give
an error below $20u\|v\|_2$ in the projected vector. Mode
multiplicity factors are at most two. Unit polarizations are
formed from three small integer entries with exact sum of squares,
a square root and divisions. Each nonzero entry has relative error
at most $\gamma_3$. A dot product against a polarization and
multiplication by its multiplicity factor thus incur an error of
at most $12u$ times the multiplicity-weighted input norm. There
are at most two polarizations per representative. Consequently
either projection, including the coordinate conversions used
here, has error below $60u$ times the original spatial norm.
Applying $L$ by length-31 products and then $U_a$ increases the
error bound for the final vector to $\gamma_{160}(V^+Lb)_a$ by
the triangle inequality. The same absolute-product estimate
applies to the full-space derivative in a Gram matrix.
The $166698$ spatial entries, including both multiplicities
through weights, are grouped into 326 blocks of length 512,
padding with zeros. The Gram sum incurs a factor bounded by
$\gamma_{850}$ times the sum of absolute products. By
Cauchy--Schwarz, for each pair of derivative coefficients this
last sum is bounded by the product of their norm bounds, allowing
for input errors. The two further length-30 transforms and one
antidiagonal sum, including conversion of the dyadics, give
a total error at most $\gamma_{1500}(V^+Lb)_a^2$ in the unweighted
norm. These estimates imply the stated margins.

\subsubsection*{Independent evaluation at the five Gauss points.}
The calculation in \texttt{corridor/sampled.py} uses
\texttt{road/readpath.py} directly. The check in
\texttt{road/masscheck.py} locates the five computed Legendre
nodes within $10^{-15}$ of the exact ones by rational sign
tests on the polynomial $7(9x^2-5)^2-40$ and the exact central
zero. After halving and affine substitution the Chebyshev
argument has error below $2\cdot10^{-15}$. The error in each
$T_n$ for $n\le30$ is below $3\cdot10^{-12}$. Indeed
$\|T_n'\|_\infty\le n^2$, and the forward recurrence at the
computed argument has local errors at most $5u$ as long as
the computed values have modulus below $1.01$. Each such error
is propagated by a Chebyshev polynomial of the second kind of
degree $l$ with modulus at most $l+1$. Summing gives a bound
$5u\cdot30\cdot31/2$ and closes this induction.

Here the descending Chebyshev differentiation recurrence adds
$j c_j/(j-2)$ into $c_{j-2}$ for $j\ge3$, with the usual
final scaling. Each contribution has at most 50 arithmetic
operations along the recurrence, and all exact weights are
nonnegative. Thus the normwise error on the $\ell$th derivative
coefficient, after either spatial conversion, is bounded by
$\gamma_{150}(Lb)_\ell$. The Gram entries here use unsplit
spatial dot products of length $166698$. The final scalar
contraction involves at most $900$ terms, so allowing also for
the two input errors its total arithmetic error excluding
evaluation of the Chebyshev functions is at most
$\gamma_{169000}(5.81)^2$. Including the two function errors
adds at most $7\cdot10^{-12}(5.81)^2$. Hence the absolute
error in $H$ is below $10^{-9}$, and the spatial Euclidean
error in $d$ is below $10^{-9}$ by the simpler vector estimate
$(\gamma_{200}+3\cdot10^{-12})5.81$. The same calculation
without differentiation gives a spatial $L^2$ error below
$2\cdot10^{-11}$ in the truncated velocity, or a Fourier
$\ell^1$ error below $3\cdot10^{-9}$ since
$\sqrt{29^2\cdot17}<120$.

\section{A comparison metric on the finite passage}\label{app:tube}

Here $a$ denotes the comparison polynomial on each unit time
segment, with $t$ denoting comparison time. All spatial norms use normalized measure. Write
$D=(-\Delta)^{1/2}$, $d=\dot a$, $\tau=d/\|d\|_2$, and put
\[
 Bv=\tfrac14\Delta v-\mathbb P(a\cdot\nabla v+v\cdot\nabla a)
                  -\tfrac12\tau\langle\tau,v\rangle .
\]
Work throughout in the common symmetry space, without imposing
any additional symmetry of either limiting orbit. Denote by $P(t)$
the 32-column frame and by $K(t)$ its $32\times32$ coefficient
matrix. For mesh cell $i$ of length $h=1/16$, interpolate both
arrays through the eight indices $l,\ldots,l+7$ with
$l=\max(0,\min(i-3,4992-7))$, treating all stored node values as
exact. Let $E=\dot P+B^*P-PK$. Take $\alpha$ equal to
$0.070,0.025,0.005,0$ on the successive half-open intervals with
endpoints $0,82,105,120,312$.
The piecewise polynomial $C$ constructed below is continuous,
symmetric positive semidefinite, and $C(312)=0$. Define
\[
 p(t,v)^2=\|v\|_2^2+z^* C(t) z,\qquad z=P(t)^*v .
\]
We obtain on each open cell, for $\dot v=Bv$,
\begin{equation}\label{eq:tube-linear}
 \tfrac12\tfrac{d}{dt}p(t,v)^2
 \le \alpha(t)p(t,v)^2-0.014\|Dv\|_2^2
       +\langle v,E C z\rangle .
\end{equation}
The last term is bounded by
$\|D^{-1}E C^{1/2}\|\|Dv\|_2 p(t,v)$.
Thus the frame need not solve an adjoint equation exactly.
No numerical orthogonality of $P$ is assumed.

\subsubsection*{Two inequalities to verify.}
Let $S=\operatorname{sym}\nabla a$ and $X=D^{-1}P$.
It suffices to find $Q(t)\ge0$ on each cell, possibly discontinuous
at cell boundaries, such that
\begin{align}
 \tfrac14 I + D^{-1}(S+\alpha I+\tfrac12\tau\tau^*)D^{-1}
          +X Q X^*&\ge 0.014 I,\label{eq:tube-pde}\\
 \tfrac12\dot C+\operatorname{sym}((K-\alpha I)C)+Q&\le0 .
 \label{eq:tube-ode}
\end{align}
Indeed $\dot z=K^*z+E^*v$, and the transport by $a$ is skew
in the energy pairing. Substitution gives \eqref{eq:tube-linear}.
The argument extends from trigonometric polynomials to $H^1$ by
density. Both traces of the path at a segment junction are tested
separately. The metric has no jump there.

\subsubsection*{Nodal spatial test.}
At each of the 17 nodes of each segment the stronger right-hand
side $0.030 I$ is used in \eqref{eq:tube-pde}. At a change of
$\alpha$ use the smaller value. Separate the core
$0<|k|^2\le27$ (310 real coordinates), shell
$27<|k|^2\le81$, and exterior $|k|^2>81$. Let
$H=D^{-1}S D^{-1}$ and $F=H_{cs}$, with $c,s,e$ indicating the
three sets. Put $Y=D^{-1}[\tau,P]$ and
$L=\operatorname{diag}(1/2,Q)$. The strain bound $\|S\|_\infty\le4.4$
controls the entire noncore block, including the shell--exterior
interaction. Its lower bound after subtracting $0.030 I$ is
$W=0.220 I-4.4D^{-2}>0$. The core--exterior term costs
$0.0015I$ on the core and $\|H_{ce}\|^2/0.0015$ on the exterior.
Completion of a square bounds the moment term below by
$0.97\,Y_{cs} L Y_{cs}^*$ on the first two spaces at exterior cost
$(1/0.03-1)\|Y_e L^{1/2}\|^2$.
Here $Y_{cs}$ denotes vertical concatenation, not a matrix block.
The tests use
\[
 \|H_{ce}\|^2\le0.00013,\qquad
 \|Y_e L^{1/2}\|^2\le
 \tfrac12\|D^{-1}\tau_e\|^2+\|Q\|\|D^{-1}P_e\|_F^2
 \le 0.0016 .
\]
Their combined exterior cost is below $0.220-4.4/82$.

For the remaining finite calculation let $J=W_s^{-1}$ and
$L_0=0.97L$. Form
\[
 R=(0.220-0.0015)I+\alpha D_c^{-2}+H_{cc}-FJF^*,\quad
 U=Y_c-FJY_s,\quad V=Y_s^*JY_s,\quad
 T=(I+L_0V)^{-1}L_0 .
\]
Completing the square in the shell variables gives the sufficient
test $R+UTU^*\ge0$. This is an exact Schur complement of the
lower comparison matrix. The routine \texttt{qsolve} only generates
a candidate $Q$ by regularizing the reduced negative eigenspace.
The independent test \texttt{check} computes a triangular factor for
$R+UTU^*-5\cdot10^{-6}I$ and measures its product defect. Thus
the choice of eigenvectors in \texttt{qsolve} is immaterial.

\subsubsection*{Two infinite-dimensional convolution bounds.}
If $q_r$ bounds a solenoidal velocity Fourier coefficient, then
the absolute block norm of the associated matrix $H$ is bounded by
\[
 A_{mj}=\frac{|m-j| q_{m-j}}{2|m||j|},\qquad m,j\ne0 .
\]
Indeed the real and imaginary phases are fixed by the common
symmetries and the rank-two symmetric product of orthogonal real
vectors has spectral norm half their length product. Use the two
envelopes in \texttt{roadcheck/tight.npz} and the full lattice,
before the symmetry reduction. For each finite-column block $A_0$
under test, a strictly positive vector $w$ gives the upper bound
$\max_j(A_0^*A_0 w)_j/w_j$ for $\|A_0\|^2$.
The code \texttt{wt.cpp} performs five such passes, with positive
rescaled trial weights. All rows reached by the finite support of
$q$ are included. With the velocity envelope, core columns and
exterior rows, this gives the first exterior bound above.
With the second-derivative envelope, columns $0<|j|^2\le49$ and
all rows, the norm is at most $10.75$.
On the complementary diagonal block the convolution bound is
$\sum_r |r| q_r/100\le 2.55$. If $x$ is the squared norm of the
high part of a unit vector, the full quadratic form is bounded by
\[
 10.75\sqrt{(1-x)(1+3x)}+2.55x
 \le (2.55+2\sqrt{3(10.75)^2+(2.55)^2})/3 .
\]
Consequently replacing $H$ by its linear chord on one cell costs
less than $0.0066 I$, using $h^2/8=1/2048$.

\subsubsection*{The phase term between nodes.}
In the centered cell coordinate $r\in[-1,1]$, write
$d=\sum d_j r^j$, $N=\|d\|^2=\sum n_j r^j$,
$y_j=\|D^{-1}d_j\|$, $b_j=\sum_{k+l=j}y_k y_l$.
Use subscripts $\ge l$ for sums of absolute values from $l$ on.
Let $m=n_0-n_{\ge1}$, $u=b_{\ge0}/m$ and
$v=b_{\ge1}/m+u n_{\ge1}/m$. The linear chord of
$D^{-1}dd^*D^{-1}/N$ has constant term of norm at most $u$
and slope of norm at most $v$, by evaluating the two endpoints.
Subtract this chord multiplied by $N$ from $D^{-1}dd^*D^{-1}$.
The resulting polynomial vanishes at both endpoints. Each power
$r^j$ differs from its linear chord by at most one, so the cost
for the half-weighted phase term is bounded by
\[
 (b_{\ge2}+u n_{\ge2}+v n_{\ge1})/(2m)\le0.0031 .
\]
The code obtains the required norms and scalar products from two
Gram matrices of Chebyshev coefficients, then changes the small
matrices to cell coordinates.

\subsubsection*{The frame term between nodes.}
Use the backward cell variable $s=i+1-16t\in[0,1]$, $e=s(1-s)$.
Write $X=X_0+s\Delta-eG(s)$ with $G(s)=\sum_{j=0}^5 G_j s^j$,
and $Q=(1-s)Q_0+sQ_1+\lambda e I$.
Here indices $0,1$ refer to the right and left endpoints,
respectively. Compute bounds
\begin{align*}
 b&=\max_a\|\Delta Q_a^{1/2}\|,\qquad
 f=\max_a\sum_j\|G_jQ_a^{1/2}\|,\\
 z&=\max_a\big(\|\Delta(Q_1-Q_0)+G_0Q_a\|
                      +\sum_{j\ge1}\|G_j Q_a\|\big).
\end{align*}
For the higher powers the code uses the Frobenius norm of $G_j$
times the corresponding operator norm of the small factor.
Expand the linear chord of $X_aQ_a X_a^*$ about the current $X$.
Its quadratic remainder has norm at most $e(b+f/2)^2$, by the
weighted triangle inequality. The cross term is
$e(ZX^*+XZ^*)$ with
$Z=\Delta(Q_1-Q_0)+G(s)((1-s)Q_0+sQ_1)$.
Absorbing it against $\lambda e XX^*$ leaves a total loss at most
\[
 \tfrac14\big[(b+f/2)^2+z^2/\lambda\big]\le0.0059 .
\]
The three chord allowances sum to $0.0156$, proving
\eqref{eq:tube-pde} with room to spare.

\subsubsection*{Construction and verification of the small metric.}
Choose $\lambda>0$ cell by cell from the preceding scalar inequality.
Starting at the terminal condition $C(312)=0$, proceed in order of
decreasing cell index. Write $A=K-\alpha I$ as a polynomial in $s$.
The code forms a power polynomial of degree ten by matching the
first ten coefficients of
\[
 8 C_s = \operatorname{sym}(A C)+Q+10^{-4} I .
\]
The constant term is the already fixed right endpoint. For the left
endpoint use the rounded sum of the eleven computed coefficients.
In the definition of the mathematical polynomial, replace the
degree-ten coefficient by the exact difference between this stored
endpoint and the sum of the lower ten coefficients. No endpoint
discontinuity remains. The verifier separately convolves the power
coefficients through degree 17. It checks that the sum of the
Frobenius norms of the coefficients of
$8 C_s-\operatorname{sym}(A C)-Q-10^{-4}I$ is less than $10^{-4}$,
including the correction just described. This gives
\eqref{eq:tube-ode}. It also proves $C\ge0$: the backward equation
has the form $C_s=J_0 C+CJ_0^*+G_0$ with $G_0\ge0$.
Variation of constants by congruence with the fundamental matrix
preserves the positive cone, starting from zero. For upper bounds
the verifier uses the larger endpoint norm plus
$\tfrac14\sum_{k=2}^{10}(k-1)\|C_k\|_F$, where $C_k$ are the
power coefficients. This follows from
$0\le s-s^k\le(k-1)s(1-s)$.

\subsubsection*{Arithmetic details of the comparison checks.}
The scripts in \texttt{tube/} use binary64 arithmetic, with dyadic
binary32 samples for the large frame. Below are the tolerances in the
tests. The elementary product rule is
$\|\operatorname{fl}(AB)-AB\|_F\le\gamma_n\|A\|_F\|B\|_F$ for
inner length $n$, $\gamma_n=n2^{-53}/(1-n2^{-53})$.
All norm upper tests of small symmetric matrices used here can be
made by testing the residual of a Cholesky factor of the shifted
matrix, as in \texttt{settle.py} and \texttt{verifyc.py}. A factor
or a candidate inverse supplied by a numerical library is used only
through its product defect.

\begin{enumerate}
\item The unprojected Chebyshev arrays on nonnegative vertical
frequencies have sums of coefficient norms below $4$ and sums
weighted by $2j^2$ below $5.3$; multiply both by $\sqrt{2}$ to
include negative frequencies. Wave numbers and squared lengths
are small integers. Computing the orthogonal projection costs
less than $30\cdot2^{-53}$ times the input vector length. At the
17 dyadic nodes the three-term recurrence for the Chebyshev table
has absolute error below $2\cdot10^{-12}$ through degree 30:
a local defect at step $j$ is multiplied by a second-kind polynomial
bounded by $31-j$. The differentiation matrix has exact integer
entries. Hence velocity and derivative errors in spatial norm are
below $2\cdot10^{-11}$ and $3\cdot10^{-11}$. The normalization of
$d$ uses a sum of fewer than $170000$ squares and $\|d\|>2$.
The resulting error in $Y$ is below $10^{-10}$ in Frobenius norm.
For the finite rows of $H$, the factor
$|m-j|/(2|m||j|)$ is at most one. A real basis vector is supported
on at most four signed frequencies and has coefficient one-norm at
most two. Thus the velocity perturbation contributes at most
$2\sqrt{310}\cdot 2\cdot10^{-11}$ in Frobenius norm to these rows.
The direct products in \texttt{strain.cpp} contribute less than
$10^{-9}$ more: per signed pair one may bound the dot products,
polarization normalization and summation by $2\cdot10^{-13}$
times the velocity coefficient norm after the two wave-number
divisions, and sum over at most four input images and two
polarizations. Use $2\cdot10^{-9}$ for the total row error.
\item In the Schur test,
$\|J\|<15$, $\|F\|_F,\|U\|_F<5$, $\|V\|_F<0.15$,
$\|Y_s\|<0.16$ and $\|Y_s\|_F<0.4$; the last two follow from
$J\ge6I$. The moment eigenvalues lie between $0.004$ and $6$.
The bounds just given, with $\gamma_{1226}$ for shell products,
give errors below $3.2\cdot10^{-7}$, $1.4\cdot10^{-8}$ and
$5.2\cdot10^{-10}$ for $R,U,V$ respectively. For example the
leading errors in $R,U$ are bounded by
$(1+2\|F\|\|J\|)\|\delta H\|_F$ and
$(1+\|F\|\|J\|)\|\delta Y\|_F+
\|J\|\|Y_s\|\|\delta H\|_F$.
The measured inverse defect $\|L_0-(I+L_0V)\widetilde T\|_F$
and shifted factorization defect are each below $10^{-11}$;
both tested factors have Frobenius norm below 12. The identity
$(I+L_0V)^{-1}=I-TV$, $0\le T\le L_0$, bounds the inverse norm
by $1+6(0.15)$. Including the perturbation of $V$ bounds the
$T$ error by $8\cdot10^{-8}$. Combining these estimates gives a
total reduced-matrix error below $4\cdot10^{-6}$, covered by the
$5\cdot10^{-6}$ shift.
The exterior ratios in \texttt{wt.cpp} use only nonnegative
accumulations. Each of the two products in the last power pass
has fewer than $120000$ terms per entry. Multiplying the reported
upper ratios by $1.000001$ suffices; all preceding passes merely
select positive test weights.
\item For the phase test, the dyadic transfer matrices of degree
29 in \texttt{curve.py} are checked against an integer recurrence
in \texttt{certify.py}, with entry errors below $2\cdot10^{-14}$.
For the sum of the coefficient norm majorants after absolute
transfer, the bounds are $\sqrt2$ times $5.5,0.50,0.050$
for orders starting at $0,1,2$, respectively. If $e_j$ denotes
the individual majorant including vertical multiplicity, the
Gram product rounding is bounded entrywise by
$5\cdot10^{-11} e_i e_j$, allowing for both basis changes and
products of length below $170000$. Transfer-table errors add
at most $2\cdot10^{-11}$ to the sum of errors in the vector
coefficients. Thus $\sum|\delta n_j|<10^{-8}$.
For the square roots of the diagonal, use
$|\sqrt{|x|}-\sqrt y|\le\sqrt{|x-y|}$, $y\ge0$,
on the Gram product errors. The corresponding three sums of
$|\delta y_j|$ are below $0.00008,0.000008,0.0000008$.
The recorded bounds are $5.1<m<6.1$, $0.08<v<0.12$,
$y_{\ge1}/y_0<0.06$, and phase cost below $0.003$.
In particular $n_{\ge1}/m\le 0.006/v$ and $y_0<2.7$.
Substitution in the nonnegative sums permits an extra $0.0001$.
\item For the frame chord, inverse interpolation coefficients are
rounded from rational Lagrange polynomials. The absolute coefficient
sum for each of the seven stencils, even at the ends, is below
$256$. The linear operations on the eight input frames therefore
have Frobenius errors below $10^{-11}$ per coefficient.
The code forms the Gram matrices of $\Delta,G_0$ and their cross
product; the traces of the two Gram matrices are below two.
The operator norm routine checks a shifted factorization with shift
$5\cdot10^{-13}$ and residual below $10^{-13}$. Using
$\gamma_{6334}$ for the large products, $\|Q_a\|<6$ and
$\|Q_1-Q_0\|<6$, the squared norm tests for the first terms
of $b,f,z$ incur errors below $3\cdot10^{-9}$. The higher
terms use sums of nonnegative squares. Allow $9\cdot10^{-5}$
on each of $b,f,z$ before checking the stated loss. This allowance
also covers using the computed Cholesky factors of $Q_a$, whose
product defects are below $10^{-13}$.
\item The coefficient sum bounds in the small differential test
are $3000,30,70$ for $C,K-\alpha I,Q$, in Frobenius norm.
The nodal $K$ norms are below $20$. Thus the stored coefficient
correction has norm below $10^{-9}$ and contributes less than
$1.2\cdot10^{-7}$ to the differential residual.
The eight-term interpolation products for $K$, the convolution
products of inner length 32 and the sums through degree 17
add less than $10^{-6}$ by the same product rule. The measured
residual threshold is $6\cdot10^{-5}$, leaving room under the
$10^{-4}$ budget.
\end{enumerate}

\subsubsection*{Outcome.}
The run summarized in \texttt{tube/result.log} checks 5,304 nodal
matrices, including 311 pairs of one-sided traces, and 4,992 open
cells. The measured maximum shifted factorization defect is below
$1.1\cdot10^{-15}$. The largest measured phase chord allowance is
$0.002913$ before arithmetic padding. The frame chord allowance
after padding is below $0.005726$. The maximum sum of differential
residual coefficient norms before roundoff and endpoint correction
is below $7.73\cdot10^{-6}$. The uniform bounds used for norm
conversion are
\[
       \|P(t)\|\le1.03,\qquad 0\preceq C(t)\preceq659 I .
\]
For the first one, the code bounds the larger endpoint norm
plus one quarter of the coefficient norm sum of the frame chord
remainder, using the same expansion as for $X$ without $D^{-1}$.
The measured maximum is below $1.0210$. The endpoint and chord
test for $C$ gives a maximum below $658.980$ before the
$10^{-6}$ factorization shift and arithmetic allowances.
The sharper cellwise majorants used for the frame defect are
verified separately.

\section{Enclosing the adjoint error along the flight}\label{app:sample}
The following calculations are in \texttt{corridor}. The files
\texttt{phi.npy} and \texttt{K.npy} supply the nodal matrices $P,K$
at array index $5144-j$ for comparison time $j/16$. The 152 extra
nodes beyond the terminal time were used in generating the frame.
They do not occur in the inequalities. The columns were proposed by
evolving approximate adjoints backward while regularly applying a
change of basis to keep them independent. The associated connection
matrix $K$ includes this change of basis. The backward evolution
and the choice of stencil have no accuracy requirement beyond the
subsequent tests. We treat the stored arrays as dyadic numbers.

\subsection{A single dominating matrix per cell}
Write $x=32t-2j-1$ and $s=(1-x)/2$. The degree-ten polynomial
in $s$ from Appendix~\ref{app:tube} has coefficients $C_k$.
For the nominal coefficients before endpoint correction the sum
of Frobenius norms is checked below $2000$. Convert to powers of
$x$ by the dyadic matrix $T_{ik}=(-1)^i2^{-k}\binom{k}{i}$.
Let $A_i$ be the resulting computed coefficients. The error in
the sum norm is below $3\cdot10^{-9}$ including the endpoint
correction, since the absolute column sums of $T$ are one,
the sums use 11 terms and the nominal endpoint discrepancy is
below $2\cdot10^{-9}$.

For $i=1,2,3$ the routine \texttt{maj} proposes $B_i$ by taking
absolute eigenvalues of $A_i$. Cholesky products for
$B_i\pm A_i+10^{-7}I$ have checked Frobenius residual below
$10^{-8}$. Hence $B_i+1.2\cdot10^{-7} I$ dominates both signs.
The matrix
\[
 S=A_0+\sum_{i=1}^3 B_i+
 \left(10^{-6}+\sum_{i=4}^{10}\|A_i\|_F\right)I
\]
and its computed factorization $LL^*$ each dominate $C(t)$ throughout
the cell. Indeed the factor residual is below $10^{-10}$. Rounding
costs less than $10^{-9}$ in each of the stated matrix sums or
residual checks: the scale of the operand norms is below $10^4$,
products have length 32 with error at most
$\gamma_{64}\|L\|_F^2$ for a factor and its transpose, and the
squared norms have at most 3072 summands. Here
$\gamma_k=k2^{-53}/(1-k2^{-53})$. The factor size follows also
from the trace of its computed product, since the diagonal dots
are sums of squares. These allowances are covered by the diagonal
padding of $S$.

The routine \texttt{upper} verifies upper eigenvalue bounds for
the symmetric part $A$ of its input. For a nonnegative estimate
$l$ set $u=l+10^{-9}(1+l)$. It checks $\|A\|_F<100u+10^{-6}$
and a factor residual for $uI-A$ below $2\cdot10^{-11}(1+l)$.
Including roundoff this is below $10^{-10}(1+u)$, by the same
dot bound and $\operatorname{tr}(RR^*)\le
32u+\sqrt{32}\|A\|_F+10^{-8}(1+u)$ for the proposed factor $R$.
The returned upper bound $u+3\cdot10^{-10}(1+u)$ also covers
the factor discrepancy for $S$. No accuracy assumption on an
eigenvalue solver or on the generation of the factors is needed.

\subsection{A spatial bound for the adjoint convolution}
\label{sec:adjconv}
Write $V$ for a matrix of at most 32 real columns in the $6334$-dimensional
orthonormal velocity basis with $|k|\le17$, $|k_z|\le7$ in the specified
symmetry class. Denote its velocity fields by $\Phi$. The background
$u$ here has rectangular cutoffs $(14,14,8)$.
An integration by parts on the torus gives the adjoint of the linearized
convection on divergence-free fields,
\[
  E=\mathbb P\big[(\nabla\Phi+\nabla\Phi^{\mathsf T})u\big].
\]
Indeed the second term is equivalent modulo gradients to
$-(\nabla u)^{\mathsf T}\Phi$. We remove the zero mode.
Let $A$ be the coordinates of $E$ in the retained space and $Z$ the
remaining Fourier coefficients divided by $|k|$, in isometric real
coordinates. Under the hypotheses
$\|V\|_F\le6$ and $\sum_{k,i}|\widehat u_i(k)|\le72$,
the routine \texttt{adjoint/adj.cpp} gives
\[
  \left\|\binom{\widetilde A-A}{\widetilde Z-Z}\right\|_F < 2\cdot 10^{-7}.
  \tag{AC}
\]
This allowance includes an absolute Frobenius error at most $4\cdot10^{-11}$
in the supplied matrix $V$ and an error at most $3\cdot10^{-11}$
in the componentwise Fourier $\ell^1$ norm of $u$.

\subsubsection*{An audit of the interpolation matrices.}
Use the five Gauss--Legendre nodes on $[-1/2,1/2]$.
For each of the seven stencils $x_i=i-a-1/2$,
$i=0,\ldots,7$ and $a=0,\ldots,6$, let $M$ map nodal data
to monomial coefficients of the interpolant of degree at most seven.
Let $B$ and $C$ map those data to its Gauss values and to its
Gauss derivatives multiplied by 16, respectively. The script
\texttt{adjoint/nodes.py} independently forms the Lagrange polynomials
over the rationals and compares them with the actual binary64
matrices in \texttt{corridor/sampled.py}. For the maximum absolute
row sum, it checks
\[
\begin{array}{c|ccc}
 & M & B & C\\ \hline
 \text{computed norm below}&31&7&601\\
 \text{error below}&2\cdot10^{-11}&5\cdot10^{-12}&4\cdot10^{-10}.
\end{array}
\]
The nodes are $0,\ \pm\sqrt{5\pm2\sqrt{10/7}}/6$,
with weights $64/225$ and $(322\mp13\sqrt{70})/1800$.
Integer square roots with denominator $2^{200}$ put all these
quantities within $2^{-198}$ of their rational approximants.
On $[-1/2,1/2]$ each Lagrange denominator has modulus at least one
and each numerator factor has modulus at most seven. Thus first
and second derivatives are at most $7\cdot7^6$ and $42\cdot7^5$.
A margin $10^{-42}$ in the row tests covers the approximations.
The same script checks weight errors below $10^{-15}$ and the
Chebyshev argument errors below $2e$ at all 16 cell positions.
For input matrices of Frobenius norm at most six, the three
interpolation errors per row, including the length-eight dot products
with bound $\gamma_{16}$, are below $1.3\cdot10^{-10}$,
$4\cdot10^{-11}$ and $2.5\cdot10^{-9}$, respectively.

\subsubsection*{Evaluating the path at the nodes.}
For the path polynomials of Appendix~\ref{app:roadcheck} the bound
$L_0<40$ gives a componentwise sum below $40\sqrt3$.
Let $e=2^{-53}$. For $|\xi|\le1$ allow absolute error $2e$ in the
Chebyshev argument. In the recurrence $T_j=2\xi T_{j-1}-T_{j-2}$,
the local defect for $j\ge2$ is then at most $8e$. The argument
error contributes at most $4.01e$, the rounded product at most $2.01e$
and the final subtraction at most $1.01e$ as long as the previous
values have error below $10^{-10}$. A defect at step $m$ propagates
to step $j$ with multiplier $U_{j-m}(\xi)$, the second-kind
Chebyshev polynomial, whose modulus is at most $j-m+1$ by the sine
formula. Thus the error is at most $(2j+4j(j-1))e\le3540e$ through
degree 30, closing the induction. The three-component Leray projection
costs at most $12e$ times the norm of its input. A length-31 dot product
costs at most $63e$ times the absolute term sum. The resulting
componentwise Fourier input error is below
$3700e\cdot40\sqrt3+10^{-70}<3\cdot10^{-11}$.

\subsubsection*{Exact transform.}
The product has degrees at most $(31,31,15)$, so a
$64\times64\times32$ grid suffices. The vertical points
$(2j+1)\pi/32$, $0\le j<8$, cover a quarter of the circle.
Reflection in $z$ and horizontal inversion combined with $z\mapsto z+\pi$
recover the remaining slices. Thus on a positive vertical mode $c$,
the synthesis factor for a vertically even component is $2\cos(cz)$
and for a vertically odd component is $2i\sin(cz)$.
At zero the factor is one for even components and zero otherwise.
For analysis after horizontal Fourier transformation one takes the
real or imaginary part selected by $i^{c+1}$, with an additional
$-i$ for an odd component, and averages against the corresponding
cosine or sine on the eight slices. This is the full shifted Fourier sum
after pairing the reflected points and the slices separated by $\pi$.
In the retained space we use unit polarizations times the square root
of the orbit size in Fourier space to recover coordinates. Off that space
we apply $I-kk^{\mathsf T}/|k|^2$ and multiply by the same square root
divided by $|k|$. The tensor $S=\nabla\Phi+\nabla\Phi^{\mathsf T}$
is stored as $S_{11}+iS_{22},S_{12},S_{13}+iS_{23}$, with
$S_{33}=-S_{11}-S_{22}$.

\subsubsection*{Error bound.}
Use binary64 arithmetic rounded to nearest,
$e=2^{-53}$, $\gamma_n=ne/(1-ne)$, $D=34(\|V\|_F+4\cdot10^{-11})$ and $U=73$.
Every norm of a collection of spatial fields below is the root mean
square on the folded grid, summing squares over columns and components.
By Parseval, $\|S\|\le D$. The script \texttt{adj.py} encloses each
sine and cosine by applying the half-angle formula with integer square
roots, and checks absolute error less than $e$. In one radix-two
butterfly the rounded complex rotation has error at most $7e$ times
the modulus of its input. Each component error is bounded by
$(\gamma_2+(1+\gamma_2)e)(|x|+|y|)$ for input $x+iy$.
Hence, after normalization by $\sqrt2$, a butterfly has error at most
$\gamma_{16}$ in Euclidean norm, in either order of rotation and
sum/difference. The twelve stages cost $\gamma_{192}$ by unitarity.
The same bound holds per input-to-output path without normalization,
relative to the magnitude of that input, by the individual complex
rotation and addition estimates.

For the tensor synthesis before horizontal transformation, take
absolute values term by term in the two-polarization expansion.
This increases the bound on the coefficient norm to at most
$\sqrt2 D$ by Cauchy--Schwarz. Summation over at most 15 signed
vertical frequencies costs at most $\sqrt{15}$ and pairing two
components costs at most $\sqrt2$. Thus the absolute sum bound in
norm is $8D$. Each scalar path has error at most $\gamma_{32}$
times the absolute term with its trigonometric factor replaced by one.
Indeed the polarization and multiplicity involve exact small integer
squares, square roots and divisions, followed by two polarization terms,
a two-term derivative, a trigonometric weight and at most eight
accumulations. Including the horizontal transform gives
$(8\gamma_{32}+\gamma_{192}(1+8\gamma_{32}))D<\gamma_{512}D$.
Reconstructing the full tensor has norm at most $\sqrt3$, so its
error including the rounded trace is at most $\gamma_{1024}D$.
For $u$ direct absolute summation of the path errors gives pointwise
error at most $\gamma_{256}U+3\cdot10^{-11}$. The rounded three-term
dot products and reverse horizontal transforms therefore give
error at most $D(\gamma_{1700}U+4\cdot10^{-11})$ before unpacking.

The absolute inverse extraction on perturbed data costs at most six.
Indeed the horizontal pairing of opposite wave vectors with half-sums
and half-differences costs at most $\sqrt2$ including the representative
weight. In each parity the vertical map has eight rows, entries at most
$\sqrt2/8$ including the vertical weight, and acts on data with root
mean square norm. Its absolute matrix therefore costs at most four.
The retained polarization map or exterior projection is contractive.
Their absolute term bounds are at most two by Cauchy--Schwarz, using
$I+|k||k|^{\mathsf T}/|k|^2$ with componentwise absolute values in
the numerator for the exterior projection. The half-sums, eight weights
and accumulations, norms and three-term dots use fewer than 64 roundings
per path. The input error in $V$ contributes at most
$136 U\cdot10^{-11}$ by the exact operator bound at the exact $u$.
The resulting total error is bounded by
\[
 D\big[6(\gamma_{1700}U+4\cdot10^{-11})+24\gamma_{64}U\big]
 +136U\cdot10^{-11}+10^{-200}<2\cdot10^{-7}.
\]
The absolute allowance covers underflow. For instance fewer than
$10^{10}$ elementary operations, with absolute intermediate values
below $10^{12}$ and total propagation factor per underflow below
$10^{60}$, suffice by the loop bounds, the two unnormalized transforms,
and the single pointwise product.

Finally $\widetilde Z$ has 85101 rows. With ordinary binary64 dot
products the computed Gram matrix $G$ satisfies
\[
 \widetilde Z^{\mathsf T}\widetilde Z
 \preceq (G+G^{\mathsf T})/2+
 \big(3\cdot10^{-11}\operatorname{tr}G+10^{-200}\big)I .
\]
Indeed $\gamma_{170202}\|\widetilde Z\|_F^2$ bounds both the dot-product
matrix error in spectral norm and the absolute trace error, up to
underflow. The allowance in (AC) is applied to the stacked columns
separately from this Gram bound.

\subsection{The adjoint defect over a whole cell}
\label{app:adjointrms}
On one cell put $r=16t-j-1/2\in[-1/2,1/2]$. The comparison path
$A$, retained projector $g$, velocity cutoff $\Lambda$,
$d=g\dot A$ and $H=\|\dot A\|_2^2$ are as in
Appendix~\ref{app:mass}. Let $D=(-\Delta)^{1/2}$.
Write $P(r)=\sum_{i=0}^7P_i r^i$ for the frame, and $K(r)$ for
the matrix polynomial interpolated on the same stencil.
Here $S$ and $L$ denote the constant matrices supplied by
\texttt{maj} on this cell. We use
\[
 0\preceq C(t)\preceq S,\qquad C(t)\preceq LL^*,\qquad
 \max(\|S\|,\|LL^*\|)\le s,\qquad 10^{-3}<s<1200.
\]
The last norm bound uses the margin of \texttt{upper} and the factor
residual in \texttt{maj}. Matrix norms without subscripts are
operator norms. For any compatible operator $X$,
$\|XC^{1/2}\|\le\min(\|XS^{1/2}\|,\|XL\|)$ by squaring the
adjoint norm. Our aim is to bound
\begin{equation}\label{eq:frame-rms}
 \left(\int_{-1/2}^{1/2}\|D^{-1}E(r)C(t)^{1/2}\|^2\,dr\right)^{1/2},
 \qquad E=\dot P+B^*P-PK ,
\end{equation}
with $B$ the phase-damped linearization in Appendix~\ref{app:tube}.
This is the root mean square in physical time, since $dr=16\,dt$.

\subsubsection*{Three frame estimates.}
Let $J$ retain the coordinates with $|k_1|\ge11$ or $|k_2|\ge11$
or $|k_3|\ge5$. For a polarization coordinate $p$ with wave vector
$k_p$ let $c_p$ be the square root of its multiplicity, and set
$\rho_p=(1+|k_p|^2/6)^{-3}$, $c^2=\sum_p c_p^2\rho_p$.
For $W=D,JD,c\operatorname{diag}(\rho_p^{-1/2})$, respectively,
form
\[
    Z_W=\sqrt{8/7}\,\operatorname{col}_{i=0}^7(2^{i/2}WP_i),
    \qquad M_W=Z_W^* Z_W .
\]
These are the three matrices called $B,F,R$ in
\texttt{corridor/prep.py}. For every $y$, Cauchy--Schwarz and
$\sum_{i=0}^7 (r^2/2)^i\le 8/7$ give
$\|WP(r)y\|_2^2\le y^*M_Wy$.
Absolute Fourier summation also gives
\[
 \|Py\|_\infty\le\sum_p c_p|(Py)_p|
 \le c\|\operatorname{diag}(\rho_p^{-1/2})Py\|_2 .
\]
The three numbers $\sqrt{\lambda_{\max}(L^*M_WL)}$ therefore bound
\[
 \|DPL\|,\qquad \|DJPL\|,\qquad
 \sup_{|y|=1}\|PLy\|_{L^\infty_x}.
\]
Denote their certified upper bounds by $b,f,a_\infty$, corresponding
to the output columns \texttt{D,F,H} in \texttt{flight.py}.

The following details justify the padding of these three eigenvalues.
The nodal frame norms are below six, so the preceding interpolation
audit gives $1.3\cdot10^{-10}$ per coefficient in Frobenius norm.
The weight check in \texttt{nodes.py} compares the squared weights to
rational values, giving $c\max_p\rho_p^{-1/2}<2673$, relative error
below $4\cdot10^{-12}$ in the third squared weight and below
$10^{-14}$ in the degree weights. Keeping the weights exact at first,
the error of the stacked factors from the frame alone is therefore
at most $\eta_W$, where
\[
 \sqrt{255\cdot8/7}\,(1.3\cdot10^{-10})\|W\|
  \le \eta_W,\qquad
 (\eta_W)=(4\cdot10^{-8},4\cdot10^{-8},6\cdot10^{-6}).
\]
With $\widetilde M$ the stored Gram matrix and $m=\operatorname{tr}
\widetilde M$, the arithmetic error of forming the Gram matrix
from the rounded coefficients is below $10^{-11}m+10^{-100}$.
Indeed apply $\gamma_{12668}$ to the spatial dots, then allow
$\gamma_{32}$ for the remaining sums and products, together with
the weight errors. The norm of the absolute Gram majorant is at most
its trace. The same relative allowance covers the trace itself.
For the first two matrices $m<3.58\cdot10^5$ by
$\max_i\|DP_i\|_F<35$ and the degree weights, and for the third
$m<5.7\cdot10^6$ by the checked Frobenius bound $10^6$.
Consequently the absolute error in the submitted $L^*\widetilde M L$
relative to $L^*M_WL$ is below
\[
 s\big(2\eta_W\sqrt{1.00001m+10^{-90}}+\eta_W^2
      +2\cdot10^{-11}m+10^{-90}\big).
\]
This includes both length-32 matrix products, using
$\|L\|_F\le\sqrt{32s}$ and the absolute dot-product bound.
The three values are below $s(10^{-4},10^{-4},1)$ componentwise,
as used by \texttt{estimate}. Square roots are further increased
by a factor $1+10^{-7}$.

\subsubsection*{A polynomial numerator.}
Let $U=A|_\Lambda$, and let
$\mathcal A_U P=\mathbb P[(\nabla P+(\nabla P)^{\mathsf T})U]$ act columnwise.
Define the polynomial numerator by
\begin{align*}
  Y&=D^{-1}\left(16\partial_r P-\tfrac14D^2P+
            \mathcal A_U P-PK-\frac{d d^*P}{2H}\right),
  &N&=HY .
\end{align*}
Here $Y$ can be rational in $r$, whereas $N$ has degree at most 95.
All output frequencies of $\mathcal A_U P$ are included. The
polynomial $H$ uses the entire velocity derivative even though
$d$ is projected. Write $H=\sum H_i r^i$. The check
\[
 h_*=\widetilde H_0-\sum_{i>0}2^{-i}|\widetilde H_i|-10^{-9}>2
\]
gives a uniform lower bound by Appendix~\ref{app:mass}.

For nonnegative sequences write $*$ for discrete convolution.
Let $u_i$ majorize the Fourier $\ell^1$ norm of the $i$th power
coefficient of $U$, using the bounds from Appendix~\ref{app:mass}.
Let $p_i,p_i^+,p_i^-,k_i,d_i,h_i$ majorize, respectively, the
Frobenius norms of $P_i,DP_i,D^{-1}P_i,K_i$, the Euclidean norm
of the $i$th coefficient of $d$, and $|H_i|$. Extend by zero beyond
each degree. The coefficient norms of $N$ are bounded by $w_i$,
where
\begin{align*}
  x_i&=16(i+1)p_{i+1}^-+\tfrac14 p_i^+
     +1.415(u*p^+)_i+(p^-*k)_i,\\
  w_i&=(h*x)_i+\tfrac12(d*d*p)_i .
\end{align*}
Indeed the symmetrized gradient of a solenoidal field has $L^2$
norm $\sqrt2$ times its gradient norm by Fourier orthogonality.
The operators $D^{-1}$ and the Leray projector are contractive on
the nonzero modes. The derivative term uses the physical time scale.

The code adds the following margins to the six
coefficient norms.\par\noindent $10^{-8},2\cdot10^{-7},10^{-8},10^{-7},
10^{-9},10^{-8}$. The first three cover interpolation and
$\gamma_{410000}$ for the norm sums. For the fourth,
\texttt{nodes.py} tests all used $K$ nodes for norm below 100,
so the coefficient error is below $2.1\cdot10^{-9}$ by the same
interpolation audit. The last two follow from
Appendix~\ref{app:mass}. The checks give $\max_i p_i<6.1$ and
$\max_i k_i<100$.

\subsubsection*{Gauss interpolation of the numerator.}
Let $I_4$ interpolate at the five Gauss nodes $r_l$ with weights
$\omega_l$ on $[-1/2,1/2]$. The monic nodal polynomial is
\[
 w(r)=P_5^{\rm Leg}(2r)/252
    =r^5-(5/18)r^3+(5/336)r,
 \qquad \|w\|_{L^2(dr)}=1/(252\sqrt{11}).
\]
Division of $r^i-I_4r^i$ by $w$ gives a quotient $q_i$, zero for
$i<5$, with
$q_i=r^{i-5}+(5/18)q_{i-2}-(5/336)q_{i-4}$ for $i\ge5$.
The same recursion with both signs positive and $r=1/2$ bounds
$|q_i|$ by $a_i$. In particular the code's positive last term
is a majorant. With $\|\cdot\|_{2,F}$ denoting the $L^2(dr)$
norm of the Frobenius norm, the result is
\[
  \frac{\|N-I_4N\|_{2,F}}{h_*}
  \le \frac{\sum_i a_i w_i}{252\sqrt{11}\,h_*}.
\]
The right side is computed as \texttt{rem}. Since the scalar
recursion and convolutions have nonnegative terms, the factor
$1.00001$ in \texttt{flight.py} covers rounding, with fewer than
$10^5$ operations on any term's path to the result.
For the interpolant, exact quadrature of degree eight yields
\[
 \|(I_4N)S^{1/2}\|_{2,F}^2
    =\sum_l\omega_l H(r_l)^2
             \operatorname{tr}\big(Y(r_l)^*Y(r_l)S\big).
\]
This step uses a constant $S$, with no interpolation of $C(t)$.

\subsubsection*{Nodal arithmetic.}
At each node \texttt{sampled.py} stores a Gram matrix $G_l$ of
rounded columns $\widetilde Y_l$. They satisfy
$\|\widetilde Y_l-Y(r_l)\|_F<10^{-6}$.
To see this, the spatial term costs $2\cdot10^{-7}$ by (AC)
since $D^{-1}$ further contracts the retained output.
The derivative costs $2.5\cdot10^{-9}$, and viscosity costs
at most $(17/4)4\cdot10^{-11}$ from the frame.
The interpolated $K$ error is below $5.1\cdot10^{-10}$ by
the nodal bound 100. With $\|K(r)\|_F<200$,
$\|P(r_l)\|_F<6$, perturbation of $PK$ costs below $2\cdot10^{-8}$.
Errors of $d,H$ at the nodes are below $10^{-9}$ each.
Since $\|d\|_2\le\sqrt H$ and $H>2$, the perturbation of
$d d^*P/(2H)$ costs below $2\cdot10^{-8}$ by expanding the two
factors of $d$ and using the reciprocal difference.
Another $10^{-8}$ covers dot products and the final row arithmetic.
Indeed the long tangent dots use $\gamma_{12668}$ on input norm
products below $6\cdot5.81$, the short matrix product uses
$\gamma_{64}$ on norm product below 1201, and the remaining
entrywise operations use fewer than 32 roundings on operands
of Frobenius norm below $2\cdot10^4$.
The sampled frame norm is tested below $5.99$.

Write $H_l^+$ for the stored squared tangent length increased by
$2\cdot10^{-8}$. For the rounded columns use the upper bound
\[
 t_l^+=\operatorname{tr}(G_l S)+10^{-8}s\operatorname{tr}G_l
                   +10^{-18}
 \ \ge\ \|\widetilde Y_l S^{1/2}\|_F^2 .
\]
In fact the exterior Gram estimate after (AC) and the shorter
interior dots imply a spectral error at most
$4\cdot10^{-11}\operatorname{tr}G_l+10^{-100}$.
Taking the trace against $S$ costs a factor at most $32s$.
The subsequent 1024-term contraction costs at most
$\gamma_{2048}\sqrt{32}s\|G_l\|_F$, well within the allowance.
The computed $t_l^+$ are positive. Thus the contributions
\texttt{main} and \texttt{interp} used by \texttt{estimate} are
\begin{align*}
 m_0&= h_*^{-1}\left(\sum_l\omega_l(H_l^+)^2 t_l^+\right)^{1/2},\\
 m_1&= \sqrt{s}\left(1.00001\,\texttt{rem}+10^{-6}
                   +10^{-6}\max_l H_l^+/h_*\right).
\end{align*}
The triangle inequality in the quadrature norm gives the last
term in $m_1$. The other additive allowance covers any absolute
arithmetic floor.

\subsubsection*{Spatial tails.}
Let $b_U$ and $b_d$ be the bounds \texttt{tail} and \texttt{ext}
of Appendix~\ref{app:mass}, respectively. For one omitted velocity
frequency $q\notin\Lambda$, the output of a frame frequency $k$
is at $k+q$. If $k$ is outside $J$, then $|k+q|\ge5$.
For each fixed $q$ the two sets of shifted frequencies, from
$J$ and its complement, are disjoint. We may therefore sum their
squares before using the triangle inequality over $q$.
Furthermore $\dot A^*P=d^*P$ exactly. The omitted part of the
phase term thus contains only one factor $(1-g)\dot A$.
Using $\|P(r)\|\le1.031$ and $\|d\|_2\le\sqrt H$, the contribution
of both omissions to \eqref{eq:frame-rms} is at most
\[
 m_2=1.415 b_U \sqrt{0.04 b^2+f^2}
                +0.516 b_d\sqrt{s/h_*}.
\]
Here the first term uses $LL^*$ and the second uses $S$.
The output \texttt{e} is $1.00001(m_0+m_1+m_2+10^{-8})$.
All scalar operations left after forming $t_l^+$ are on positive
bounds. The last enlargement covers the weight error $10^{-15}$
(the smallest exact weight exceeds $0.11$), products, sums and
square roots, and completes the cell estimate.

\subsection{Checking the scalar inequalities}
The cell columns \texttt{D,H,e} in \texttt{adjoint.csv} supply
$L_j,H_j,E_j$ of Section~\ref{sec:flight}, and
$b_j=1/(2\sqrt{h_*})$. The individual residual and jump bounds
are from \texttt{roadcheck/batch.log}. A first pass proposes one
barrier per unit interval. The script \texttt{certify\_scalar.py}
then repeats the scalar inequalities using 48 significant decimal
digits with upward rounding, downward rounding for subtractions in
denominators, and a successor after the correctly rounded square
root. The elementary upper bound
\[
 e^x\le(1+x/(1024-x))^{1024}\qquad(0\le x<1)
\]
uses ten squarings. The inputs transferred from binary64 decimal
strings are enlarged by a factor $1+10^{-8}$ in the unfavorable
direction, including a decrease for the lower mass bound.
Each new upper result must be strictly below the proposed barrier
and the propagated estimate of the first pass. The next step uses
the independently recomputed upper bound. All the inequalities
are checked again when the comparison polynomials are regenerated.

\subsubsection*{Independent rational calculation.}
The script \texttt{checks/scalar/check.py} tests
\eqref{eq:checkstep} on the archived bounds using rational arithmetic. Decimal strings are read as fractions with
the same safety factors. For $x\ge0$ an upper bound on $\sqrt x$
is $(1+\lfloor\sqrt{\lfloor M^2 x\rfloor}\rfloor)/M$ with $M=10^{36}$.
For $0\le x<1$ the exponential is bounded by
\[
 \sum_{k=0}^{15}\frac{x^k}{k!}
 +\frac{x^{16}}{16!}\frac{1}{1-x/17}.
\]
This follows by bounding the ratio of consecutive terms in the tail.
Upper rounding to multiples of $1/M$ controls the size of the
fractions carried between intervals. The largest ratio of the
computed bound to its proposed barrier occurs on $[118,119]$
and is below $.981084$. At $s=312$ the resulting bounds on $p$
and the clock drift are $2.058275\cdot10^{-6}$ and
$9.394684\cdot10^{-5}$, respectively. These checks start from the
same residual and cell bounds. Their validity for the underlying
velocity fields requires the spatial and interpolation estimates above.

\section{A trapping region in the common spatial symmetry class}
\label{app:sink}

Here we use the first two spatial symmetries of
Appendix~\ref{app:center3}, with no constraint relating different
times. They are vertical reflection and horizontal inversion composed
with translation by $\pi$ in $z$. Both are preserved by the evolution.
In particular the vertical translation tangent to the cycle is
excluded. The remaining neutral direction is treated by a scalar
phase equation. All norms without subscripts in this appendix are
spatial $L^2$ norms, Euclidean norms, or the corresponding operator
norms. Set $D=(-\Delta)^{1/2}$ and
\[
 A_U v=\tfrac14\Delta v-\mathbb P[(U\cdot\nabla)v+(v\cdot\nabla)U],
 \qquad N(v)=-\mathbb P[(v\cdot\nabla)v].
\]

We use a list $\Phi=(\phi,\Phi_+)$ of 28 real, solenoidal
trigonometric polynomials, viewed as a column operator, and a
positive semidefinite matrix $C=0\oplus C_+$. Their exact data are
specified below. Put
\begin{equation}\label{eq:sinkmetric}
 Z=\Phi_+ C_+^{1/2},\quad M=I+ZZ^*,\qquad
 p(v,\tau)^2=\|v\|^2+\|Z(\tau)^*v\|^2.
\end{equation}
The phase dependence in all these operators is $2\pi$-periodic.
The columns were chosen by approximating adjoint modes of slow
decay and the time phase. Only polynomial inequalities for them are
needed. In particular no eigendirection is assumed known exactly.

\begin{proposition}[Entry test for the nonplanar cycle]\label{prop:sink}
Let $u_*$ be a mean-zero solenoidal $H^1$ state in the above spatial
symmetry class. If for some angular phase $\tau$,
$d=u_*-Y_0(\tau)$ satisfies
\begin{equation}\label{eq:sinktest}
 \|Dd\|\le .004,\qquad
 p(d,\tau)+14|\phi(\tau)^*d|\le .0004 ,
\end{equation}
then the solution exists for all positive times and, for a fixed
$\tau_\infty$, tends to $Y(\Omega_{\rm true}t+\tau_\infty)$ in $H^1$.
A perturbation of $d$ of $L^2$ norm $\epsilon$ increases the second
left hand side by at most $55\epsilon$.
\end{proposition}

\subsection{Operator bounds used in the proof}
Write $T_c=\Omega_3\partial_\tau Y_0$ and
$T=\Omega_{\rm true}\partial_\tau Y$. We give the finite checks for
the following estimates below. The constants are uniform in phase,
and $X=\|Dv\|$. First,
\begin{align}
 (\|Z\|,\|DZ\|,\|\partial_\tau Z\|)&\le(39,85,41),
 &(\|\phi\|,\|D\phi\|,\|\partial_\tau\phi\|)&\le(1.06,2.14,1.13),
 \label{eq:sinksize}\\
 \|T_c\|&\le2.51,\quad \|DT_c\|\le4.7,
 &\phi^*T_c&\ge .241,\quad \|Z^*T_c\|\le .001 .\notag
\end{align}
For real matrices $R=R_{00}\oplus R_+$ and $W=W^*>0$ let
\[
 E=\Omega_3\partial_\tau\Phi + A_{Y_0}^*\Phi-\Phi R,\qquad
 x=\Phi^*v .
\]
Then, with $E_0$ the first column,
\begin{align}
 \left[-\operatorname{sym}(RC)-.003C-W\right]_{++}
     &\ge 3.499 I,\qquad
 \|D^{-1}E_0\|\le .00018,\quad \|D^{-1}EC\|\le .245 ,
 \label{eq:sinkframe}\\
 -\langle v,A_{Y_0}v\rangle+x^*Wx
     &\ge .022 X^2+.003\|v\|^2 , \label{eq:sinklin}\\
 \left(845|\phi^*N(v)|^2+1.25\|Z^*N(v)\|^2\right)^{1/2}
     &\le 38 X^2 . \label{eq:sinkquad}
\end{align}
The last bound uses the symmetric gradient of the test field.
It controls the phase and all other nonlinear projections together.

\subsection{Phase, contraction and continuation}
\begin{proof}[Proof of Proposition~\ref{prop:sink} assuming the bounds]
The perturbation assertion follows from \eqref{eq:sinksize} and
$p\le40\|v\|$. For any mean-zero fields $a,b$,
$\|a\otimes b\|\le7\|Da\|\|Db\|$, by Hausdorff--Young and
$\sum_{k\ne0}|k|^{-4}<49$. The same sum gives
$\|a\|_\infty\le7\|D^2a\|$. Subtracting the equations and using
Appendices~\ref{app:center3} and~\ref{app:inverse3} yields
\begin{align*}
 \|D^{-1}(T-T_c)\|&\le
 \tfrac14(8.2\cdot10^{-9})+8.2(1.6\cdot10^{-9})+7(8.2\cdot10^{-9})^2\\
 &\quad+\sqrt{125}(1.12\cdot10^{-11})
 <1.6\cdot10^{-8},\\
 \|D^{-1}(A_Y-A_{Y_0})v\|&\le14(8.2\cdot10^{-9})X .
\end{align*}
Here the residual has temporal degree at most 62. In the following,
a dot on a profile denotes $\Omega_{\rm true}\partial_\tau$.
Thus $\|\dot Z\|\le63$, $\|\dot\phi\|\le1.74$ and $\phi^*T>.24$.

First adjust the phase along $\tau+\Omega_{\rm true}s$ with
$u_*$ held fixed. Write $v_s=u_*-Y(\tau+\Omega_{\rm true}s)$,
$r=|\phi(\tau)^*d|$, and $b=(r+2\cdot10^{-9})/.23$. For
$|s|\le b<.000125$,
\[
 \|v_s\|\le\|d\|+1.6\cdot10^{-9}+2.52|s|<.00072 .
\]
For this comparison use $v_s-d$ as the sum of
$Y_0(\tau)-Y_0(\tau+\Omega_{\rm true}s)$ and the enclosure error
at the new phase. This gives an $L^2$ bound on the difference
without differentiating the enclosure in $L^2$. On this interval
$(\phi^*v_s)'=\dot\phi^*v_s-\phi^*T<-.23$
and $\|(Z^*v_s)'\|\le63\|v_s\|+.001+85(1.6\cdot10^{-8})<.048$.
Since $|\phi^*v_0|\le r+2\cdot10^{-9}$ there is a zero. There the
metric norm is at most
\[
 p(d,\tau)+40(1.6\cdot10^{-9})+2.568 b<.00041 .
\]
Indeed the first component of \eqref{eq:sinkmetric} costs at
most $1.6\cdot10^{-9}+2.52 b$ by the same comparison with $Y_0$.
The second uses $39(1.6\cdot10^{-9})$ at $s=0$ and then $.048 b$
by differentiation of the projection.
The $\dot H^1$ distance to $Y_0$ at this new phase is less than
$.004+4.71 b<.005$.

Starting there, take $\tau'=\Omega_{\rm true}(1+\sigma)$,
$v=u-Y(\tau)$, $\phi^*v=0$. As long as $p<.00041$ and $X<.01$,
the phase exists locally by the nonzero denominator in
\[
 v'=A_Yv+N(v)-\sigma T,\qquad
 \sigma=\frac{\langle \dot\phi+A_Y^*\phi,v\rangle+\phi^*N(v)}
                  {\phi^*T-\dot\phi^*v}.
\]
In fact the denominator is greater than $.23$. The first summand in
the numerator is at most $.000181X$ in absolute value, since the
$R_{00}$ term vanishes, the frequency error is below
$1.5\cdot10^{-10}$, and we have \eqref{eq:sinkframe}. Consequently
$|\sigma|\le (.000181X+38X^2/\sqrt{845})/.23\le .06X$.

In $\tfrac12(p^2)'$, first retain $A_{Y_0}$ and the profile
derivative at speed $\Omega_3$. This gives
\[
 \langle v,A_{Y_0}v\rangle+x^*\operatorname{sym}(RC)x+
 \langle v,ECx\rangle
 \le -.003p^2-.022X^2-3.499\|x\|^2+.245X\|x\|.
\]
We used $x_0=0$ and \eqref{eq:sinklin}. The change of base field
and frequency and the term $-\sigma\langle Mv,T-T_c\rangle$
together cost at most
\[
 [14(8.2\cdot10^{-9})X+1.6\cdot10^{-8}|\sigma|](X+85p)
      +1.5\cdot10^{-10}\,41p\|v\| < .00041 X^2
\]
for $X>0$, using $p\le40X$. The remaining terms are
\[
 \langle Z^*v,Z^*N(v)\rangle-\sigma L,\qquad
 L=\langle Mv,T_c\rangle-\langle Z^*v,\dot Z^*v\rangle .
\]
Since $|L|\le(2.51+.001+63p)p$, division by the phase denominator
costs at most $13p$. Now $13^2/845+1/1.25=1$, so
\eqref{eq:sinkquad} gives the upper bound
$38pX^2+13(.000181)pX$. The last product is at most
$.002p^2+.0007X^2$. As
\[
 .022-\frac{.245^2}{4(3.49)}-.00041-.0007-38(.00041)>.001 ,
\]
we have proved
\begin{equation}\label{eq:sinkdecay}
 \tfrac12(p^2)'\le-.001p^2-.001X^2 .
\end{equation}

To close the $H^1$ estimate compare instead with the polynomial
$Y_0(\tau)$. Put $w=u-Y_0(\tau)$, $H=\|Dw\|$, $J=\|D^2w\|$.
Then $\|w\|<.000411$ and $X\le H+8.2\cdot10^{-9}$.
While $H\le .009$, testing its equation by $-\Delta w$ gives
\[
 \tfrac12(H^2)'+.187J^2
 \le (11.06\|w\|+2.52|\sigma|+10^{-9})J .
\]
Indeed, after integration by parts the transport by $Y_0$ costs
at most $5.53H^2\le5.53\|w\|J$. Transport of $Y_0$ by $w$ costs
the same bound. Self-advection costs at most $7HJ^2$.
The last two terms on the right allow for the clock, the frequency
error and the residual. At $H=.009$, $J\ge H^2/.000411$ forces a
strictly negative derivative. This closes the bootstrap and gives
global strong continuation. The estimates are valid for positive
time by regularization and at the initial endpoint by continuity.

Finally \eqref{eq:sinkdecay} gives exponential decay of $p$ and
$\int_0^\infty e^{.001t}X^2\,dt<\infty$. Thus $\sigma$ is integrable
and $\tau-\Omega_{\rm true}t$ converges. Convergence of the field
in $L^2$ follows. Uniform higher Sobolev bounds after an initial
interval follow by local strong regularization from the uniform
$H^1$ bound, giving the asserted convergence by interpolation.
\end{proof}

\subsection{Finite data, basis and phase sampling}
The file \texttt{sink/sink.npz} specifies the matrices $C,R,W$
as exact binary numbers. The two integer arrays in that file give
the real and imaginary parts of $2^{41}\Phi_n$ for $0\le n\le18$,
with $\Phi_{-n}=\overline{\Phi_n}$. The spatial support has
$0<|k|^2\le225$, $|k_3|\le6$. For clarity we give the ordering and
normalization, including the modes on the axes.

For a field $u$ in the spatial class, write
$\widehat u_k=i(-i)^{k_3}\beta_k$. Then $\beta$ is real, odd under
$k\mapsto-k$, and
$\beta_{a,b,-c}=(-1)^c\operatorname{diag}(1,1,-1)\beta_{a,b,c}$.
Use representatives $(a,b,c)$ in increasing lexicographic order of
$(c,a,b)$, with $c\ge0$, $a>0$ or $a=0,b\ge0$. For
$r=a^2+b^2>0$ take the normalized vectors
$(-b,a,0)$, $(ac,bc,-r)$ in that order, omitting the second for
$c=0$. The vertical axis has two horizontal unit polarizations
when $c$ is odd and none otherwise. Divide each vector by the
square root of the orbit size, four for $rc\ne0$ and two otherwise,
then extend to the orbit by the displayed signs. These are
orthonormal real coordinates. There are 4312 rows for the profiles.
In particular a row value at wave $m$, with test polarization $a_m$
multiplied by the square root of the orbit size, gives the following
matrix rule. For the input basis field with signed images $b_j$,
the entry of $A_U-\Delta/4$ is
\[
 \sum_j\big[(\beta^U_{m-j}\cdot j)(a_m\cdot b_j)
              +(b_j\cdot(m-j))(a_m\cdot\beta^U_{m-j})\big].
\]
This is the calculation in \texttt{matrix.cpp}.

The map $G$ of the last symmetry in Appendix~\ref{app:center3}
acts by a signed permutation. The code checks exactly
$G\Phi_n=i^n\Phi_n\chi$ with a diagonal sign matrix $\chi$ that fixes
the first column and commutes with $R,W,C$. Hence the norm and form
tests are invariant under a quarter turn in phase. The sampling
points on the quarter are
\[
 \tau_j=2\arctan(j/m),\qquad 0\le j\le m .
\]
All harmonics here have rational real and imaginary parts. Consecutive
nodes are at distance at most $2/m$. For a trigonometric polynomial
of degree $d$ in any of the norms used below, multiply a uniform nodal
bound by
\begin{equation}\label{eq:sinkinterp}
 J(d,m)=(1-d^2/(2m^2))^{-1}.
\end{equation}
Indeed the error of linear interpolation is at most $1/(2m^2)$
times the supremum of the second derivative. Apply Bernstein's
inequality twice by scalar duality. This argument also works for a
family of quadratic forms with a common degree bound.

Let $B=D^{-1}\Phi W^{1/2}$. At $m=64$, Gram tests
(\texttt{cert.py}) give the following bounds, including rounding.
\[
\begin{array}{lrrr}
\toprule
 &\multicolumn{3}{c}{\text{upper bounds at nodes}}\\
\midrule
 B,\ \partial_\tau B,\ \partial_\tau^2 B &4.066&7.957&20.061\\
 Z,\ DZ,\ \partial_\tau Z &37.321&81.401&39.001\\
 \phi,\ D\phi,\ \partial_\tau\phi &1.016&2.051&1.082\\
\bottomrule
\end{array}
\]
By \eqref{eq:sinkinterp} the continuum bounds in the first row
are $4.24,8.3,21$ and the others give \eqref{eq:sinksize}.
For $m=96$, \texttt{tangent.py} bounds
$|\phi^*T_c-.2425|,\|Z^*T_c\|,\|T_c\|$ at the nodes by
$.00006,.00006,2.3701$. Use $d=49,49,31$, respectively.
The bound on $DT_c$ uses the spatial $\ell^2$ norm of the sum
of absolute temporal coefficient lengths. Finally \texttt{cert.py}
checks $W,C_+\ge .94 I$ and bounds the Frobenius distance of the
matrix on the left of \eqref{eq:sinkframe} from $3.5 I$ by $.00001$.

\subsection{Linear and adjoint estimates}
For \eqref{eq:sinklin} put
$H=-D^{-1}\operatorname{sym}(A_{Y_0})D^{-1}$, with the symmetric
part interpreted as a form. At the $m=256$ nodes we prove
\[
 H+BB^*\ge .02499 I+.003 D^{-2}.
\]
Split into the core $i$ with $s=|k|^2\le50$ and the exterior $o$.
Subtract $.025 I+.003D^{-2}$. By the strain bound the exterior
of $H$ after this subtraction is bounded below by multiplication by
\[
 .080+h(s),\qquad h(s)=.225-(3.86+.003)/s-.080 .
\]
Use $.080 I$ to absorb the cross term in $BB^*$ on dropping
$B_oB_o^*$. For the core to exterior block of $H$, use $h(s)$.
Write $j$ for $50<s\le130$ and $F=H_{ij}h(s)^{-1/2}$, with the
weight on the right. In \texttt{linear.py} the finite matrix
\begin{align*}
 K={}&H_{ii}-.025I-.003D_i^{-2}-FF^*-.003I\\
    &+B_iB_i^*-\tfrac1{.080} B_i(B_o^*B_o)B_i^*
\end{align*}
has a Cholesky residual test giving $K\ge-.00001I$.
The dimensions of $i,j$ are $752,2366$. For the remaining block
from $s\le50$ to $s>130$ an absolute majorant on full Fourier
space is
\[
 \frac{|k-l|}{2|k||l|}\sum_n|\widehat Y_{0,k-l,n}|.
\]
Here and below the coefficient lengths are Euclidean. The factor
$1/2$ is the norm factor of the symmetric tensor with orthogonal
velocity and wave vector. The product of maximal row and column
sums is below $.000065$ by direct summation in \texttt{aux.cpp}.
Since $h(s)>.115$ for $s>130$, the cost $.000065/.115$ fits
inside the reserved $.003I$ on the core. These two completions of
squares prove the nodal estimate.

The angular second derivative of $H$ has norm at most $58.6$ by
summing $\tfrac12 n^2|k||\widehat Y_{0,k,n}|$. For $BB^*$ the
corresponding bound is $2(4.24\cdot21+8.3^2)$. Thus the total
interpolation loss is below $.00286$, proving \eqref{eq:sinklin}.

For the adjoint defect, use $m=80$ and temporarily restrict $Y_0$
to horizontal indices of absolute value at most 16 and vertical
index of absolute value at most 9. At each node \texttt{residual.py}
and \texttt{res.cpp} compute the two defects using
\[
 A_U^*f=\tfrac14\Delta f+
   \mathbb P[(\operatorname{curl}U)\times f+
                         \operatorname{curl}(f\times U)] .
\]
In the real $\beta$ coordinates the two products use respectively
the negative cross product of $k\times\beta_k^U$ with
$\beta^f$, and minus the output wave crossed with the convolution
$\beta^f\times\beta^U$. The discrete transforms on
$64\times64\times32$ separate all output waves since the maximal
component indices are $31,31,15$. The constants in the first
row of the following table include the numerical error. Here
$\Pi$ restricts to $|k|>11$.
\[
\begin{array}{lrr}
\toprule
 &\text{first column}&\text{columns weighted by } C\\
\midrule
 \text{restricted-base defect in }\dot H^{-1}\text{, Frobenius}
    &.0001291&.1781\\
 \text{profile with } D\text{, Frobenius}&2.14&2900\\
 \text{profile with }\Pi D\text{, Frobenius}&.018&25\\
\bottomrule
\end{array}
\]
The omitted base has coefficient $\ell^1$ mass below $10^{-5}$.
For an omitted wave convolved with a profile wave of length at
most 11, the output length is at least 4, using also the profile
vertical cutoff 6. By integration by parts both derivatives in
the two transport terms may act on the profile. Thus add
$2\cdot10^{-5}$ times the sum of one quarter of row two and row
three to row one. Multiplying by $J(49,80)$ proves the defect
bounds in \eqref{eq:sinkframe}.

\subsection{Quadratic projections}
Let $\Psi=(\sqrt{845}\phi,\sqrt{1.25} Z)$ and take any real unit
vector $a$ in $\mathbb R^{28}$. By integration by parts, the
quantity $a^*\Psi^*N(v)$ is the quadratic form of the solenoidal
compression of
\[
 S(a)=D^{-1}\operatorname{sym}\nabla(\Psi a)D^{-1}
\]
on $Dv$. We give the node estimates for $m=64$.
Split the frequencies at $s=18$ and $82$ into the ranges
$L,J,U$ in order. For the blocks $LL,LJ$ of $S(e_l)$, denoted
by $P_l,Q_l$, the script \texttt{nonlinear.py} verifies
\[
 \sum_l P_lP_l^*\le 25^2 I,\qquad
 \sum_l Q_lQ_l^*\le 8.5^2 I .
\]
Indeed use the symmetric part of the same matrix rule with
viscosity removed and with a change of sign. Thus the norms of
the corresponding blocks for any $a$ are bounded by $25,8.5$.

For the rest put $\eta_h=\tfrac12 |h|\,\|\widehat\Psi_h\|_F$.
The entries of the full Fourier majorant are
$\eta_{k-l}/(|k||l|)$. Schur's test with weight $1/|k|$ uses the
sums $\sum_l\eta_{k-l}/|l|^2$. On the block with both indices
outside $L$ the maximum is below $26.5$. For rows in $L$ and
columns in $U$ it is below $1.5$ and in reverse below $17$.
These are direct positive sums for $|k|\le24$. Horizontal inversion
and vertical reflection preserve the weights. For $|k|>24$ only
the first block matters, with sum below $2000/9^2$ by total mass
and the support radius 15. Therefore, writing
$b^2=8.5^2+1.5\cdot17$, the full nodal bound is
\[
 \lambda_{\max}\begin{pmatrix}25&b\\ b&26.5\end{pmatrix}.
\]
The square sum for $b$ uses the orthogonality of $J,U$. Multiplying
by $J(18,64)$ gives a value less than $38$, proving
\eqref{eq:sinkquad} by duality.

\subsection{Rounding allowances for the entry test}
The scripts in \texttt{sink/check.sh} use binary64, with
$u=2^{-53}$ and $\gamma_q=qu/(1-qu)$. We specify the error
budget here to make the margins reproducible. Real matrix products
of inner dimension $q$ use the ordinary dot-product bound
$\gamma_{2q+4}\|A\|_F\|B\|_F$ in Frobenius norm. For complex products
use $\gamma_{4q+16}$, by applying the bound to the absolute products
of the real and imaginary parts and Cauchy--Schwarz. Fused operations
also satisfy these estimates. Positive sums including norm
calculations allow $10^{-7}$ relative error and $10^{-100}$ absolute
error, covering the fewer than $10^7$ terms and underflow. The
rational phase powers are rounded componentwise directly from
integer ratios. Polarizations require only exact small integer
products and division by square roots. The signed permutation check
uses integer signs recovered by rounding these dot products, whose
errors are below $\gamma_{64}$.

\subsubsection*{Small factors and profile norms.}
A lower triangular factor $L$ is used only through the residual
$\|LL^*-G_0\|_F$ for the matrix $G_0$ under test. No accuracy
assumption on an eigensolver or factorization is needed. The
computed residual is below $10^{-11}$ in orders at most 28 and
$10^{-8}$ otherwise. For $W,C_+$ and their shifts by $-.95I$,
the factor norms are below 72, by the trace test on the shifted
factors and the residuals. Thus the true residual is below
$10^{-10}$, including $\gamma_{64}72^2$. Equivalently the factors
of $W,C_+$ can be used instead of symmetric square roots in the
norm tests with relative allowance $10^{-9}$, by comparison of
the two positive forms. The dyadic matrices satisfy
$\|C\|_F<1700$, $\|W\|_F<900$, $\|R\|_F<10$. In the first test of
\eqref{eq:sinkframe}, the product errors are below
$4\gamma_{128}\cdot1700\cdot10$, in addition to the measured
residual below $10^{-6}$.

We have $\sum_{n=-18}^{18}\|\Phi_n\|_F<9$ by a positive sum.
For the frame norm tests the evaluation error for each matrix
before forming the Gram is below
$\gamma_{512}\cdot9\cdot 18^2\cdot72<2\cdot10^{-8}$. This
includes the 19-term sums, the factor product of order at most
28, and the diagonal weights, which have size at most $18^2$
in these tests. Each Gram uses at most 4312 rows. With norms of
the computed matrix and the residual factor below 600, allowance
$2\gamma_{8700}600^2+10^{-10}$ on the squared norms and
$2\cdot10^{-8}$ on the original norms is covered by the $.001$
increase from the tested thresholds to the table.
For the tangent tests the two profile inner products have error
below $10^{-6}$ by the same product bounds, with tangent mass below
$4.7$ and at most 4312 rows. The Gram of the 63 temporal coefficients
of $T_c$ has inner dimension at most 166698, with the two vertical
images accounted for by weights. An allowance
$63\gamma_{700000}5^2<2\cdot10^{-7}$ on its evaluation in squared
norm covers both the products and the input errors. For the center
these input errors use $\gamma_{512}$ times the unprojected
coefficient lengths, as follows from the projection formula and
at most 63 harmonics. The same allowance on the summands is used
for the positive sums involving $Y_0$, with unprojected masses
from Appendix~\ref{app:center3}.

\subsubsection*{Block computations.}
After division by $|m||j|$, use
$|m-j|/(|m||j|)\le2$ and $|j|/(|m||j|)\le1$ in the matrix rule.
The product of normalization factors is at most $\sqrt2$ and
there are at most four images. For the linear blocks the input
majorant at one wave is at most $3.1$ by
Appendix~\ref{app:center3}. Including $h^{-1/2}<4$, this gives
entry errors below
$\gamma_{1024}\cdot4\sqrt2\cdot3\cdot3.1\cdot4<10^{-10}$.
The operation count includes the temporal sums just described,
the two three-component products for each summand, symmetrization,
diagonal correction and weights. For absolute errors in the short
dot products use Cauchy--Schwarz on the componentwise absolute
values. The profile products for $B$ have error below
$\gamma_{512}\cdot9\cdot72<5\cdot10^{-11}$ in Frobenius norm
relative to the supplied triangular factor.
For $K$ use the measured norms
$\|F\|_F<1.3$, $\|B_i\|_F<8$, $\|B_o\|_F<.08$
for these factors, and Cholesky factor norm below 20.
The total error is below $10^{-5}$. Indeed the input errors cost
at most
\[
 752\cdot10^{-10}+
  2.7\sqrt{752\cdot2366}\,10^{-10}
  +200(5\cdot10^{-11}),
\]
the products and additions at most
$10\gamma_{9000}(20^2+8^2+8^2\cdot.08^2/.08+1.3^2)$, and the
factor residual adds $10^{-8}$. Returning to $W$ in the full
form costs at most $9^2\,10^{-10}$, within the nodal allowance.

For the quadratic projection blocks use $9\cdot 81$ in place of
$3.1$ and omit the factor 4 for $h^{-1/2}$. The bound on each
entry is then $2\cdot10^{-8}$, including the factor product and
the two polarizations at each wave by the Frobenius bound.
The stacked blocks have at most $28\cdot170\cdot(170+1390)$
entries and computed Frobenius norm below 300. Their input error
is below $.000055$. The product errors including accumulation are
below $10^{-5}$ by $\gamma_{4000}$ times the sum of the squared
block norms, with the residual factor norms below 400. Therefore
the error on the Grams is below $.04$. The tested thresholds
are $24.99^2,8.49^2$. This leaves room for both the error and
the square-root factor allowance. For the positive majorants of
the remaining blocks, the input error in the mass sum is at most
\[
 (15/2)\sqrt{31^2\cdot13}\,\gamma_{512}\cdot9\cdot81
 <10^{-6}.
\]
Together with the positive summation allowance, this fits within
$.01$ on the Schur sums. In the linear majorant the input uses
the unprojected gradient mass below $31.69$, and the product of
the two row bounds is tested against $.000064$.

\subsubsection*{Adjoint residual transforms.}
The transform uses 17 explicit radix-two layers, with integer
square-root bounds for the cosines accurate to $2^{-53}$.
As in Appendix~\ref{app:center3}, each layer costs at most $20u$
in the scaled Euclidean norm. The pointwise error for the
coefficient-to-grid transform is also bounded by
$\gamma_{512}$ times the input $\ell^1$ mass, by summing over
butterfly paths. Let $q=1$ for the first column and $q=1701$ for
the weighted columns. The coefficient arrays for the profiles and
for their linear residuals before adding the two products have
Frobenius majorants $9q$ and
$(1.54\cdot18+225/4+10)9q<850q$. Their input errors are bounded
by $\gamma_{1024}$ times these majorants, including both small
matrix products, the lifts and the temporal sums. On the grid
the profile error in root mean square is below
$\gamma_{2048}9q$. The combined error of the base and its curl
in supremum norm is below $\gamma_{2048}48$ using their
$\ell^1$ bounds. The two cross products have combined root mean
square at most $48\cdot9q$, and error below
$3\gamma_{2048}48\cdot9q$ including pointwise arithmetic.
The return transforms cost another $\gamma_{512}49\cdot9q$.
After the negative Sobolev weight both the identity and curl
multipliers have norm at most one. Adding
$\gamma_{128}(850+49\cdot9)q$ for combination and projection,
and including the linear input error, bounds the array error by
$10^{-9}q$. Positive accumulation of squared norms therefore
fits within the first-row increases from $.000129,.178$ to
$.0001291,.1781$. The same input bounds more than suffice for
the two derivative rows of that table.

\end{document}